\documentclass[11pt,a4paper,reqno]{amsart}
\usepackage[T1]{fontenc}
\usepackage{lmodern}
\usepackage{mathrsfs}
\usepackage{amsmath,amssymb,mathtools}
\usepackage{booktabs,array,tabularx,enumitem,needspace}
\usepackage[expansion=false]{microtype}
\usepackage[a4paper,left=28mm,right=28mm,top=27mm,bottom=28mm,headheight=14pt]{geometry}
\usepackage[dvipsnames]{xcolor}
\usepackage{tikz}
\usetikzlibrary{arrows.meta,calc,positioning}
\definecolor{citeblue}{RGB}{0,62,168}
\definecolor{linkred}{RGB}{168,24,36}
\definecolor{urlgreen}{RGB}{0,104,74}
\usepackage[colorlinks=true,citecolor=citeblue,linkcolor=linkred,urlcolor=urlgreen,
bookmarksnumbered=true,pdflang={en},pdfauthor={Vedran Menđušić and Santiago Pineda Montoya},
pdftitle={Integral difference quotients and cubic Fricke supercongruences},
pdfkeywords={Supercongruences, Smith normal form, complex multiplication, Frobenius, Fricke group}]{hyperref}
\allowdisplaybreaks[2]
\numberwithin{equation}{section}
\newtheorem{prop}{Proposition}[section]
\newtheorem{lem}[prop]{Lemma}

\newtheorem{cor}[prop]{Corollary}
\newtheorem{mainthm}{Theorem}

\theoremstyle{definition}
\newtheorem{ex}[prop]{Example}
\theoremstyle{remark}

\setlist{leftmargin=6mm,itemsep=2pt,topsep=4pt}
\newcommand{\Z}{\mathbb Z}
\newcommand{\Q}{\mathbb Q}
\newcommand{\F}{\mathbb F}

\newcommand{\Zp}{\Z_p}
\newcommand{\Qp}{\Q_p}
\newcommand{\Fp}{\F_p}
\newcommand{\A}{\mathcal A}
\newcommand{\OO}{\mathcal O}
\newcommand{\cH}{\mathcal H}
\newcommand{\cR}{\mathcal R}
\newcommand{\cQ}{\mathcal Q}

\newcommand{\Fm}{\mathfrak F}

\newcommand{\st}{\operatorname{Sym}^2}
\newcommand{\dR}{\mathrm{dR}}

\newcommand{\leg}[2]{\left(\frac{#1}{#2}\right)}

\definecolor{MapInk}{RGB}{21,53,76}
\definecolor{MapLine}{RGB}{38,111,119}
\definecolor{MapWarm}{RGB}{163,77,39}
\definecolor{MapLilac}{RGB}{91,80,134}
\tikzset{
 paper/.style={draw=MapLine!77,fill=MapLine!3,rounded corners=1mm,line width=.46pt,minimum height=15mm,text width=43.6mm,align=center,inner xsep=.75mm,inner ysep=.4mm,text=MapInk,font=\fontsize{9.6}{11}\selectfont},
 core/.style={paper,fill=black!6,draw=MapInk,line width=.88pt},
 input/.style={paper,fill=citeblue!3,draw=citeblue,dashed},
 check/.style={paper,fill=MapWarm!6,draw=MapWarm!75},
 conditional/.style={paper,fill=MapLilac!6,draw=MapLilac!80},
 dep/.style={-{Stealth[length=1.65mm,width=1.05mm]},draw=MapLine,line width=.53pt,rounded corners=.55mm},
 test/.style={dep,draw=MapWarm,dash pattern=on 2.2pt off 1.45pt},
 hypot/.style={dep,draw=MapLilac,dash pattern=on 1.4pt off 1.1pt},
}

\begin{document}
\title[Integral difference quotients and Fricke supercongruences]{Integral difference quotients\\and cubic Fricke supercongruences}
\author[V. Men\dj u\v{s}i\'c]{Vedran Men\dj u\v{s}i\'c}
\author[S. Pineda Montoya]{Santiago Pineda Montoya}
\makeatletter
\def\@setauthors{\begingroup\centering
  \begin{minipage}[t]{.48\linewidth}\centering
    \normalsize\scshape Vedran Men\dj u\v{s}i\'c\par
    \vspace{2pt}\normalfont\small
    \href{mailto:vedranmendusic@gmail.com}{\texttt{vedranmendusic@gmail.com}}\par
  \end{minipage}\hfill
  \begin{minipage}[t]{.48\linewidth}\centering
    \normalsize\scshape Santiago Pineda Montoya\par
    \vspace{2pt}\normalfont\small
    \href{mailto:sapinedamo@unal.edu.co}{\texttt{sapinedamo@unal.edu.co}}\par
  \end{minipage}\par\endgroup}
\makeatother
\date{December 18, 2026}
\subjclass[2020]{Primary 11A07, 11B65. Secondary 11G15, 11S80, 33C20, 39A06}
\keywords{Supercongruence, hypergeometric sum, Smith normal form, complex multiplication, Frobenius, Fricke group}
\begin{abstract}
For the quartic factorial ratio $(4n)!/(n!)^4$, reducing a polynomial weight to an affine remainder and a boundary term can introduce a denominator. For split monic pairs of equal degree over $\Zp$ with nonzero pivots, we compute the elementary divisors of the reduction map. The largest pivot valuation gives the exact simultaneous loss. For the quartic ratio at odd primes, the affine remainder alone loses at most one digit. For five cubic Fricke families we use the digit--crystalline comparison to prove a boundary identity at every prefix at good unramified places with $p>7$ and $p\nmid D$, where $-D$ is the CM discriminant. Its valuation is exact at all fifteen branch places.

At each height $r$, a single series $F_r(p\alpha^2)$ gives the normalized defect for all rational admissible lifts of a fixed prime and sign. For $p\ge11$, both signs occur on the branch disc precisely when $p\equiv5,7\pmod8$. We determine the exact distance between two defects and the least interpolation degrees on the cubic lifts at $13$ and $37$. The first digit is the ratio of two evaluations of the same Smith column that accounts for the denominator of the affine remainder. Its universal nonvanishing remains open. We describe the extra divisibility that would occur at a zero. Finally, for integral weights on the punctured branch disc, the congruences at the heights $p^r$ recover the identity at every prefix. A CM conductor divisible by $p$ forces failure within three heights under the branch hypotheses.
\end{abstract}

\maketitle
\setcounter{tocdepth}{1}
\tableofcontents
\section{Introduction and main results}\label{intro}

For a polynomial weight $F$, consider the truncated sum
\begin{equation}\label{intro:sum}
 W_F(N;w)=\sum_{n=0}^{N-1}g_n w^n F(n),
 \qquad g_n=\frac{(4n)!}{(n!)^4}.
\end{equation}
The consecutive terms satisfy $(n+1)^3g_{n+1}=256B_4(n)g_n$, where
\[
 B_4(x)=(x+\tfrac14)(x+\tfrac12)(x+\tfrac34).
\]
Set $z=256w$, $TQ(x)=Q(x+1)$ and $K_z=x^3-zB_4(x)T$.
Summation of consecutive differences gives
\begin{equation}\label{tel}
 W_{K_zQ}(N;w)=-N^3g_N w^N Q(N).
\end{equation}
At $z=1$ each $F\in\Q[x]$ decomposes uniquely as $K_1Q+R$ with $R$ affine. Thus two moments and a boundary value suffice to recover the sum. The factor $N^3$ in \eqref{tel} makes the denominator of $Q$ decisive when $N$ is a power of a prime.

The denominator estimate in \cite[\S8.4, equation (8.2)]{I} adds the pivot valuations. At $p=13$ the successive nonunit pivots for reduction through degree $85$, up to units, come from
\[
 13,\quad39,\quad65,\quad91,\quad117,\quad143,\quad169.
\]
The sum of their valuations is eight. The coefficient of $x^{83}$ in the quotient of $x^{85}$ is $-2/169$, so at least two digits can be lost. Does the largest valuation suffice for every input? The elementary divisors give an affirmative answer for split products. At $13$ the remainder alone can lose just one digit, only in its constant term.

A second observation comes from the cubic Fricke series of Men\dj u\v{s}i\'c \cite{V1,V2}. Four of their CM parameters reduce to the same branch point modulo $13$. After normalization, the four differences between successive heights have a common first digit. At each height their variation modulo $13^k$ can be interpolated by one polynomial of degree at most $k-1$ in the square of the constant term of the weight. Why should this square distinguish the lifts, and why does the first digit forget the lift altogether?

The link with the denominator problem is the identity \eqref{tel}. Reducing the difference of two weighted sums to its boundary gives a formula at every prefix. Its first digit can be read from the same column that produces the denominator of the affine remainder. We first establish the denominator bound and the prefix identity (Sections~\ref{q:den} and~\ref{q:prefix}). We then use the identity to compare lifts and identify their common digit (Sections~\ref{q:lifts} and~\ref{q:digit}). Finally, Section~\ref{q:heights} asks whether the values at powers of $p$ alone recover the identity at all prefixes.

\subsection{Notation}\label{notations}
The valuation is normalized by $v_p(p)=1$ and $v_p(0)=+\infty$. A bar denotes reduction modulo $p$. For a finite unramified extension $L/\Qp$, write $\OO$ for its ring of integers and $\sigma$ for the automorphism lifting $a\mapsto a^p$ on the residue field. A restricted series has coefficients tending to zero $p$-adically. The notation $(a)_n$ denotes the rising factorial, with $(a)_0=1$.

\subsection{What denominator does reduction require?}\label{intro:smith}
Let $A,B\in\Zp[x]$ be monic of the same degree $d\ge2$. Put $K=A-BT$, $\delta=[x^{d-1}](A-B)$, and assume $\delta\notin\Z_{\ge0}$. This last condition excludes the vanishing of the pivot $\delta-j$ in degree $j$. Write $L_j=\Zp[x]_{\le j}$, with $L_j=0$ if $j<0$. For $J\ge0$ define
\begin{equation}\label{intro:coker}
 C_J=L_{J+d-1}/(K L_J+L_{d-2}).
\end{equation}
The smallest $e\ge0$ with $p^e C_J=0$ is precisely the worst simultaneous loss of precision in the quotient and remainder. Triangularity computes the length of $C_J$. A choice of integral bases is needed to compute its exponent.
\begin{mainthm}[Elementary divisors]\label{A}
Let $A,B\in\Zp[x]$ be monic of the same degree $d\ge2$, with $\delta=[x^{d-1}](A-B)\notin\Z_{\ge0}$. If both split into linear factors over $\Zp$, then for every $J\ge0$
\begin{equation}\label{intro:decomp}
 C_J\simeq\bigoplus_{j=0}^J\Zp/(\delta-j)\Zp.
\end{equation}
The bases diagonalizing the maps are compatible with increasing $J$. In particular, the optimal simultaneous loss is $\max_{0\le j\le J}v_p(\delta-j)$.
\end{mainthm}
The proof in Section~\ref{smith} constructs both integral bases. For $K_1$, $d=3$ and $\delta=-3/2$. At every odd prime and every degree bound $m\ge2$, Theorem~\ref{A} gives
\begin{equation}\label{intro:quartic}
 M_m=\max_{2\le k\le m}v_p(2k-1)=\lfloor\log_p(2m-1)\rfloor.
\end{equation}
At $p=13$ and $m=85$ one obtains $C_{83}\simeq(\Z/13\Z)^6\oplus\Z/169\Z$. In particular the proposed replacement of the sum in \cite[\S8.4, (8.2)]{I} by a maximum is sharp.

\subsubsection{The affine remainder}\label{intro:rem}
Suppose that $A=x^d$ and that the shifts in $B$ occur in pairs $a,1-a$ in $\Zp$, together with one $1/2$ in odd degree. Let $\cR F$ be the remainder of degree at most $d-2$ in $F=K\cQ F+\cR F$. At $d=3$ the shifts are $a,1/2,1-a$. Define
\begin{equation}\label{intro:hasse}
 \cH(z)=\sum_{n=0}^{p-1}\overline{\frac{(a)_n(1/2)_n(1-a)_n}{(n!)^3}}z^n,
 \qquad \theta=z\frac{d}{dz}.
\end{equation}
\begin{prop}[The integral remainder]\label{B}
For odd $p$, the smallest $c\ge0$ such that $p^c\cR(\Zp[x])\subseteq L_{d-2}$ is
\[
 c=\left\lceil\log_p\!\left(\frac{d}{\gcd(2,d)}\right)\right\rceil.
\]
For $d=3$ and $p\ge5$, the row $(\cH(1),\theta\cH(1))$ is nonzero and
\[
 \cR(\Zp[x])=\left\{r_0+r_1x\in p^{-1}L_1\ \middle|\
 \cH(1)\overline{pr_0}+\theta\cH(1)\overline{pr_1}=0\right\}.
\]
\end{prop}

Propositions~\ref{remth} and~\ref{hasse} prove the two assertions. At $a=1/4$ and $p=13$ the Hasse row is $(0,1)$, so the slope of every affine remainder is integral. Only its constant term can lose a digit. The uniform bound extends the remainder map to the closed unit disc. Section~\ref{analytic} identifies the two continuous periods detecting this remainder.

\subsection{Which identity holds for every prefix of the five cubic series?}\label{intro:cm}
The CM values in Table~\ref{cmdata} specify the weights without a choice of a complex square root. Here $\tau_D=(1+\sqrt{-D})/2$ in the upper half-plane, $j$ is the modular invariant, $E_k$ is the normalized Eisenstein series of weight $k$ and
\[
 s_D=\frac{E_2^*(\tau_D)E_4(\tau_D)}{E_6(\tau_D)},\qquad
 E_2^*(\tau)=E_2(\tau)-\frac{3}{\pi\operatorname{Im}\tau}.
\]
\begin{table}[htbp]
\caption{Cubic parameters from \cite{V2} and CM values from \cite[Table 5]{CG}. Replacing $\tau_D$ by $\tau_D-1$ leaves $s_D$ unchanged by periodicity.}\label{cmdata}
\centering\small
\begin{tabular}{@{}lrrrrr@{}}
\toprule
$-D$ & $-11$ & $-19$ & $-43$ & $-67$ & $-163$\\
\midrule
$m_D=\sqrt[3]{-j(\tau_D)}$ &32&96&960&5280&640320\\
$s_D$ & $32/77$ & $32/57$ & $640/903$ & $33440/43617$ & $77265280/90856689$\\
\bottomrule
\end{tabular}
\end{table}

Choose any root $t$ of $P_D(Y)=(Y+256)^3+m_D^3Y^2$. Set
\begin{align}
 u&=\frac{t}{t+64},\qquad b=2u-1,\qquad
 w=\frac{t}{(t+64)^2},\qquad z=256w=1-b^2,\label{intro:params}\\
 6\alpha&=\frac{t-128}{t+64}-s_D\frac{t-512}{t+256},
 \qquad f(x)=\alpha+bx.\label{intro:alpha}
\end{align}
The weight in \eqref{intro:alpha} is the algebraic part of the linear form in the Ramanujan--Sato series. The identity
\[
 (t+256)^3-1728t^2=(t-512)^2(t+64)
\]
reduces the expression in \eqref{alphadef} to \eqref{intro:alpha} when $C_*=(j(\tau_D)-1728)s_D$. Write $W(N)=W_f(N;w)$ and $S_r=W(p^r)$, so $S_0=\alpha$. Assume $p>7$, $p\nmid D$, $t\in L$ and $t+64\in\OO^\times$. Then $t,w$ are units since $P_D$ is monic with constant coefficient $2^{24}$. The integrality of $\alpha$ follows from the CM projector in Section~\ref{allcm}. Put $\chi=(\frac{-D}{p})$. The two cases in the definition
\begin{equation}\label{intro:v}
 v=\begin{cases}
 \sigma(w)&\text{if } b\in\OO^\times,\\
 1/256&\text{if } b\in p\OO
 \end{cases}
\end{equation}
correspond to regular reduction and to the branch disc, respectively.

\begin{mainthm}[A formula for every prefix]\label{C}
Let $-D$ be one of the five discriminants in Table~\ref{cmdata}. Suppose $p>7$, $p\nmid D$, and $L/\Qp$ is finite unramified with arithmetic Frobenius $\sigma$. For any root $t\in L$ of $P_D$ with $t+64\in\OO^\times$, take the weight in \eqref{intro:alpha}, $\chi=\leg{-D}{p}$ and $v$ as in \eqref{intro:v}. There is a series $J\in\OO\langle x\rangle$ whose reduction modulo $p$ is constant and such that, for every $n\ge1$,
\begin{equation}\label{intro:prefix}
 W(pn)-\chi p\,\sigma(W(n))=-p^3n^3g_n v^n J(n).
\end{equation}
In particular $S_r\equiv\chi p\,\sigma(S_{r-1})\pmod{p^{3r}}$ for $r\ge1$. If $v_p(S_1-\chi p\,\sigma(\alpha))=3$, then
\begin{equation}\label{intro:val}
 v_p\big(W(pn)-\chi p\,\sigma(W(n))\big)=3+3v_p(n)+v_p(g_n)
 \qquad(n\ge1).
\end{equation}
\end{mainthm}
The proof uses the digit--crystalline comparison in \cite{I}. Section~\ref{inputs} specifies the inputs and explains the passage from the fibre over $w^p$ to that over $\sigma(w)$. Proposition~\ref{main} treats discriminant $-163$, Corollary~\ref{corcm} constructs the normalized weight intrinsically and Corollary~\ref{fifteen} completes the proof for the five cubic fibres. When $L=\Qp$, the shorter sum is fixed by $\sigma$. At $D=163$ and $p=41$ the cubic is irreducible modulo $p$. Omitting $\sigma$ reduces the valuation at $n=1$ from three to one (Section~\ref{etaletests}).

\subsubsection{Sharpness at the branch places}\label{intro:digits}
Two different discriminants can give the same reduction $t\equiv64\bmod p$. For instance this happens at $p=13$ for $D=11,19,67,163$. The question is how much of the difference between consecutive heights remembers the CM lift.

For the five cubics, the branch places are the simple roots $t\equiv64\bmod p$ listed in Table~\ref{branchplaces}. They are rational over $\Qp$ and have $\chi=-1$ and $\alpha\in\Zp^\times$. For any such lift define
\begin{equation}\label{intro:defect}
 D_r(u)=\frac{S_r+p S_{r-1}}{p^{3r}\alpha},\qquad
 \mu_p=\frac{-1-p^{-1}\sum_{n=0}^{p-1}g_n256^{-n}}
                  {\sum_{n=0}^{p-1}n g_n256^{-n}}\bmod p .
\end{equation}
Proposition~\ref{residue} proves that the first sum is in $p\Zp$ and the denominator defining $\mu_p$ is a unit.
\begin{cor}[Variation of the first two digits]\label{D}
At all fifteen branch places of Table~\ref{branchplaces}, \eqref{intro:val} holds. The normalized defects satisfy
\begin{equation}\label{intro:stationary}
 D_r(u)\in\Zp^\times,\qquad D_{r+1}(u)\equiv D_r(u)\pmod{p^r}\qquad(r\ge1).
\end{equation}
For two of these lifts at the same prime, with constant terms $\alpha_1,\alpha_2$,
\begin{equation}\label{intro:two}
 D_r(u_1)-D_r(u_2)\equiv
 -\frac{p\mu_p^3}{16}(\alpha_1^2-\alpha_2^2)\pmod{p^2}
 \qquad(r\ge1).
\end{equation}
\end{cor}
For $p=13$ the common first digit is $-1$ modulo $13$ and the coefficient of $\alpha_1^2-\alpha_2^2$ after division by $13$ is $9$ modulo $13$. At height one the lifts for $D=11$ and $19$ give $12$ and $129$ modulo $169$. This example shows why the second digit requires the constant term of the weight. Propositions~\ref{residue} and~\ref{second} treat arbitrary rational lifts satisfying the CM hypotheses, with either sign. Proposition~\ref{stability} proves \eqref{intro:stationary} together with the finite unit calculation in Corollary~\ref{fifteen}.

\subsection{Which signs occur, and how do the defects distinguish lifts?}\label{intro:all}
At $z=1$ write $\cR$ for the affine remainder of $K_1$. The two classes $1,x$ survive in the separated quotient of Section~\ref{analytic}. Let $v=1/256$ and set
\[
 U_z(x)=\exp(x\log z),\qquad
 \mathcal D F(x)=v^{(p-1)x}\sum_{i=0}^{p-1}v^i\Phi_i(x) F(px+i).
\]
Here $z\in1+p\Zp$, powers of $v^{p-1}$ use the same exponential, and $\Phi_i$ interpolates $g_{pn+i}/g_n$ at integers $n\ge0$ as in Section~\ref{inputs}. The rows of $M$ are the coefficients of $\cR(\mathcal D1)$ and $\cR(\mathcal D x)$ in that order. For $\alpha\in\Zp\setminus\{0\}$ and $b\in p\Zp$, put $z=1-b^2$, $w=vz$, $f=\alpha+bx$. Call the pair admissible for the sign $\chi$ if
\[
 \cR\big((\mathcal D-\chi p)U_z f\big)=0.
\]
As before $S_r=W_f(p^r;w)$. Admissibility imposes two scalar equations and makes sense without a CM point.

\begin{mainthm}[Central spectrum and variation of the weight]\label{E}
Let $p\ge11$ and $\chi\in\{1,-1\}$. Using the comparison in Section~\ref{inputs}, one has
\begin{equation}\label{intro:central}
 \det(M-\chi pI)=0\quad\Longleftrightarrow\quad p\equiv5,7\pmod8 .
\end{equation}
Exactly at these primes, for each nonzero $\alpha\in\Zp$ there is a unique admissible $b$. One has $M^2=p^2I$ and $v_p(b)=1+v_p(\alpha)$. At every height $r\ge1$ a single series $F_r(T)\in\Zp[[T]]$, depending only on $p,\chi,r$, gives
\[
 D_r(\alpha):=\frac{S_r-\chi p S_{r-1}}{p^{3r}\alpha}=F_r(p\alpha^2),
 \qquad F_{r+1}-F_r\in p^r\Zp[[T]] .
\]
At fixed prime and sign the exact separation is
\begin{equation}\label{intro:separation}
 v_p(D_r(\alpha_1)-D_r(\alpha_2))=1+v_p(\alpha_1^2-\alpha_2^2).
\end{equation}
\end{mainthm}

In particular, if $F_r(T)=\sum_{j\ge0} f_{r,j} T^j$, then
\[
 P_{r,k}(X)=\sum_{j=0}^{k-1}p^j f_{r,j}X^j
\]
gives $D_r(\alpha)$ modulo $p^k$ at $X=\alpha^2$ for every admissible lift of the fixed prime and sign. The degree bound is independent of height, and a single polynomial works at all heights $r\ge k$. Proposition~\ref{fi:minimal} determines how much degree is actually needed on the four cubic lifts at $13$ and the three at $37$.

For a rational cubic branch lift with $\chi=-1$, $D_r(\alpha)$ agrees with $D_r(u)$ in \eqref{intro:defect}. Thus the defect modulo $p^k$ determines $\alpha^2$ modulo $p^{k-1}$ for fixed $p$ and $\chi$. At $p=13$, the squared weights for discriminants $-19$ and $-163$ differ by $13$ modulo $13^2$. Their defects agree to two digits at every height. In that order their difference is $9\cdot13^2$ modulo $13^3$ (Example~\ref{fi:pair}).

Proposition~\ref{allprec:thm} constructs $F_r$ and Corollary~\ref{iso} gives the distance formula. Proposition~\ref{det} reduces existence to the determinant in \eqref{intro:central}. Lemma~\ref{centraldual} continues the two even periods through the centre, where Proposition~\ref{exist4} computes the characteristic polynomial. This classifies analytic weights. The CM projectors give particular members of this family.

\subsection{What determines the first digit, and can it vanish?}
For $p\equiv5,7\bmod8$, $p\ge11$, put $H_0=\sum_{n=0}^{p-1} n g_n256^{-n}$ and $\mu_-=-1/\overline{H_0}$. The first digit of $D_r$ is $-3\kappa_p/32$, independent of $\chi$, $r$ and $\alpha$. The criterion of Proposition~\ref{k4:short}, with $q_p(2)=(2^{p-1}-1)/p$, reads
\[
 \frac{\kappa_p}{2\mu_-}=1-2q_p(2)+
 \sum_{j=1}^{\lfloor p/8\rfloor}
 \frac{\binom{2j}{j}^2}{16^j}\left(\frac1{2j}+\frac1{2j+1}\right)
 \quad\text{in }\Fp.
\]
This computation is independent of the crystalline comparison. The same digit is the ratio of the values at zero and one of a single polynomial from the proof of Theorem~\ref{A} (Proposition~\ref{col5:exception}). This identifies the part of the Smith calculation that controls the endpoint.

For a nonzero admissible weight on the branch disc, a nonzero digit fixes every prefix valuation. Even if a zero occurs, Proposition~\ref{k5:zeros} describes all extra divisibility by the distance of the squared weight to an analytic function of the prefix index. The search in Section~\ref{checks5} found no zeros among the $2\,880\,938$ eligible primes below $10^8$. Whether $\kappa_p$ is nonzero for every eligible prime remains open. The sharpness assertion in Corollary~\ref{D} uses only the ten prime residues attached to the fifteen listed branch places.

\subsection{When do the height congruences imply the full prefix law?}
Let $L/\Qp$ be finite, let $\sigma$ be a specified $\Qp$-automorphism of $L$, and write $\mathfrak m$ for the maximal ideal of $\OO$. For $p\ge11$, $\alpha\in\OO$ and $0\ne b\in\mathfrak m$, Corollaries~\ref{ram5:full} and~\ref{ht5:heights} show that
\[
 S_r-\chi p\,\sigma(S_{r-1})\in p^{3r}\OO\quad(r\ge1)
\]
is equivalent to the normalized boundary identity for all prefixes. Two consecutive vectors of moments have determinant of valuation $2r$ at heights $r,r+1$. This recovers the two coordinates of the remainder from the tower (Lemma~\ref{ht5:det}).

There are two explicit limits to this law. At a CM point on the punctured branch disc whose endomorphism order has conductor divisible by $p$, one of the first three heights violates the bound, even when denominators in the constant weight are allowed (Corollaries~\ref{ram5:conductor} and~\ref{ht5:conductor}). For the five original cubics, exactly four places satisfying $p>7$ and $p\nmid D$ have $t+64$ a nonunit. At each, the original height defect has valuation $3r+2-4p^r$ for every $r\ge1$ (Proposition~\ref{polelaw}).

\subsection{Relation with previous work}
The polynomial reduction of Chen, Huang, Kauers and Li \cite[\S4.2]{CHKL} determines the residual degrees over a field. Hou, Mu and Zeilberger \cite[Theorems 4.2 and 4.3]{HMZ} preserve parity in their reduction and give an explicit product of denominators for powers of $(\alpha)_k/k!$. Theorem~\ref{A} determines the optimal local denominator in the full split reduction, including operators with unequal lists of shifts.

On the modular side, Beukers \cite[Theorem 1.26 in the preprint]{Beukers} obtains a weighted Chudnovsky congruence up to sign modulo $p^3$ at split primes under a norm hypothesis. Men\dj u\v{s}i\'c \cite{V1,V2} gives the cubic series at discriminant $-163$, the exact level-two transport of the complex linear form and the classification in Table~\ref{cmdata}. Truncation need not commute with a modular change of variable. Theorem~\ref{C} uses the complex identity to identify the class of the weight. The finite sums are then compared by a difference identity.

The stationary transfer of Pineda Montoya \cite{I} supplies the comparison with Frobenius, including the continuation at the branch. The regular calculation in \cite[Proposition 5.1]{II} treats a rational base. In the cubic setting the shorter sum can belong to a different fibre. Formula~\eqref{intro:prefix} accounts for this change, and \eqref{intro:two} compares distinct lifts at the branch. The elementary divisor results and the two-period description in Section~\ref{q:den} are independent of the crystalline comparison.

\section*{Proof strategy and dependencies}\label{method}
The construction of the Smith bases starts with one column. For $q=p^{v_p(\delta-j)}$, strings of linear factors give a monic solution of $KH=0$ modulo $q$. Multiplication or monic division by a power of the translation-invariant polynomial $\prod_{i=0}^{q-1}(x-i)$ adjusts its degree to $j$. In the division case the error terms lie in low degree. Keeping these terms gives the remainder lattice in Proposition~\ref{B} and the column used in Proposition~\ref{col5:exception}.

For the CM weight, the elliptic period and its derivative identify the class of the affine form with the product of the two CM eigenvectors. The alternating pairing gives its Frobenius multiplier, including the sign when the lines are exchanged. Removing the last base-$p$ digit from the sum leaves a class with zero period. On the branch disc an exponential change of weight first moves the problem to $z=1$. Theorem~\ref{A} controls the denominator in high degree, and a translation identity supplies the extra precision in degrees two and three. Telescoping gives \eqref{intro:prefix}.

\begin{figure}[htbp]
\centering
\begin{tikzpicture}[x=1mm,y=1mm]
\node[input] (u) at (0,0) {Quartic Hasse value\\\cite{Sun}, Lemma~\ref{sunvalue}};
\node[paper] (v) at (51,0) {Division and periods\\\ref{hasse}, \ref{dag}, \S\ref{analytic}};
\node[input] (w) at (102,0) {Frobenius and isogeny\\\cite{I,BRSTT}};
\node[paper] (i) at (0,-23) {Primitive weights\\\ref{scale}, \ref{allprec:thm}, \ref{iso}};
\node[paper] (j) at (51,-23) {Existence criterion\\Proposition~\ref{det}};
\node[paper] (k) at (102,-23) {Even dual and spectrum\\\ref{centraldual}, \ref{exist4}};
\node[paper] (a) at (0,-46) {Smith column and digit\\\ref{k4:primitive}, \ref{col5:exception}, \ref{k4:sum}, \ref{k4:short}};
\node[core] (b) at (51,-46) {\textbf{Signs and separation}\\Theorem~\ref{E}};
\node[paper] (c) at (102,-46) {Consecutive heights\\Lemma~\ref{ht5:det}};
\node[paper] (d) at (0,-69) {Possible zeros\\\ref{k5:bound}, \ref{k5:jets}, \ref{k5:zeros}};
\node[paper] (e) at (51,-69) {Conjugate weights\\\ref{ram4:matrix}, \ref{ram4:orbit}, \ref{ram4:series}};
\node[core] (f) at (102,-69) {\textbf{Converse}\\\ref{ram5:blocks}, \ref{ram5:full}, \ref{ht5:edge}, \ref{ht5:heights}};
\draw[dep] (u)--(i);
\draw[dep] (v.south west)--(i.north east);
\draw[dep] (v.south east)--(k.north west);
\draw[dep] (w)--(k);
\draw[dep] (i)--(j);
\draw[dep] (j)--(b);
\draw[dep] (k.south west)--(b.north east);
\draw[dep] (k)--(c);
\draw[dep] (a)--(d);
\draw[dep] (b)--(e);
\draw[dep] (e)--(d);
\draw[dep] (e)--(f);
\draw[dep] (c)--(f);
\end{tikzpicture}
\caption{The central quotient and its applications. The column in Proposition~\ref{hasse} also enters \ref{col5:exception}. The central calculation and Theorem~\ref{E}, with the cubic data and stabilization, yield \ref{centralslope}--\ref{fi:minimal}. The conductor tests \ref{ram5:conductor}, \ref{ht5:conductor} use \ref{jets}, \ref{ram5:blocks}, \ref{ht5:edge} and the CM radii from \cite{HMRL,GK}. Proposition~\ref{polelaw} treats poles directly. The converse is independent of universal nonvanishing.}\label{fig:converse}
\end{figure}
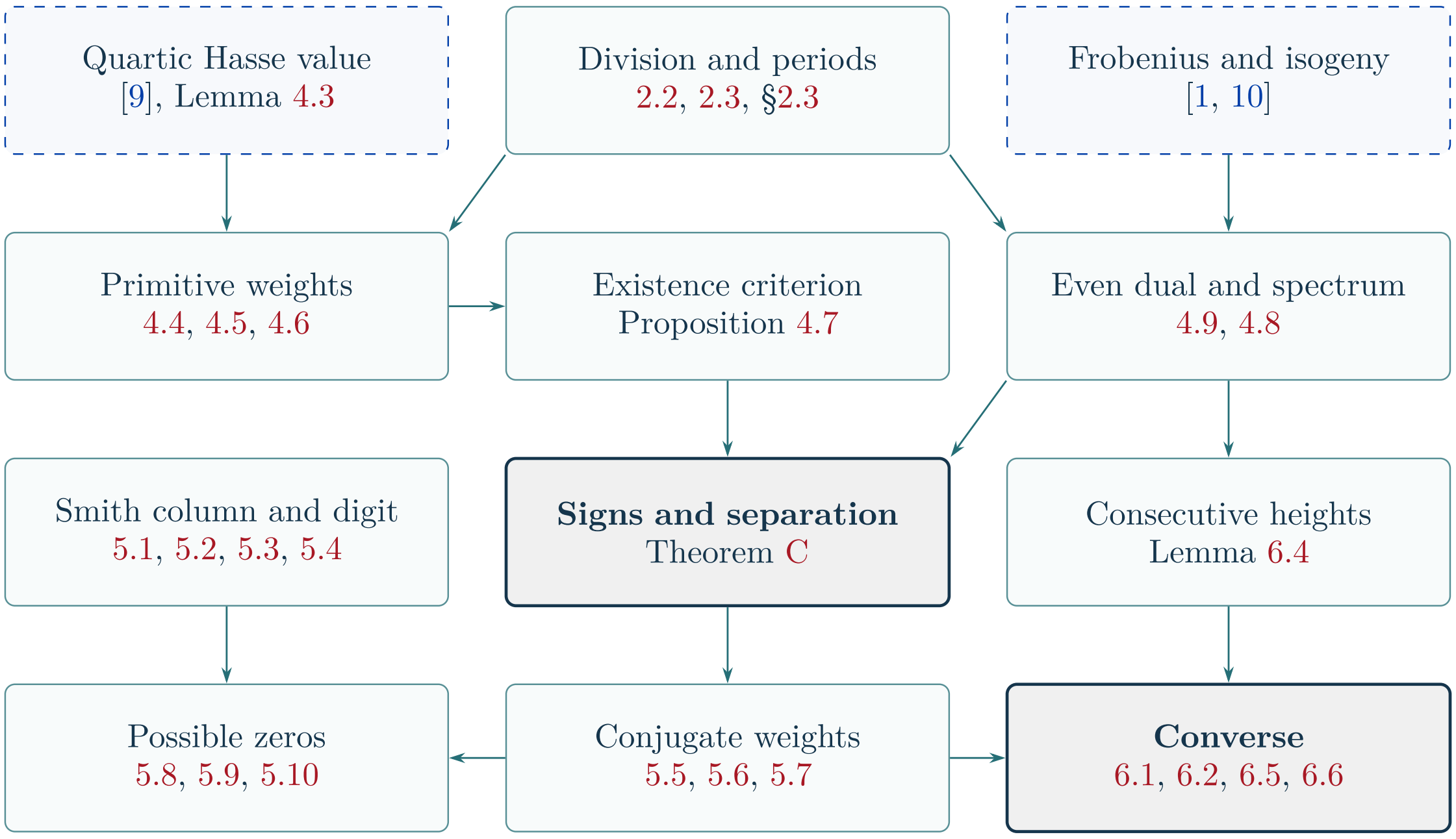

For the variation in Theorem~\ref{E}, write $Y=b^2/p$ and $C=b/(p\alpha)$. The constant coordinate of the remainder determines $C$ as a series in $Y$. Substituting in $Y=p\alpha^2C^2$ yields the parameter $p\alpha^2$. A congruence of Sun \cite{Sun} ensures that the linear coefficient of $F_r$ is a unit. Existence uses the two even periods at the central fibre. A degree-two isogeny acts with opposite signs on the differential and its transverse derivative, allowing one to compute the determinant in \eqref{intro:central}. The nonzero constant residue of the boundary gives the exact valuation for each of the fifteen places. For the converse at arbitrary integral weights, the determinant of two successive moment vectors separates the two remainder coordinates. The two uses of the boundary are shown in Figures~\ref{fig:proof} and~\ref{fig:converse}.

\begin{figure}[htbp]
\centering
\begin{tikzpicture}[x=1mm,y=1mm]
\node[core] (a) at (0,0) {\textbf{Smith bases}\\Theorem~\ref{A}};
\node[input] (b) at (51,0) {Digit comparison\\\cite[\S\S6, 8]{I}};
\node[input] (c) at (102,0) {Fricke and CM data\\\cite{V1,V2,CG}};
\node[paper] (d) at (0,-23) {Integral division\\\ref{remth}, \ref{hasse}, \ref{dag}};
\node[paper] (e) at (51,-23) {Trace and mixed sign\\\S\ref{inputs}, \eqref{geosign}};
\node[paper] (f) at (102,-23) {CM projector\\Lemma~\ref{mixedlemma}};
\node[paper] (g) at (0,-46) {Branch estimate\\Lemma~\ref{branch}};
\node[paper] (h) at (51,-46) {Boundary on CM fibres\\\ref{main}, \ref{corcm}};
\node[check] (i) at (102,-46) {Fifteen places\\Tables~\ref{branchplaces}, \ref{kappatable}};
\node[paper] (j) at (0,-69) {First residue\\Proposition~\ref{residue}};
\node[core] (k) at (51,-69) {\textbf{Every prefix}\\Theorem~\ref{C}, Cor.~\ref{fifteen}};
\node[paper] (l) at (102,-69) {First two digits\\\ref{second}, \ref{stability}, Cor.~\ref{D}};
\draw[dep] (a)--(d);
\draw[dep] (b)--(e);
\draw[dep] (c)--(f);
\draw[dep] (f)--(e);
\draw[dep] (d)--(g);
\draw[dep] (g)--(h);
\draw[dep] (e)--(h);
\draw[dep] (h.south west)--(j.north east);
\draw[dep] (h)--(k);
\draw[dep] (j)--(k);
\draw[test] (i.south west)--(k.north east);
\draw[dep] (k)--(l);
\end{tikzpicture}
\caption{From division to the cubic fibres. Arrows point from input to consequence. Heavy outlines mark principal conclusions, dashed blue boxes indicate external inputs, and the brown arrow supplies the finite check for sharpness. The prefix identity itself follows from the middle column and the branch estimate.}\label{fig:proof}
\end{figure}
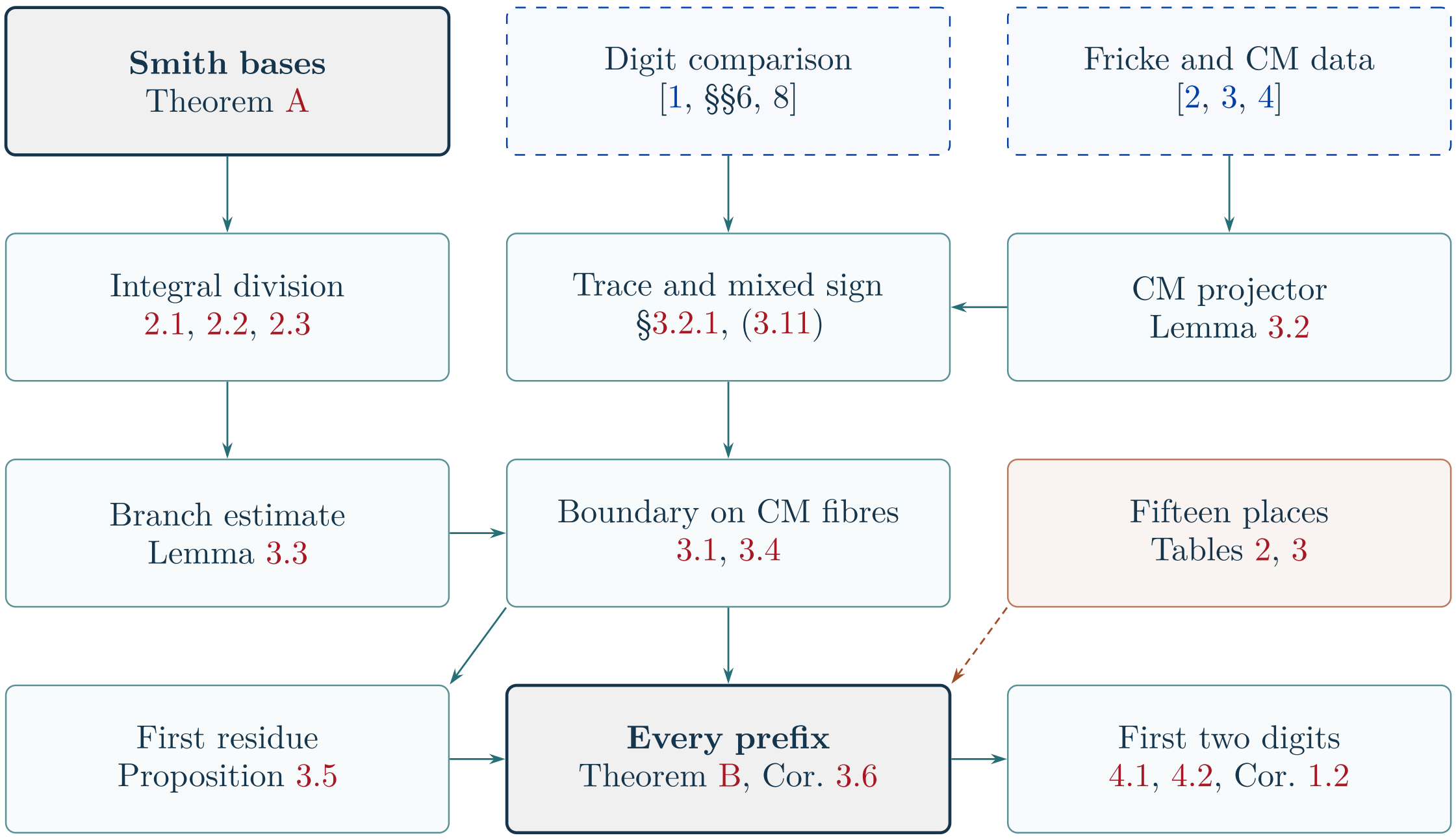

\section{Does the largest pivot valuation suffice for split operators?}\label{q:den}
For $K=A-BT$ there are two different integral questions. The inverse of the projected difference map gives the polynomial quotient. Recovering the omitted low-degree terms gives the remainder, whose denominator can be smaller. We compute both losses. The column left over by this projection will be used again in Section~\ref{q:digit}.

\subsection{Smith invariants of the filtered difference map}\label{smith}
The two bases in Theorem~\ref{A} can be constructed one degree at a time. Recall that $L_j=\Zp[x]_{\le j}$ with $L_j=0$ for $j<0$. Let $A,B$ be monic in $\Zp[x]$ of the same degree $d\ge2$, and put
\[
 K=A-BT,\qquad \delta=[x^{d-1}](A-B),\qquad
 K_J:L_J\longrightarrow L_{J+d-1}/L_{d-2},\quad P\longmapsto [KP].
\]
Throughout Section~\ref{q:den} assume $\delta\notin\Z_{\ge0}$. Indeed the coefficient in degree $j+d-1$ of $Kx^j$ is $\delta-j$. Thus $K_J$ becomes invertible over $\Qp$. For $F\in \Qp[x]$ write $F=K\cQ F+\cR F$ with $\deg\cR F\le d-2$. The representation is unique. Write $\pi$ for deletion of the terms in degrees below $d-1$.

The cokernel in \eqref{intro:coker} is
\[
 C_J=L_{J+d-1}/(K L_J+L_{d-2}).
\]
If its elementary divisors are $p^{a_i}$, including units, its length is $\sum_i a_i=\sum_{j=0}^J v_p(\delta-j)$ by triangularity. The least $e$ with $p^eC_J=0$ is $\max_i a_i$. It is exactly the worst simultaneous denominator loss of $\cQ,\cR$ on $L_{J+d-1}$, since a lift of the projected equation determines the low part by subtraction. More explicitly, if $p^eC_J=0$ and $F\in L_{J+d-1}$ then $p^eF=KP+R$ with $P\in L_J$ and $R\in L_{d-2}$. Uniqueness over $\Qp$ identifies these two integral polynomials with $p^e\cQ F$ and $p^e\cR F$. Conversely, if $p^e\cQ F$ is integral for every such $F$, the identity $p^e\cR F=p^eF-K(p^e\cQ F)$ gives precisely the required integral decomposition. Thus the quotient alone already detects the simultaneous loss.

\begin{proof}[Proof of Theorem~\ref{A}]
Write $A=\prod_{i=1}^d(x+a_i)$ and $B=\prod_{i=1}^d(x+b_i)$ with $a_i,b_i\in\Zp$.
Fix $j$ and write $q=q_j=p^{v_p(\delta-j)}$. For $q=1$ take $P_j=x^j$. Otherwise let $h_i(q)\in[0,q-1]$ represent $a_i-b_i$ modulo $q$, and put
\[
 H_q=\prod_i\prod_{k=1}^{h_i(q)}(x+a_i-k),\qquad
 \mathcal D_q=\prod_{k=0}^{q-1}(x-k),\qquad s_q=\deg H_q.
\]
Writing $H_{q,i}$ for the $i$th inner product, the identity $(x+a_i)H_{q,i}(x)=(x+a_i-h_i(q))H_{q,i}(x+1)$ gives $K H_q\equiv0\bmod q$. Translation permutes the residues in $\mathcal D_q$, so $T\mathcal D_q\equiv \mathcal D_q\bmod q$. These are polynomial congruences. More explicitly, multiplication of the $d$ string identities replaces each last factor $x+a_i-h_i(q)$ by $x+b_i$ modulo $q$. For the second congruence,
\[
 T\mathcal D_q-\mathcal D_q=q\prod_{k=0}^{q-2}(x-k).
\] In addition, $s_q\equiv\delta\equiv j\bmod q$.

If $s_q\le j$, put $P_j=H_q\mathcal D_q^{(j-s_q)/q}$. Otherwise divide
\begin{equation}\label{division}
 H_q=\mathcal D_q^kP_j+S,\qquad k=(s_q-j)/q,\qquad \deg S<kq .
\end{equation}
In either case $P_j$ is integral, monic and of degree $j$. In the division case $\mathcal D_q^k KP_j\equiv-KS\bmod q$ and $\deg KS\le kq+d-2$. Even over $\Z/q\Z$, multiplication by a monic polynomial raises the degree of a nonzero polynomial by exactly the degree of that factor. Consequently $\pi KP_j$ is divisible by $q$ in both cases. In detail, $\deg KS\le\deg S+d-1$ because the two terms of $KS$ have the same highest coefficient. If $KP_j$ has nonzero reduction modulo $q$ of degree $t$, its product with $\mathcal D_q^k$ has degree $t+kq$. Hence $t+kq\le kq+d-2$ and $t\le d-2$. This is exactly the projected divisibility needed here. The low coefficients can survive, as Section~\ref{rema} will show.

The polynomials $E_j=\pi KP_j/q_j$ are integral, of degree $j+d-1$, with unit leading coefficient $(\delta-j)/q_j$. The $P_j$ and $E_j$ give triangular integral bases in the source and projected target. The matrix in these bases is diagonal with entries $q_j$. Indeed every initial segment in either basis has determinant a unit relative to the corresponding monomials. More explicitly, for
\[
 F=\ell+\sum_{j=0}^J c_jE_j,\qquad \ell\in L_{d-2},\qquad c_j\in\Zp,
\]
one obtains
\begin{equation}\label{det4:columns}
 \cQ F=\sum_{j=0}^J \frac{c_j}{q_j}P_j,\qquad
 \cR F=\ell-\sum_{j=0}^J\frac{c_j}{q_j}(1-\pi)KP_j.
\end{equation}
This follows by subtracting $K\cQ F$ and inspecting each projected column. Taking $F=E_j$ shows that the loss $v_p(q_j)$ is attained, since $P_j$ is monic. Each choice in the construction depends only on the index $j$, so restricting from a larger cutoff gives the same bases. This proves Theorem~\ref{A}.
\end{proof}

For the quartic factorial ratio and odd $p$, $\delta=-3/2$. Thus for $m\ge2$ the optimal loss at degree $m$ is
\begin{equation}\label{log}
 M_m=\max_{2\le k\le m}v_p(2k-1)=\lfloor\log_p(2m-1)\rfloor .
\end{equation}
Take $M_0=M_1=0$. To see the equality with the floor in \eqref{log}, write $j=k-2$. Then $\delta-j=-(2k-1)/2$. If $e=\lfloor\log_p(2m-1)\rfloor\ge1$, the odd integer $p^e$ belongs to the list $3,5,\ldots,2m-1$ and no number in that list reaches $p^{e+1}$. If $e=0$ all entries are units. In degree $85$, the leading term of $K_1x^{83}$ is $-(169/2)x^{85}$. Hence the coefficient $-2/169$ in the quotient cannot be improved by lower-degree terms. The same two digits at $13$ suffice for arbitrary integral combinations of all the monomials through degree $85$. This local gain concerns high-degree division. The degree-eleven step in \cite[Theorem 8.8]{I} already used a one-digit bound.

\subsubsection{Four matrices with the same diagonal at three}\label{three:matrices}
At $p=3$ take $A=x^2-2$, $B_s=A(x+1)+3^s$ for $0\le s\le3$, and cutoff $J=52$. The reduction of $A$ is irreducible. In the monomial bases the $53\times53$ matrix of the projected operator is
\[
 (M_s)_{ij}=[x^{i+1}]\bigl(A(x)x^j-B_s(x)(x+1)^j\bigr),
 \qquad 0\le i,j\le52 .
\]
All four matrices are upper triangular with diagonal $-2,-3,\ldots,-54$. The largest diagonal valuation is $3$, and the sum is $v_3(54!)=26$. The actual denominator losses occupy four different values.

Put $d_0=54!$ and $U_s=d_0M_s^{-1}$, which is integral by the adjugate formula. If $m_s$ denotes the smallest valuation of a nonzero entry of $U_s$, the optimal loss equals $26-m_s$. Indeed the columns of $M_s^{-1}$ are the quotients for the monomial inputs in the projected space. The entries of $U_s$ are determined over the integers by $u_{ij}=0$ for $i>j$ and, for $i=j,j-1,\ldots,0$ in column $j$, by
\[
 u_{ij}=\frac{d_0\,\mathbf 1_{i=j}-\sum_{\ell=i+1}^j (M_s)_{i\ell}u_{\ell j}}{-(i+2)} .
\]
Evaluating this recurrence gives
\[
\begin{array}{c|rrrr}
 s & 0 & 1 & 2 & 3\\ \hline
 m_s & 0 & 17 & 22 & 23\\
 26-m_s & 26 & 9 & 4 & 3
\end{array}
\]
Thus even the full diagonal leaves the loss undetermined outside the splitting hypothesis. The quartic operator has split factors at every odd prime, so Theorem~\ref{A} supplies precisely the bound needed for its quotient.

\subsection{A sharp bound for the remainder alone}\label{rema}
The projection defining $C_J$ removes the low coefficients of $KP_j$. Recovering these coefficients is essential for the denominator of $\cR$. For symmetric shifts the strings at two consecutive precisions have compatible lengths. This yields a bound independent of $J$ and proves the first assertion of Proposition~\ref{B}.

Suppose $p$ is odd, $A=x^d$ and the shifts $b_i$ of $B$ occur in pairs $a,1-a$ with $a\in\Zp$, together with one $1/2$ if $d$ is odd. Thus $\delta=-d/2$. Write
\[
 g=\gcd(2,d),\quad D=d/g,\quad e=2/g,\quad c=\lceil\log_p D\rceil .
\]
\begin{prop}[Uniform remainder bound]\label{remth}
The smallest nonnegative integer $c'$ with $p^{c'}\cR(\Zp[x])\subseteq L_{d-2}$ is $c$. In particular for $d=3$ the affine remainder loses exactly one digit in the worst case, starting at degree $(p+1)/2$.
\end{prop}
\begin{proof}
\emph{Lengths and reduction to columns.}
The least nonnegative residues of $-a$ and $-(1-a)$ modulo an odd prime power $q$ sum to $q-1$. Indeed the sum is congruent to $-1$ and lies between zero and $2q-2$. A single $-1/2$ contributes $(q-1)/2$. Thus $s_q=d(q-1)/2=D(q-1)/e$. Use the bases of Theorem~\ref{A}. By \eqref{det4:columns} it suffices to show $KP_j/q_j\in p^{-c}\Zp[x]$ for every $j$.

\emph{The upper bound.} Suppose $q=q_j>p^c$ and set $h=q/p^c$. Since $q\mid ej+D$, the following inequalities hold.
\[
 j\ge(q-D)/e\ge D(h-1)/e=s_h .
\]
Here $ej+D$ is positive, so its divisibility by $q$ gives the first inequality. The second is equivalent to $q\ge Dh$, which follows from $q=p^ch$ and $p^c\ge D$.
In \eqref{division} the reductions modulo $h$ satisfy
\[
 H_q\equiv \mathcal D_h^{(s_q-s_h)/h}H_h,\qquad \mathcal D_q\equiv \mathcal D_h^{q/h}.
\]
To see this, write $h_i(q)=u_i h+h_i(h)$, where $h_i(q)$ is the length of the $i$th string in $H_q$. The complete blocks each reduce to $\mathcal D_h$ because their shifts range over all residues modulo $h$. The remaining $h_i(h)$ factors reduce to the $i$th string in $H_h$. Summing lengths gives $\sum_i u_i=(s_q-s_h)/h$. Applying the same block decomposition to $\mathcal D_q$ gives the second congruence. Thus $\mathcal D_q^k$ divides $H_q$ modulo $h$ because $s_q-s_h\ge kq$. Uniqueness of the remainder upon monic division modulo $h$ gives $S\equiv0\bmod h$. Applying $K$ to \eqref{division} and using $T\mathcal D_q\equiv\mathcal D_q\bmod h$ gives $\mathcal D_q^k KP_j\equiv0\bmod h$. A monic factor can be cancelled even in $(\Z/h\Z)[x]$, so $KP_j\equiv0\bmod h$. Since $q/h=p^c$, this gives the required bound. In the multiplication case $KP_j\equiv0\bmod q$ already. For $q\le p^c$ the required bound is automatic. Applying it to each $E_j$ proves the upper bound.

\emph{Optimality.}
For $c=0$ there is nothing further to show. Suppose $c>0$ and take $q=p^c$, $j=(q-D)/e$. This is nonnegative. For even $d$ one has $e=1$, and for odd $d$ both $q,D$ are odd, so $j$ is an integer. Since $\delta-j=-q/e$ with $p\nmid e$, one has $q_j=q$. Minimality of $c$ gives $q<pD$, hence $j<D(p-1)/e=s_p$. Every nonzero polynomial solution of $KP=0\bmod p$ has degree at least $s_p$. Indeed $P/H_p$ is translation invariant in $\Fp(x)$, where $H_p$ here denotes the string polynomial. Its finite poles could only lie in $\Fp$ and could not include zero, since all roots of $H_p$ are among $1,\ldots,p-1$. Translation forces the pole set to be empty. Thus $H_p\mid P$. This last assertion follows by writing $P/H_p$ in lowest terms. Every root of its denominator would be a finite pole, and the only possible translation orbit in $\Fp$ is the entire set $\Fp$. The absence of a pole at zero excludes it. In particular $KP_j$ is nonzero modulo $p$, and all its high coefficients vanish modulo $q$. The integral input $E_j$ has remainder $-(1-\pi)KP_j/q$ of loss exactly $c$. For $d=3$ this occurs at $j+2=(p+1)/2$, and all earlier pivots are units.
\end{proof}

\subsubsection{The Hasse line in the remainder lattice}
To prove the lattice assertion of Proposition~\ref{B}, let $d=3$, $B(x)=(x+a)(x+1/2)(x+1-a)$. The shift multiset is denoted by $\mathcal S$. Set $\theta=z\,d/dz$ and
\[
 C_n=\frac{\prod_{s\in\mathcal S}(s)_n}{(n!)^3},\qquad
 \cH(z)=\sum_{n=0}^{p-1}\bar C_n z^n,\quad
 \lambda=(\cH(1),\theta\cH(1)).
\]
Here $(s)_n$ is the rising factorial and a bar denotes reduction. The symbol $H_q$ continues to denote the string polynomial.
\begin{prop}[The exceptional line]\label{hasse}
For $p\ge5$, $\lambda\ne0$ and the exact lattice of remainders is
\[
 \cR(\Zp[x])=\{r_0+r_1x\in p^{-1}L_1:
 \lambda\,(\overline{pr_0},\overline{pr_1})^{\mathsf t}=0\}.
\]
It has index $p$ over $L_1$. At $a=1/4$, $p=13$ the row is $(0,1)$.
\end{prop}
\begin{proof}
\emph{The exceptional column.} In \eqref{det4:columns} a column with $q_j=1$ is integral. A column from the multiplication case satisfies $KP_j\equiv0\bmod q_j$ and is integral as well. Only one division column can contribute a denominator, as follows. For fixed $q=q_j>1$, the only possible division case is $j=(q-3)/2$, since $s_q=q+(q-3)/2$. Here $k=1$. If $q\ge p^2$ put $h=q/p$. Modulo $q$ the product $H_q$ contains $M=3(p-1)/2$ full blocks, each equal to $\mathcal D_h+hV$ for an integral $V$. As $h^2$ is zero modulo $q$, their product is divisible by $\mathcal D_h^{M-1}$. Also
\[
 \mathcal D_q=\prod_{i=0}^{p-1}\mathcal D_h(x-ih)\equiv \mathcal D_h^p\bmod q,
\]
since the first-order terms involve $h\sum_i i$ and $p$ is odd. Now $M-1\ge p$, so $S\equiv0\bmod q$ in \eqref{division}. More precisely the product of the full blocks equals
\[
 \mathcal D_h^M+h\mathcal D_h^{M-1}\sum_{\nu=1}^{M}V_\nu\pmod q.
\]
It is divisible modulo $q$ by $\mathcal D_h^p$, which is congruent to $\mathcal D_q$. Cancelling $\mathcal D_q$ in $\mathcal D_q KP_j\equiv-KS\bmod q$ now shows that the entire column $KP_j/q$ is integral. Only $j=(p-3)/2$ can contribute, and Proposition~\ref{remth} shows it does.

\emph{Identifying its direction.}
Define $\mathcal L(F)=\sum_{n=0}^{p-1}\bar C_n F(n)$ on $\Fp[x]$. The relation $n^3 C_n=B(n-1)C_{n-1}$ for $1\le n<p$ cancels all the interior terms of $\mathcal L(KP)$. The lower endpoint has factor $0^3$, and the upper endpoint has coefficient
\[
 C_{p-1}B(p-1)=\frac{\prod_{s\in\mathcal S}(s)_p}{((p-1)!)^3}\equiv0\bmod p .
\]
The restriction of $\mathcal L$ to affine polynomials is $\lambda$. For $j_*=(p-3)/2$, one has $q_{j_*}=p$ and $\pi KP_{j_*}\equiv0\bmod p$. Thus $\overline{p\cR E_{j_*}}=-\overline{KP_{j_*}}$ is a nonzero affine polynomial in $\ker\lambda$.

\emph{Nonvanishing of the row.}
The factor $(1/2)_n$ gives $\deg\cH\le(p-1)/2$ and $\cH(0)=1$. The same recurrence, including its upper endpoint, gives $(\theta^3-zB(\theta))\cH=0$. Suppose $\lambda=0$ and write $\cH=c_l(z-1)^l+\cdots$ with $c_l\ne0$ and $2\le l\le(p-1)/2$. Since $B(X)=X^3+\tfrac32 X^2+\cdots$, the only terms contributing to $(z-1)^{l-2}$ are $(1-z)\theta^3$ and $-\tfrac32z\theta^2$. Their combined coefficient is
\[
 -c_l l(l-1)\big((l-2)+\tfrac32\big)
   =-c_l l(l-1)(l-\tfrac12).
\]
It is nonzero since $1\le2l-1\le p-2$, a contradiction. Consequently the reduction map $r\mapsto\overline{pr}$ sends the remainder lattice onto the one-dimensional space $\ker\lambda$. Its kernel is exactly $L_1$, because every integral affine polynomial is its own remainder. This gives both the equality and the index. Directly at $13$ the nonzero coefficients are $1,7,8,10$ modulo $13$, giving the claimed row.
\end{proof}

\subsection{Analytic division and the two periods}\label{analytic}
The digit transfer used in Section~\ref{end} produces power series. The two bounds in Theorem~\ref{A} and Proposition~\ref{B} have different analytic consequences. The quotient may require a smaller radius, while the remainder for symmetric shifts extends continuously at radius one.

For real $\rho\ge1$ let $\A_\rho$ consist of series $\sum f_jx^j$ over $\Qp$ with $|f_j|_p\rho^j\to0$, in the weighted supremum norm. Put $\A^\dagger=\bigcup_{\rho>1}\A_\rho$. The subscript $1$ on $\A_1$ denotes the closed unit disc. The lattice in that algebra is $\Zp\langle x\rangle$.

\begin{prop}[Division and closure]\label{dag}
Under the hypotheses of Theorem~\ref{A}, the polynomial quotient has exact norm from radius $\rho$ to radius $\rho'$ ($1\le\rho'\le\rho$), allowing infinity,
\begin{equation}\label{norm}
 \rho^{-(d-1)}\sup_{j\ge0}p^{v_p(\delta-j)}(\rho'/\rho)^j .
\end{equation}
Division with low remainder on all of $\A^\dagger$ holds exactly when $\limsup_{j\to\infty}v_p(\delta-j)/j=0$. For symmetric shifts at odd primes the following sequence is exact and the quotient isomorphism holds.
\[
 0\longrightarrow\A^\dagger\xrightarrow{K}\A^\dagger
 \xrightarrow{\cR}\Qp[x]_{\le d-2}\longrightarrow0,\qquad
 \A_1/\overline{K\A_1}\simeq\Qp[x]_{\le d-2}.
\]
The image $K\A_1$ is not closed.
\end{prop}
\begin{proof}
\emph{Norm of the division map.}
For a polynomial basis vector of degree $j$ with unit leading coefficient and integral lower coefficients the norm is exactly $\rho^j$. Consequently a triangular change to such a basis is a contraction for the weighted coefficient norm. On each finite initial segment the inverse has the same triangularity and integrality, so it too is a contraction. The maps are isometries with compatible inverses. Passing to the completion, each $F\in\A_\rho$ therefore has a unique expansion
\[
 F=\ell+\sum_{j\ge0} c_j E_j,\quad \deg\ell\le d-2,\qquad
 \|F\|_\rho=\max\!\left(\|\ell\|_\rho,\sup_j|c_j|_p\rho^{j+d-1}\right),
\]
where $|c_j|_p\rho^{j+d-1}\to0$. The corresponding condition in the $P_j$ basis is $|c_j|_p\rho^j\to0$. Translation is an isometry by the binomial theorem applied to both shifts, hence $K$ is continuous at each radius. For any $Q=\sum b_jP_j\in\A_{\rho'}$, continuity and \eqref{det4:columns} give $\pi KQ=\sum q_j b_j E_j$. The equation $\pi KQ=\pi F$ forces $b_j=c_j/q_j$. For polynomials, taking the norm of each output coordinate relative to the input coordinate gives
\[
 \frac{|c_j/q_j|_p(\rho')^j}{|c_j|_p\rho^{j+d-1}}
 =\rho^{-(d-1)}p^{v_p(\delta-j)}(\rho'/\rho)^j\qquad(c_j\ne0).
\]
Testing on individual $E_j$ proves \eqref{norm}, including the possibility of an unbounded operator. A finite supremum also implies convergence of the output series for every $F\in\A_\rho$.

\emph{Overconvergence.} The stated growth condition permits every strict decrease of radius. Then $F-K\cQ F$ is low. If the condition fails, choose $\epsilon>0$ and infinitely many $j$ with $v_p(\delta-j)\ge\epsilon j$. On these indices take $c_j=p^{\lceil\epsilon j/2\rceil}$, zero elsewhere. The target is overconvergent but the preimage fails the coefficient test even at radius one.

\emph{The closed disc.}
For symmetric shifts $v_p(\delta-j)=v_p(d+2j)\le\log_p(d+2j)$ since $p$ is odd. This proves the radius condition. Uniqueness of the projected preimage gives injectivity and the identity on low polynomials gives surjectivity of $\cR$. Proposition~\ref{remth} extends $\cR$ to $\A_1$ with norm at most $p^c$. By continuity it kills the closure of $K\A_1$. Conversely, if $\cR F=0$, choose polynomials $F_i\to F$. Then
\[
 K\cQ F_i=F_i-\cR F_i\longrightarrow F.
\]
This identifies the kernel with the closure. The inclusion of the low polynomials provides a continuous inverse to the induced quotient isomorphism. To see strictness, choose increasing $j_i$ with $q_{j_i}$ tending to zero $p$-adically. Indeed the least nonnegative representatives of $\delta$ modulo $p^h$ form a nondecreasing sequence. A bounded sequence would be eventually constant and make $\delta$ a nonnegative integer. Take a strictly increasing subsequence. The sum $\sum_i KP_{j_i}$ converges because $\|KP_{j_i}\|_1\le p^c|q_{j_i}|_p$. Its projected preimage would have infinitely many coordinates equal to one. Injectivity follows from the same diagonal description.
\end{proof}

The radius condition is the one-sided type-one condition for $\sum_{j\ge0}x^j/(\delta-j)$ in the terminology of \cite{Ked}. The analogous condition on $-\delta$ is unnecessary here. A coefficient bound $v_p(f_j)\ge j/2-O(1)$ as in \cite[\S8.4]{I} places the series in every $\A_\rho$ with $1<\rho<p^{1/2}$. Formula \eqref{norm} permits any smaller positive slope in division.

\subsubsection{Two analytic periods}
For this subsection let $p$ be odd and allow any symmetric triple $a,1/2,1-a$ in $\Zp$ and write $K_z=x^3-zB(x)T$. The operator of \eqref{tel} is recovered at $a=1/4$. If $z$ and $1-z$ are units, the leading coefficient $1-z$ gives integral division with remainder of degree at most two by descending degrees and continuity. Indeed each elimination subtracts an integral multiple of a column with unit leading coefficient when the input is integral. Both maps thus have norm at most one on polynomials and extend to the completion. The identity $\cQ_z K_z=1$ on polynomials, where $\cQ_z$ is this quotient, extends as well. This also proves that $K_z\A_1$ is closed in the regular case.

If $z\in1+p\Zp$, multiplication by $U_z(x)=\exp(x\log z)$ and its inverse preserve the integral Tate lattice and are overconvergent. Indeed the valuation of the $j$th coefficient of either multiplier is at least $j-v_p(j!)\ge j(p-2)/(p-1)$. The relation $U_z(x+1)=zU_z(x)$ gives
\[
 U_z K_z=K_1 U_z.
\]
This identifies the separated quotient on this disc with the two-dimensional quotient at one. If $z\ne1$ on this disc, the polynomial quotient over $\Qp$ still has dimension three. Its map to the analytic quotient is onto for $p\ge5$. Indeed $\cR(U_z x^i)\equiv x^i\bmod pL_1$ for $i=0,1$ since the linear exponential term uses at most degree two with unit pivot $-3/2$, and the higher terms have valuation at least two before the one-digit loss. Thus exactly one polynomial class disappears upon this completion.

For a solution $y$ analytic near $z=1$ of $Ly=(\theta^3-zB(\theta))y=0$, define $\Lambda_y(F)=(F(\theta)y)(1)$ on polynomials. The identity $F(\theta)z=zF(\theta+1)$ shows $\Lambda_y(K_1P)=0$. In detail, applying $P(\theta)$ to $\theta^3y=zB(\theta)y$ and evaluating at one gives
\[
 (\theta^3P(\theta)y)(1)=(B(\theta)P(\theta+1)y)(1).
\]
Thus for $\cR F=r_0+r_1x$ one has $\Lambda_y(F)=r_0y(1)+r_1(\theta y)(1)$. Proposition~\ref{remth} makes this expression a bounded functional on $\A_1$. To display a basis, put $\xi=1-z$, $a_0=a/2$ and $b_0=(1-a)/2$. Define
\[
 f={}_2F_1(a_0,b_0;1/2;\xi),\qquad
 h={}_2F_1(1-a_0,1-b_0;3/2;\xi).
\]
Both series converge for $|\xi|_p<1$. Indeed $(c)_n/n!\in\Zp$ for $c\in\Zp$ by binomial interpolation. For $s=0,1$, the denominator ratio $(1/2+s)_n/n!$ equals $(2n+s)!/(4^n(n!)^2)$. Each $p^j$ in Legendre's formula contributes either zero or one to its valuation, since
$0\le\lfloor(2n+s)/p^j\rfloor-2\lfloor n/p^j\rfloor\le1$.
For $n\ge1$ the valuation is therefore at most $\lfloor\log_p(2n+s)\rfloor$. The coefficients of $f$ and $h$ have at most this logarithmic loss.

The Gauss equation in $z$ with parameters $a_0,b_0,1$ has independent solutions $f$ and $\xi^{1/2}h$ in this coordinate. Its symmetric square gives $L$ by Clausen's identity \cite[\S\S1, 3]{AVZ}. Explicitly, if $y''+P y'+Qy=0$, its products satisfy the equation with successive coefficients $1,3P,P'+4Q+2P^2,2Q'+4PQ$ in descending derivative order. Here $P=(1-\tfrac32 z)/(z(1-z))$ and $Q=-a_0b_0/(z(1-z))$. For clarity, writing $c=a(1-a)=4a_0b_0$, the coefficients of $L$ in descending ordinary derivative orders are
\[
 z^3(1-z),\quad 3z^2(1-\tfrac32 z),\quad z(1-(3+c)z),\quad -cz/2.
\]
Dividing these by the leading coefficient gives the displayed symmetric-square equation. The two analytic products $f^2,\xi h^2$ have initial matrix
\[
 \begin{pmatrix} 1&-4a_0b_0\\0&-1\end{pmatrix},
\]
since $f=1+2a_0b_0\xi+\cdots$ and $\theta=-(1-\xi)\partial_\xi$. Its determinant is $-1$. The third product is odd on the double cover. These two even periods give the full continuous annihilator by Proposition~\ref{dag}.

The conductor calculation in Corollary~\ref{ht5:conductor} requires one
further integrality statement in degree $p$.
\begin{lem}\label{jets}
For the quartic shifts $1/4,1/2,3/4$ and $p\ge5$, if
$\cH(1)=0$, then $\cR(x^p)\in\Zp[x]$.
\end{lem}
\begin{proof}
Write $V_j=\Fp[x]_{\le j}$ and reduce $K_1$ modulo $p$.
The projected map on $V_{p-2}$ has one-dimensional kernel spanned by the
column $\bar P_{(p-3)/2}$ of Theorem~\ref{A}. By the proof of
Proposition~\ref{hasse}, its image under the full operator $K_1$ is a
nonzero affine polynomial. Thus $K_1:V_{p-2}\to V_p$ is injective and
$V_p/K_1V_{p-2}$ has dimension two.

To describe its dual, work modulo $y^2$. Put
\[
 L_n(y)=\frac{(y+1/4)_n(y+1/2)_n(y+3/4)_n}{(y+1)_n^3},
 \qquad
 J_i(P)=[y^i]\sum_{n=0}^{p-1}L_n(y)P(n+y)\quad(i=0,1).
\]
Both functionals kill $K_1V_{p-2}$. Indeed, consecutive terms cancel
using $(n+y)^3L_n=B_4(n-1+y)L_{n-1}$. The boundary coefficients
$y^3$ and $B_4(p-1+y)L_{p-1}(y)$ vanish modulo $y^2$,
since each of the three completed numerator strings contains $y$.
For independence write $m=\lfloor p/4\rfloor$ and $h=(p-1)/2$.
The three indices at which a numerator factor first vanishes at $y=0$
are $m,h,p-1-m$, counting factors from zero. Hence $L_n(0)=0$ for
$n>m$, and $L_n(y)=0\bmod y^2$ for $n>h$. The polynomial
\[
 P(x)=\prod_{j=0}^{h}(x-j)\prod_{j=1}^{m}(x-j)
\]
has degree at most $p$ and satisfies $J_0(P)=0$, $J_1(P)=P'(0)\ne0$.
Also $J_0(x)=(\theta\cH)(1)\ne0$ by Proposition~\ref{hasse} and
$\cH(1)=0$. This proves independence.

By Proposition~\ref{remth}, the two coordinate functionals of
$p\cR$ are integral and their reductions on $V_p$ belong to this dual.
For every $n\in\Fp$ one has $(n+y)^p-(n+y)=-y\bmod y^2$.
Thus $J_0(x^p-x)=0$ and $J_1(x^p-x)=-\cH(1)=0$.
Both coordinates of $p\cR(x^p-x)$ are divisible by $p$. Since
$\cR x=x$, this proves the assertion.
\end{proof}

\section{Which identity holds for every prefix of the five cubic series?}\label{q:prefix}
At a branch place the change of variables $z=4u(1-u)$ has $z\equiv1\pmod p$. We transfer the CM weight to a difference equation at $z=1$, apply the integral division of Section~\ref{q:den}, and telescope. This keeps the boundary term as a function of the prefix length $n$. Evaluating its reduction once then gives the valuation at every $n$ when that reduction is a unit.

\subsection{The cubic Fricke fibre}\label{mainfr}
The discriminant $-163$ gives an explicit instance in which both local reductions occur. Set $B(x)=B_4(x)=(x+1/4)(x+1/2)(x+3/4)$. Write $P(T)=(T+256)^3+640320^3 T^2$, using $T$ as a polynomial variable here. Let $t$ be a root and set
\begin{equation}\label{frdefs}
 u=\frac{t}{t+64},\quad b=2u-1=\frac{t-64}{t+64},\quad
 z=4u(1-u)=1-b^2,\quad w=\frac{z}{256}=\frac{t}{(t+64)^2}.
\end{equation}
With $C_*=-223263987730882560$, define
\begin{align}
 12\alpha={}&4\frac{t^2+80t+1024}{(t+64)^2}-\frac{t+256}{t+64}-1
      -\frac{2C_*t^2}{(t+64)(t+256)(t-512)},\label{alphadef}\\
 f(x)={}&\alpha+bx,\qquad W(N)=\sum_{n=0}^{N-1}g_n w^n f(n),\qquad S_r=W(p^r).
 \label{raw}
\end{align}
These are the coefficients of \cite[(21)--(24)]{V1}. In particular $S_0=\alpha$. The complex prefactor $\sqrt{163}$ is omitted throughout. The sign of $b$ in \eqref{frdefs} specifies the algebraic square root on each branch.

\begin{prop}[The fibre of discriminant $-163$]\label{main}
Let $p>7$, $p\ne163$, and let $L/\Qp$ be finite unramified with arithmetic Frobenius $\sigma$. For $t\in L$ with $P(t)=0$, assume $t+64\in\OO^\times$ and $\alpha\in\OO$. With $\chi=\leg{-163}{p}$ and $v$ as in \eqref{intro:v}, the comparison of Section~\ref{inputs} gives a restricted integral series $J$ with constant reduction such that
\begin{equation}\label{prefix}
 W(pn)-\chi p\,\sigma W(n)=-p^3 n^3 g_n v^n J(n)\qquad(n\ge1).
\end{equation}
In particular $S_r-\chi p\,\sigma S_{r-1}\in p^{3r}\OO$. If $v_p(S_1-\chi p\,\sigma\alpha)=3$, then for $n,r\ge1$,
\begin{align}
 v_p(W(pn)-\chi p\,\sigma W(n))&=3+3v_p(n)+v_p(g_n),\label{all}\\
 v_p(S_r-\chi p\,\sigma S_{r-1})&=3r.\label{tower}
\end{align}
This equality criterion is met at the six branch places $t\equiv64\bmod p$ and at the regular place $t\equiv1\bmod17$. At every place covered by the proposition the leading residue is
\begin{equation}\label{leading}
 p^{-3r}(S_r-\chi p\,\sigma S_{r-1})\equiv-24\,\bar v^{\,p^{r-1}}\overline{J(0)}\pmod p .
\end{equation}
\end{prop}
This distinguishes the constant normalized endpoint from the action on the residue of the parameter. In degree one $\sigma$ acts trivially. In higher residue degree it acts on the parameter and on both coefficients of the affine weight.

\subsubsection{Local domain and exceptional points}
The constant coefficient of $P$ is $2^{24}$, so $t$ is a unit. Direct expansion gives
\begin{align*}
 P(-64)&=2^{18}3^6 7^2 11^2 19^2 127^2 163,\\
 P(64)&=2^{18}5^3 7^2\cdot13\cdot37\cdot101\cdot157\cdot277\cdot317 .
\end{align*}
The polynomial for $\alpha$ in \cite[(23)]{V1} is
\[
 668649972819460401Y^3+50012252033677839Y^2+1467Y-41450311432931.
\]
For a direct check, write the right side of \eqref{alphadef} over the common denominator $(t+64)^2(t+256)(t-512)$ and call its numerator $N$ and its denominator $B_*$. Substituting $Y=N/(12B_*)$ and multiplying by $(12B_*)^3$ gives a polynomial with zero remainder on division by $P$. The leading coefficient of the cubic in $Y$ is $3^6 7^2 11^2 19^2 127^2 163^2$. Hence $p\nmid 11\cdot19\cdot127\cdot163$ suffices for the unit and integrality requirements at every unramified root with $p>7$. In particular all roots meet the hypotheses in an unramified extension for $p>7$ outside $\{11,19,23,29,127,163\}$, since the discriminant of $P$ has no further prime divisor above seven. This last assertion follows by substituting the coefficients in the cubic discriminant.

The exceptional residue $64$ gives precisely the six large primes of $P(64)$ above. At each, $P'(64)\equiv-2^{12}5^2\,7\bmod p$. Hensel uniqueness forces $t\in\Qp$ even if initially chosen in $L$. Moreover $v_p(t-64)=1$, $v_p(1-z)=2$ and $\chi=-1$ by Euler's criterion. At $t=64$ the invariant $(t+256)^3/t^2$ equals $8000$. The elliptic model below remains smooth there, although the map from $u$ to $z$ ramifies.

\subsection{The affine form as a normalized mixed CM class}\label{mixed}
The purpose of the period calculation is to identify the algebraic class of the affine weight before any truncation. Consider
\[
 E_u:\ Y^2=X(X^2+X+u/4),\qquad \eta=dX/Y,\qquad
 \theta=\frac{u(1-u)}{1-2u}\frac{d}{du}.
\]
The discriminant is $u^2(1-u)$, $c_4=4(4-3u)$, and $j(E_u)=(t+256)^3/t^2$. In the second symmetric power, put $e_0=\eta^2$, $e_1=\nabla_\theta e_0$, $e_2=\nabla_\theta e_1$, writing forms for their classes. The calculation takes place in characteristic zero at $b\ne0$. In particular this basis is defined at each specified algebraic point even when $b$ is a nonunit.

\begin{lem}[Complex periods and normalization]\label{mixedlemma}
At the roots of $P$, the two classes $\eta$ and
\[
 \nu=\alpha\eta+2b\nabla_\theta\eta
\]
span the two distinct CM eigenlines. Their cup product is a nonzero rational constant independent of the conjugate root. The row $(\alpha,b,0)$ represents $\eta\nu$.
\end{lem}
\begin{proof}
First work at $\tau_0=(1+\sqrt{-163})/2$ with the cusp branch of the modular parameter $t=(\eta_{\rm Ded}(\tau)/\eta_{\rm Ded}(2\tau))^{24}$. Put $G=2E_2(2\tau)-E_2(\tau)$ and $D=(2\pi i)^{-1}d/d\tau$. The modular identities in \cite[(9)--(13), (18), (21)--(22)]{V1} give, locally for the first two and at $\tau_0$ for the last,
\begin{equation}\label{mod}
 D\log z=bG,\quad E_4/G^2=4-3u,\quad
 \alpha+\frac{DG}{G^2}=\frac1{2\pi\,\operatorname{Im}(\tau_0)G}.
\end{equation}
To verify the normalization, the functional identities of \cite{V1} give $E_4/G^2=(t+256)/(t+64)$ and $4E_4(2\tau)/G^2=5-E_4/G^2$. Also
\[
 \left(\frac{E_6}{G^3}\right)^2
 =\left(\frac{E_4}{G^2}\right)^3\left(1-\frac{1728}{j}\right)
 =\frac{(t-512)^2}{(t+64)^2}.
\]
At the cusp $t$ tends to infinity and $E_6/G^3$ tends to one. Thus the sign is positive for $(t-512)/(t+64)$, and the identity continues meromorphically. Consequently $s_D(t-512)/(t+256)=E_2^*/G$ at the CM point. Substituting in \eqref{intro:alpha} gives $12\alpha=2(t-128)/(t+64)-2E_2^*/G$. For the last identity of \eqref{mod}, Ramanujan's differential equation gives
$12 DG=G^2+2E_2 G+E_4-4E_4(2\tau)$. On adding the expression for $12\alpha$ the sum is $2(E_2-E_2^*)/G$, with $E_2^*=E_2-3/(\pi\operatorname{Im}\tau)$. The CM input is the value of $E_2^* E_4 E_6/\Delta$ in \eqref{alphadef}.

In a local flat homology frame the periods of $\eta$ are $\Omega(1,\tau)$. Indeed the modular function $j$ agrees with the elliptic invariant, and the base point is away from the two elliptic values, so cycles may be chosen locally with that ratio. The lattice invariant $g_2$ is a constant multiple of $E_4/\Omega^4$ by elliptic uniformization \cite[\S23.3]{DLMF}. Shifting $X$ by $1/3$ gives $g_2=4/3-u$ for the differential $dX/(2Y)$, changing only the constant for $\eta$. Hence $\Omega^2$ is a constant multiple of $G$ locally.
Indeed after fixing the differential scaling, $\Omega^4$ is a nonzero constant times $E_4/(4/3-u)$, hence a constant times $G^2$. Shrinking to a connected neighborhood with nonzero periods fixes the square root. In this frame $D=(D\log z)\theta=bG\theta$ on the periods. Thus
\[
 2b\,\frac{\theta\Omega}{\Omega}=\frac{DG}{G^2},
 \qquad 2b\,\theta\tau=\frac1{\pi iG}.
\]
Here the first derivative denotes ordinary differentiation of the period in the fixed homology frame. The derivative of the ratio contributes the second term below.

Differentiate these periods in the flat frame. At $\tau_0$ the period vector of $\nu$ divided by $\Omega$ is
\[
 \left(\alpha+\frac{DG}{G^2}\right)(1,\tau_0)+\frac1{\pi iG}(0,1)
 =\frac{(1,\bar\tau_0)}{2\pi\operatorname{Im}(\tau_0)G}.
\]
It spans the conjugate eigenspace to the holomorphic one. The endomorphism with tangent scalar $\sqrt{-163}$ is defined over $\Q(t,\sqrt{-163})$ because a Galois automorphism fixing those numbers preserves the scalar, and the map from endomorphisms to their differentials is injective in characteristic zero. All classes and eigenrelations are algebraic. To see why the analytic identification suffices, the endomorphism acts on the two period rows by the same integral matrix on homology. Its action on the holomorphic row is the tangent scalar, and complex conjugation gives the opposite scalar on the conjugate row. Integration against the two cycles is injective on de Rham cohomology by the comparison isomorphism. Thus the eigenrelation holds for the algebraic de Rham class itself. The eigenrelations transport to all conjugates, since $P$ is irreducible (already modulo $41$).

For the normalization, the Gauss equation in $u$ for $\eta$ is
$u(1-u)y''+(1-2u)y'-(3/16)y=0$ by \cite[Lemmas 6.2--6.3]{I}. Compatibility of the alternating pairing with the connection gives
$\langle\eta,\nabla_{\partial_u}\eta\rangle=C/[u(1-u)]$ for a rational constant $C\ne0$. Indeed its logarithmic derivative is $-(1-2u)/(u(1-u))$ and the two classes form a basis generically. Thus $\langle\eta,\nu\rangle=2bC/(1-2u)=-2C$. Finally $\nabla_\theta(\eta^2)=2\eta\nabla_\theta\eta$.
\end{proof}

\subsubsection{Comparison inputs and the scalar}\label{inputs}
The comparison of the digit matrix with geometric inverse Frobenius, including continuation on the branch disc, is used in the form proved in \cite{I}. The statements needed are given below with their hypotheses. References to \cite{I,II} are to the versions dated 9 December 2026.

For $w\in\OO^\times$ and a restricted series $F$ put
\[
 T_w F(x)=\sum_{r=0}^{p-1}w^r\Phi_r(x)F(px+r),\qquad
 \Phi_r(j)=g_{pj+r}/g_j\quad(j\ge0).
\]
The interpolants in \cite[\S2]{I} are integral restricted series. From Corollary 2.5 and the coefficient argument in the proof of Corollary 3.2 there, for integers $1\le s<p-1$ and $F$ integral restricted, the degree-$j$ coefficients of $T_wF$ have valuations at least
\begin{equation}\label{digitbd}
 j/2\qquad\text{and}\qquad \min(j,s).
\end{equation}
The latter bound precedes the double-root step in that proof. It follows by discarding the logarithmic summands of index $\ge p-1$ modulo $p^s$, exponentiating the remainder through order $s-1$, and multiplying by the nonzero-digit factors and $F(px+r)$, whose degree-$j$ coefficients have valuation at least $j$. These estimates survive unramified scalar extension. Also $\Phi_0\in1+p^3\Zp\langle x\rangle$ by \cite[Lemma 2.2]{I}.

For $1-256w$ a unit, let $R_w$ give the coefficients of the degree-two remainder modulo $K_{256w}$. The transfer matrix $\Fm(w)$ has rows $R_{w^p}(T_w x^i)$ for $0\le i\le2$. Write $\mathcal P(s,t')$ for transport of coordinate rows from $s$ to $t'$ on a regular residue disc. The identity from \cite[Lemma 6.4 and the proof of Lemma 8.1, Step 3]{I} takes the form
\begin{equation}\label{comp}
 \Fm(w)\mathcal P(w^p,\sigma w)=c_p(\st\Phi)^{-1},
\end{equation}
where $\Phi:H^1_{\dR}(E_{\sigma u})\to H^1_{\dR}(E_u)$ is the linearized crystalline Frobenius and the right side acts on coordinate rows from $u$ to $\sigma u$. Here $c_p$ is independent of the point. For clarity, this form at higher residue degree follows by evaluating the analytic comparison $\Fm(w)=c_p\Xi_{\rm geom}(u)^{-1}$ on the unramified fibre. The chosen Frobenius lift lies above $w^p$ and reduces to $\bar u^p$. The lift $\sigma u$ lies above $\sigma w$ with the same residue. Comparing them by Taylor transport gives \eqref{comp}, without identifying the two endpoint fibres.

The cup product is multiplied by $p$ under $\Phi$. Writing $\phi_u$ for the CM endomorphism, naturality gives $\phi_u^*\Phi=\Phi(\phi_u^\sigma)^*$. This identity, after extension to an unramified field containing $\sqrt{-163}$, sends the lines of $(\sigma\eta,\sigma\nu)$ to those of $(\eta,\nu)$ in the same order for $\chi=1$ and in reversed order for $\chi=-1$. Indeed $\sigma(\sqrt{-163})=\chi\sqrt{-163}$, and the two eigenvalues are distinct. By Lemma~\ref{mixedlemma} the source and target frames have the same alternating pairing. The determinant between them is therefore $p$. A diagonal matrix acts on the mixed product by its determinant, and an antidiagonal one by the opposite.
Explicitly, if $\Phi(\sigma\eta)=a\nu$ and $\Phi(\sigma\nu)=b'\eta$ then $\det\Phi=-ab'$ and the mixed product has multiplier $ab'=-p$. When the two lines are fixed the corresponding product is $p$. The calculation is independent of the separate normalizations of the two eigenvectors because the scalar pairing of each frame is $-2C$. It follows that
\begin{equation}\label{geosign}
  (\st\Phi)(\sigma\eta\,\sigma\nu)=\chi p\,\eta\nu.
\end{equation}

\smallskip\noindent\textit{Determination of the scalar by traces.}
Put $\rho=c_p/p^2$. By \cite[Lemma~8.6]{I}, $\rho^6=1$. For each $\bar u\in\Fp\setminus\{0,1,1/2\}$ choose a lift $u\in\Zp$ and put $w=u(1-u)/64$. The closed digit action $C(u)=\Fm(w)\mathcal P(w^p,w)$ in \eqref{comp} has trace
\[
 \operatorname{tr}C(u)=\rho(a_u^2-p),\qquad
 a_u=p+1-\#E_{\bar u}(\Fp).
\]
Indeed, the Frobenius roots $\pi_1,\pi_2$ have sum $a_u$ and product $p$. The eigenvalues of the scaled inverse symmetric square are $\rho\pi_2^2,\rho p,\rho\pi_1^2$.

On the digit side, all positive-degree coefficients in the three transferred rows vanish modulo $p$ by \eqref{digitbd}. Reduction on this regular disc is integral since each pivot is $1-256w^p$, a unit. Also $\mathcal P(w^p,w)\equiv I\bmod p$ by \eqref{gauge} below, whose proof uses only the companion equation and $U_{w^{p-1}}\equiv1\bmod p$. Thus only the first column survives modulo $p$. Since $p\mid g_j$ for $\lfloor p/4\rfloor<j<p$, its first entry gives
\[
 \operatorname{tr}C(u)\equiv D_p(\bar u),\qquad
 D_p(T)=\sum_{j=0}^{\lfloor p/4\rfloor}g_j\left(\frac{T(1-T)}{64}\right)^j
 \in\Fp[T].
\]
Write $m=(p-1)/2$ and $A_p(T)=[X^{p-1}](X(X^2+X+T/4))^m$. Euler's criterion expresses $a_u$ modulo $p$ as the negative sum over $\Fp$ of this $m$th power at $T=\bar u$. Its degree $3m$ is less than $2(p-1)$, so the power sums give $a_u\equiv A_p(\bar u)$. In extracting $X^m$ from $(X^2+X+T/4)^m$, every choice of $T/4$ must be matched by one of $X^2$. Hence $\deg A_p\le\lfloor m/2\rfloor$.

The polynomial $D_p-\bar\rho A_p^2$ has $p-3$ distinct zeros and degree at most $2\lfloor p/4\rfloor<p-3$. Its constant coefficient is $1-\bar\rho$, so $\bar\rho=1$. Since $1$ is a simple root of $X^6-1$ modulo $p$, we obtain $c_p=p^2$. The evaluation at zero here is purely polynomial.

For a check on the sign, the regular point $u=8/9$, $w=1/648$ has $1-256w=49/81$ and short equation $Y^2=X^3-X/9$. Its CM by $\Q(i)$ gives the mixed multiplier $p\leg{-1}{p}$ by the determinant calculation above. This agrees with the digit multiplier on the row $(1,7,0)$ in \cite[proof of Theorem~9.7(1), pp.~69--70]{I}. For the cubic of discriminant $-163$, combining the scalar with \eqref{geosign} now sends $(\alpha,b,0)$ to $\chi p(\sigma\alpha,\sigma b,0)$ in \eqref{comp}.

\subsection{From the mixed class to an endpoint}\label{end}
The class calculation determines a difference of two sums up to a boundary term. The task is to divide this difference by $K_{256v}$ with three digits of precision left in the quotient. The proof splits according to whether the leading coefficient $1-256v$ is a unit.
\subsubsection{Regular residue discs}
For $s,t'\in\OO^\times$ on a regular disc with $s/t'\in1+p\OO$ one has
\begin{equation}\label{gauge}
 R_{t'}(U_{s/t'}F)=R_s(F)\,\mathcal P(s,t').
\end{equation}
Indeed $U_{s/t'} K_{256s}=K_{256t'}U_{s/t'}$. Thus it suffices to calculate the three rows for $F=1,x,x^2$. Write $Y_i(s)=R_{t'}(U_{s/t'}x^i)$ and $\partial=s\,d/ds$. Differentiating the exponential multiplier gives $\partial Y_i=Y_{i+1}$. Since $K_{256s}(1)=x^3-256sB(x)$, the first three rows satisfy
\begin{equation}\label{transport:rows}
 \begin{aligned}
 \partial Y_0&=Y_1,\qquad \partial Y_1=Y_2,\\
 (1-256s)\partial Y_2&=256s\left(\tfrac3{32}Y_0+
                  \tfrac{11}{16}Y_1+\tfrac32Y_2\right).
 \end{aligned}
\end{equation}
Their initial matrix at $s=t'$ is the identity. This is the companion equation for the transport in \eqref{comp}, hence uniqueness gives \eqref{gauge}.
In detail, on writing $h=s-t'$ the derivative is $(t'+h)d/dh$. At order $h^j$ the coefficient of the unknown next row is $(j+1)t'$ for the first two equations and $(j+1)t'(1-256t')$ for the third. These numbers are nonzero in the coefficient field. Equality of the initial matrices therefore gives equality of each successive coefficient. Since both matrices are analytic on this subdisc, their evaluations coincide throughout it. Termwise differentiation is valid on the indicated subdisc by convergence of the exponential and boundedness of the remainder.

Put $\gamma=\chi p$ and $v=\sigma w$. The class calculation and \eqref{gauge} give
\[
 Z=U_{w^p/v}T_w f-\gamma\,\sigma f,\qquad R_v(Z)=0 .
\]
By \eqref{digitbd} at $s=4$, and the same coefficient bound for the exponential (use $j-v_p(j!)$), every coefficient of degree at least three is in $p^3\OO$ and those of degree at least four are in $p^4\OO$. The low part is the negative remainder of the high part. Since $R_v$ is integral, $Z=p^3 K_{256v}J$ with $J$ integral restricted.
More explicitly, write $Z=Z_{\le2}+p^3F$ with $F$ integral restricted and supported in degrees at least three. Then $Z_{\le2}=-p^3R_v(F)$. Integral division of $F$ by the regular operator gives $F-R_v(F)=K_{256v}J$. This uses no division by a nonunit, since each highest-degree elimination uses the same unit $1-256v$. Modulo $p$ this $J$ is a polynomial. If nonzero its image has degree $\deg\bar J+3$, whereas $Z/p^3$ has degree at most three modulo $p$. Hence $\bar J$ is constant. This is the unramified, two-fibre version of the argument in \cite[Proposition 5.1]{II}.

\subsubsection{The disc above one}
Here $v=1/256$, $w/v=z=1-b^2$, $b\in p\Zp$ and $t\in\Qp$. Put
\begin{equation}\label{G}
 Z=U_{w^p/v}T_w f-\gamma U_{w/v} f.
\end{equation}
The analytic comparison on the branch disc is the additional input \cite[Proposition 8.7, (8.8), (8.13) and Step 6]{I}. Here $1-2u=-b$ is nonzero in $p\Zp$, the curve is smooth since $u(1-u)$ is a unit, the endomorphism and its eigenvalues are defined over an unramified extension, and the affine row spans the mixed line. More explicitly, that proof evaluates the two even periods of the transferred class against $c_p$ times the inverse symmetric-square Frobenius at the fixed lift. It gives the scalar $c_p/(c_1c_2)$ in its notation. By \eqref{geosign} the product is $\chi p$ and $c_p=p^2$ by the same comparison on the outer annulus. Thus $\cR Z=0$ for $\gamma=\chi p$. The following local estimate is uniform in the branch point.

\begin{lem}[Branch estimate]\label{branch}
Suppose $p\ge11$, $v=1/256$, $w/v\in1+p^2\Zp$, $f=\alpha+bx$ with $\alpha\in\Zp$, $b\in p\Zp$, and $\gamma\in p\Zp$. If \eqref{G} has $\cR Z=0$, then $Z=p^3 K_1 J$ for $J\in\Zp\langle x\rangle$ constant modulo $p$.
\end{lem}
\begin{proof}
Write $Z_j=[x^j]Z$. The first term satisfies \eqref{digitbd} for $s=5$ by the coefficient estimates and multiplication by $U_{w^p/v}$. The second term does as well, since $v_p(\log(w/v))\ge2$, $v_p(b)\ge1$ and $v_p(\gamma)\ge1$. For $j\ge4$,
\begin{equation}\label{tails}
 v_p(Z_j)-M_j\ge4 .
\end{equation}
Indeed $M_4=0$, $M_j\le1$ for $5\le j\le11$, and for $j\ge12$ use $M_j\le j/6$ since $2j-1<11^{j/6}$ for $j\ge12$. The latter follows at $12$ and then by the ratio of consecutive terms. The bound $j/2-M_j$ tends to infinity. Thus the tail contributes in $p^4$ to both quotient and remainder. Degrees two and three have unit pivots and give contributions in $p^2$. It follows from $\cR Z=0$ that $Z_0\equiv0\bmod p$.

To sharpen the two middle coefficients, write
\begin{equation}\label{germ}
 T_w f=\Phi_0(x) A_*(px),\qquad
 A_*(X)=\sum_{r<p} z^r f(X+r)
       \frac{\prod_{s\in\{1/4,1/2,3/4\}}(X+s)_r}{(X+1)_r^3}.
\end{equation}
This follows from the consecutive ratios at integers and then by analytic interpolation. Each denominator is invertible as a germ at zero. Since $\Phi_0(0)=1$, $A_*(0)\equiv Z_0\equiv0\bmod p$. Let $a_s\in[1,p-1]$ represent $s$ modulo $p$ and set $D(X)=\prod_s(X+1)_{a_s-1}$. In $\Fp(X)$ the ratio $D(X+1)/D(X)$ equals $B(X)/(X+1)^3$. Iteration in the rational function field followed by expansion at zero gives, using $z\equiv1$ and $b\equiv0$,
\[
 \bar A_*(X)=\bar\alpha\,\frac{\sum_{r\in\Fp}D(X+r)}{D(X)} .
\]
The numerator sum is translation invariant. Its degree is at most $\deg D-(p-1)=(p-1)/2$, since all power sums of degrees $0,\ldots,p-2$ vanish in $\Fp$. An invariant of degree less than $p$ is constant, by its first difference. The value at zero and $D(0)\ne0$ now give $A_*\in p\Zp[[X]]$.

Consequently the coefficients of $A_*(px)$ in degrees $i$ have valuation at least $i+1$. Multiplication by $\Phi_0\equiv1\bmod p^3$ and by $U_{w^p/v}$ preserves these bounds through degree three. The second term of \eqref{G} satisfies them at degrees two and three. Hence $v_p(Z_2)\ge3$ and $v_p(Z_3)\ge4$. The low degrees contribute nothing to $\cQ$, degree two gives a constant, and \eqref{tails} handles all other terms with $j\ge4$. This proves the assertion by Proposition~\ref{dag}.
\end{proof}

\subsubsection{Telescoping, heights and offsets}
In both cases multiply the identity for $Z$ by $g_jv^j$ at $x=j$. Its first term becomes the sum over $pj,\ldots,pj+p-1$ and the second is $\gamma$ times the conjugate summand at $j$. Summing to $n-1$ gives \eqref{prefix} by \eqref{tel}.
For the first summand the cancellation of factors is
\[
 g_jv^j(w^p/v)^j\sum_{i=0}^{p-1}w^i\Phi_i(j)f(pj+i)
 =\sum_{i=0}^{p-1}g_{pj+i}w^{pj+i}f(pj+i).
\]
The boundary at zero vanishes because of $j^3$. The upper endpoint is $-p^3n^3g_nv^nJ(n)$. Since the coefficients of $J$ beyond degree zero lie in $p\OO$, $J(1)$ is a unit exactly when every $J(n)$ is a unit. At $n=1$, $24v$ is a unit. Thus a first defect of valuation three forces $\bar J$ to be a nonzero constant, proving \eqref{all}. For $n=p^{r-1}$, $g_n\equiv24\bmod p$ by the multinomial Lucas formula, also immediate from the coefficient of $(X_1X_2X_3X_4)^n$ in $(\sum X_i)^{4n}$. This proves \eqref{tower} and \eqref{leading}. The finite inputs for the last statement of Proposition~\ref{main} appear below.

For integers $a,m\ge0$ and a degree-one place on the branch disc, put $I_{a,m}=W((m+1)p^a)-W(mp^a)$ and let $\omega$ lift $\bar w$ as a Teichm\"uller unit. With $c=\bar J$, subtraction at the endpoints gives
\begin{equation}\label{offset}
 \frac{I_{a+1,m}-\gamma I_{a,m}}{p^{3a+3}g_m\omega^m}
 \equiv c\,(m^3-B(m))=-\frac{c}{32}(48m^2+22m+3)\pmod p .
\end{equation}
Indeed $g_{p^a m}/g_m\equiv1\bmod p$ as a unit by iteration of $\Phi_0$, and $(m+1)^3g_{m+1}=256B(m)g_m$. This cancels any denominator in the endpoint ratio before reduction. Also $v^{mp^a}/\omega^m\equiv1$ and $256v=1$ on this disc. The formula includes $m=0$. It explains the reappearance of two specific residue classes at $13$ in the distinct discriminant $-7$ calculation of \cite[Theorem 8.8]{I}.

\subsection{The normalized weight on a general quartic CM fibre}\label{allcm}
The parameter $-163$ supplied an explicit algebraic formula for the weight. The argument also constructs the weight directly from a CM projector. This gives a precise scope for the same prefix law.

\begin{cor}[Quartic CM fibres]\label{corcm}
Let $p>7$, let $L/\Qp$ be finite unramified, and let $u\in\OO$ be algebraic over $\Q$ with $u(1-u)$ a unit and $b=2u-1\ne0$. Assume $E_u$ has an endomorphism $\phi$ with $\phi^2=[-D]$ for an integer $D>0$ prime to $p$. In the case $b\in p\OO$ require $u\in\Qp$. There is a unique $\alpha_u\in\OO$ such that
\[
 \nu_u=\alpha_u\eta+2b\nabla_\theta\eta
\]
lies on the CM eigenline complementary to $\eta$. With $w=u(1-u)/64$, $f(x)=\alpha_u+bx$ and $\chi=\leg{-D}{p}$, the conclusions \eqref{prefix}--\eqref{leading} hold with the same first-defect condition for equality.
\end{cor}
\begin{proof}
Let $\lambda$ be the eigenvalue on $\eta$. It satisfies $\lambda^2=-D$, so adjoining it is unramified. As in Lemma~\ref{mixedlemma}, the tangent scalar determines the endomorphism and hence its field of definition over $L$. Put
\[
 V=2b\nabla_\theta\eta=-2u(1-u)\nabla_{\partial_u}\eta,\qquad
 \Pi_-=\frac12(1-\phi^*/\lambda).
\]
The first expression is integral in the smooth de Rham lattice by the Gauss--Manin connection on the smooth family over $\Zp[u,1/(u(1-u))]$. The apparent denominator $1-2u$ has canceled. An endomorphism at good reduction extends to the abelian scheme, as in the proof of \cite[Lemma 8.1]{I}. Therefore $\Pi_-$ preserves the lattice after adjoining $\lambda$. Its conjugate is the same projector since simultaneous replacement of $\lambda,\phi$ by their negatives fixes the quotient. It descends to $L$.

Take $\nu_u=\Pi_-V$. The difference $\nu_u-V$ lies on the holomorphic line and is an integral multiple of $\eta$, since the invariant differential generates the Hodge subbundle as a direct summand over $\OO$. This gives $\alpha_u$ and proves uniqueness. The pairing with $\eta$ equals $\langle\eta,V\rangle=-2C\ne0$ as in Lemma~\ref{mixedlemma}. For $u\in\Qp$ the construction already descends to $\Qp$. The conjugate CM frame is obtained by applying $\sigma$, with $\sigma\lambda=\chi\lambda$.

The determinant and comparison argument of Section~\ref{inputs} now gives the mixed multiplier $\chi p$, with the same scalar $c_p=p^2$. Section~\ref{end} applies at a regular point. On the branch disc its use of \cite[Proposition 8.7]{I} is valid over the assumed rational base, and the branch estimate uses only $w/(1/256)=1-b^2$ and the divisibility of $b$. The endpoint and unit arguments apply verbatim.
\end{proof}

Thus the mixed class fixes the normalization across an unramified orbit. At $-163$, Lemma~\ref{mixedlemma} identifies this intrinsic weight with the coefficients of the explicit complex formula. For other CM parameters the corollary can be used without first deriving a rapidly convergent complex series.

\subsection{A residue independent of the CM discriminant}\label{universal}
Consider a rational branch-disc point of Corollary~\ref{corcm}. The initial defect in \eqref{leading} can be calculated using only the prime, the sign and the reduction of the constant term of the weight. This calculation uses the first three coefficients of a shifted sum.

For $v=1/256$, put $L_r(X)=\prod_{s\in\{1/4,1/2,3/4\}}(X+s)_r/(X+1)_r^3$. Form the germs
\[
 G(X)=\sum_{r=0}^{p-1} L_r(X),\qquad
 H(X)=\sum_{r=0}^{p-1}(X+r)L_r(X).
\]
These letters will retain this meaning in the arithmetic calculations from here onward. They are distinct from the modular function in Section~\ref{mixed}. In particular $G(0),H(0)$ reduce to $\cH(1),\theta\cH(1)$, respectively. When $\cH(1)=0$, the proof of Lemma~\ref{branch} with $z=1$ and weight $1$ gives $G\in p\Zp[[X]]$ by translation, and Proposition~\ref{hasse} gives $H(0)\in\Zp^\times$. In this case define, in $\Fp$,
\begin{align}
 \ell&=\overline{(v^{p-1}-1)/p},\qquad
 \mu=\frac{\chi-\overline{G(0)/p}}{\overline{H(0)}},\qquad
 C(X)=\overline{G(X)/p}+\mu\overline{H(X)},\label{mu}\\
 \kappa_{p,\chi}&=-\frac23[X^2]\big(1+\ell X+\tfrac12\ell^2 X^2\big)C(X),
 \qquad d_{p,\chi}=-24\bar v\,\kappa_{p,\chi}.\label{kappa}
\end{align}
\begin{prop}[Universal first residue on the branch disc]\label{residue}
Under the hypotheses of Corollary~\ref{corcm} with $b\in p\Zp$ and $\alpha_u\in\Zp^\times$, one has $\cH(1)=0$ and
\[
 \overline{b/p}=\bar\alpha_u\mu,\qquad
 \overline{J(0)}=\bar\alpha_u\kappa_{p,\chi},\qquad
 \frac{S_r-\chi p S_{r-1}}{p^{3r}\alpha_u}\equiv d_{p,\chi}\pmod p\quad(r\ge1).
\]
Thus at a fixed sign and prime the normalized residue is the same for every such CM lift. If $\kappa_{p,\chi}$ vanishes, every lift gains a digit at every height.
\end{prop}
\begin{proof}
Write $\alpha=\alpha_u$. Since $z\equiv1\bmod p^2$, the congruence at height one gives
$\alpha G(0)+bH(0)\equiv\chi p\alpha\bmod p^2$.
Reduction modulo $p$ gives $\bar\alpha\cH(1)=0$, hence $\cH(1)=0$. Division of the congruence by $p$ now gives
\[
 \overline{b/p}\,\overline{H(0)}=\bar\alpha\big(\chi-\overline{G(0)/p}\big).
\]
The unit $\overline{H(0)}$ can be cancelled, giving the asserted slope. In \eqref{germ},
\[
 A_*(X)\equiv\alpha G(X)+bH(X)\pmod{p^2},\qquad
 \overline{A_*(X)/p}=\bar\alpha C(X).
\]
Put $a=\log(w^p/v)$. Since $w/v=1-b^2$, $a/p\equiv\ell\bmod p$. In degree two of \eqref{G}, the term containing $\gamma$ is zero modulo $p^4$ since $\log(w/v)\in p^2\Zp$. Replacing $\Phi_0$ by one costs a multiple of $p^4$ because $A_*(px)$ is divisible by $p$. Consequently
\[
 \frac{[x^2]Z}{p^3}\equiv
 \bar\alpha[X^2]\big(1+\ell X+\tfrac12\ell^2X^2\big)C(X)\pmod p .
\]
On the other hand, $Z/p^3=K_1J$ with $\bar J$ constant, and $[x^2]K_1(1)=-3/2$. This yields \eqref{kappa} and the last congruence follows from \eqref{leading} since $\bar v\in\Fp$.
\end{proof}

\subsubsection{All five cubic companions}
The five irreducible class-number-one cubic fibres in \cite{V2} include distinct discriminants on the same residue disc. For each row of Table~\ref{branchplaces} put $\tau=(1+\sqrt{-D})/2$, $j(\tau)=-m^3$ and $P_D(T)=(T+256)^3+m^3T^2$. With $s_2=E_2^*E_4/E_6$ the CM value used in \eqref{alphadef} is
\[
 C_D^*=(j(\tau)-1728)s_2(\tau)=E_2^*E_4 E_6/\Delta .
\]
Here $E_4^3-E_6^2=1728\Delta$. The parameter $s_2(\tau)$ equals $s_D$ in Table~\ref{cmdata}. Table~\ref{branchplaces} pairs each branch prime with the residue of $\alpha$.
\begin{table}[htbp]
\caption{Branch places for the five discriminants, in residue characteristic $p>7$.}\label{branchplaces}
\centering
\small
\begin{tabular}{@{}rl@{}}
\toprule
$-D$ & $(p,\bar\alpha)$ at $t\equiv64$\\
\midrule
$-11$ & $(13,10)$\\
$-19$ & $(13,7),(29,20),(37,31)$\\
$-43$ & $(37,22),(61,40)$\\
$-67$ & $(13,11),(53,25),(109,79)$\\
$-163$ & $(13,6),(37,4),(101,98),(157,103),$\\
& $(277,4),(317,199)$\\
\bottomrule
\end{tabular}
\end{table}
\begin{cor}[The five cubic fibres]\label{fifteen}
For all five rows take $P_D(t)=0$, use \eqref{frdefs}--\eqref{raw} with $C_D^*$ in place of $C_*$, and $\chi=\leg{-D}{p}$. At $p>7$ with $p\nmid D$, $t$ in a finite unramified extension and $t+64$ a unit, the prefix formula \eqref{prefix} holds. At all fifteen branch places in the table, \eqref{all} holds and
\[
 S_r+p S_{r-1}\equiv p^{3r}\alpha\,d_{p,-1}\pmod {p^{3r+1}}\qquad (r\ge1).
\]
In particular $d_{13,-1}=-1$ on four fibres and $d_{37,-1}=21$ on three.
\end{cor}
\begin{proof}
The modular identities in the proof of Lemma~\ref{mixedlemma} hold at each listed $\tau$ on replacing the CM value by $C_D^*$. Indeed the first two identities in \eqref{mod} are functional, and the third follows by the same differential calculation using $C_D^*$. The period argument therefore identifies $\alpha$ with the projector coefficient on one root.
For clarity, multiplication by $\sqrt{-D}=2\tau_D-1$ preserves the lattice $\Z+\tau_D\Z$ since $\tau_D$ satisfies $X^2-X+(D+1)/4=0$. Its two eigenvalues are $\pm\sqrt{-D}$, so the antiholomorphic period relation in Lemma~\ref{mixedlemma} selects the same projector as in Corollary~\ref{corcm}. For $D=11,19,43,67,163$, respectively, reduce $P_D$ modulo $3,5,11,17,41$. Evaluation at all residues gives no root in each case. Since these polynomials are monic cubics, each is irreducible over $\Q$. Galois conjugation thus gives the identification at all three roots, as in \cite{V2}. No root has $b=0$ since $j\ne8000$. The condition on $t+64$ ensures good reduction of $E_u$, and Corollary~\ref{corcm} gives integrality even if the displayed formula for $\alpha$ has a nonunit denominator.

For $t\equiv64$, the list results from removing the factors $2,3,5,7$ from $8000+m^3=P_D(64)/64^2$. Each remaining prime occurs once, and $P_D'(64)\equiv-2^{12}5^2\,7\bmod p$. Thus the point is rational locally. Euler's criterion gives $\chi=-1$ throughout. Substituting $64$ into \eqref{alphadef} gives the last column. To verify the remaining finite calculation, work in $(\Z/p^2\Z)[X]/(X^3)$. Start with $L_0=1$ and accumulate $G,H$ up to $r=p-1$. At each step up to $r=p-2$, multiply $L_r$ by $B(X+r)$ and by the cube of $a-a^2X+a^3X^2$ with $a=(r+1)^{-1}$. Then use \eqref{mu}--\eqref{kappa}. Table~\ref{kappatable} gives the resulting residues.
\begin{table}[htbp]
\caption{Coefficients of the first normalized digit for $\chi=-1$.}\label{kappatable}
\centering
\small
\setlength{\tabcolsep}{5pt}
\begin{tabular}{@{}rrrrrrrrrrr@{}}
\toprule
$p$&13&29&37&53&61&101&109&157&277&317\\
\midrule
$\mu$ &12&20&9&4&20&96&16&126&249&266\\
$\kappa_{p,-1}$ &2&8&35&15&21&31&57&69&131&51\\
$d_{p,-1}$ &12&21&21&40&19&76&73&126&31&124\\
\bottomrule
\end{tabular}
\end{table}
All ten values of $d_{p,-1}$ are nonzero. Proposition~\ref{residue} therefore gives exactness for all prefixes by \eqref{all}. In all fifteen cases the independent computation in Section~\ref{certs} gives
\[
 \frac{W(pn)+pW(n)}{p^3n^3g_nv^n\alpha}
 \equiv-\kappa_{p,-1}\pmod p,\qquad n=1,2.
\]
Indeed $g_1=24$ and $g_2=2520$ are units here, so the sums modulo $p^4$ suffice. This completes the proof of Theorem~\ref{C}.
\end{proof}

\subsection{Direct certificates on the five fibres}\label{certs}
For each of the fifteen places in Table~\ref{branchplaces}, start with $t=64\bmod p$ and lift the simple root by Newton iteration for $P_D$. Evaluate \eqref{intro:params}--\eqref{intro:alpha} at this lift. The following recurrence computes each factorial ratio over $\Z$ before reduction, so division by $(j+1)^3$ is exact.
\[
 g_0=1,\qquad
 g_{j+1}=\frac{4(4j+1)(4j+2)(4j+3)}{(j+1)^3}\,g_j .
\]
Two Newton steps give the root modulo $p^4$. Accumulate $W(p)$ modulo $p^4$, divide the residue of $W(p)+p\alpha$ by $p^3$, and multiply by $\bar\alpha^{-1}$ in $\Fp$. A third Newton step gives enough precision for the two-digit calculation. At fixed $p$ these first digits agree for all the listed lifts by Proposition~\ref{residue}. The ten nonzero values in Table~\ref{kappatable} therefore supply the finite input for the exact valuation at every prefix of all fifteen places in Corollary~\ref{fifteen}.

At discriminant $-163$ a regular place gives a further certificate. At $p=17$ lift the simple root $t=1\bmod17$. Then $(\bar z,\bar\alpha,\bar b)=(2,14,4)$ and the recurrence gives $W(17)+17\alpha\equiv17^3\bmod17^4$. The endpoint identity at $n=1$ yields $\bar J=6$. Since $\bar v=2$ in $\mathbb F_{17}$, \eqref{leading} gives
\[
 S_r+17S_{r-1}\equiv17^{3r}\pmod{17^{3r+1}}
 \qquad(r\ge1).
\]
This supplies the regular-place calculation in Proposition~\ref{main}.

\subsection{Frobenius on the shorter sum}\label{etaletests}
At discriminant $-163$ the cubic $P$ is irreducible modulo $41$ and $\chi=1$. Work in $(\Z/41^4\Z)[T]/(P(T))$, representing each element by its coordinates in $1,T,T^2$. Lift $T^{41}\bmod41$ by Newton iteration to the root representing $\sigma(T)$. Direct summation at $n=1$ gives
\[
 \begin{gathered}
 W(1)\equiv(18,25,1),\qquad \sigma W(1)\equiv(9,8,4)\pmod{41},\\
 (W(41)-41\,\sigma W(1))/41^3\equiv(6,38,33)\pmod{41}.
 \end{gathered}
\]
The second line gives valuation three. The first gives $W(41)/41-W(1)\equiv(-9,-17,3)\bmod41$, so omitting $\sigma$ gives valuation one. Thus the Frobenius on the shorter sum in Theorem~\ref{C} matters already at the first height.

\section{Which signs occur, and how do the defects distinguish lifts?}\label{q:lifts}
The four lifts over $13$ already have the same first normalized digit by Corollary~\ref{fifteen}. To separate them we retain the boundary term to higher precision. For a fixed sign and precision $p^k$, we construct a polynomial in $\alpha^2$ whose degree is at most $k-1$ at every height. The central transfer then determines which signs admit such weights. The four cubic lifts give both an exact separation and a test of the degree bound on a finite set.

\subsection{The first dependence on the lift}
For a lift as in Proposition~\ref{residue}, let
\[
 D_r(u)=\frac{S_r-\chi p S_{r-1}}{p^{3r}\alpha_u}.
\]
This agrees with \eqref{intro:defect} for $\chi=-1$.
\begin{prop}[Second digit]\label{second}
For two lifts $u_1,u_2$ as in Proposition~\ref{residue} at the same $p,\chi$, put $\alpha_i=\alpha_{u_i}$. For every $r\ge1$,
\begin{equation}\label{quadratic}
 D_r(u_1)-D_r(u_2)\equiv
 p\,\frac{\chi\mu^3}{16}(\alpha_1^2-\alpha_2^2)\pmod{p^2}.
\end{equation}
Thus the slope with respect to $\bar\alpha^2$ is independent of the height.
\end{prop}
\begin{proof}
Normalize each row by dividing it by $\alpha_i$, so the weights are $1+c_i x$ with $c_i=b_i/\alpha_i$. In this proof $Z_i,A_i,J_i$ refer to the normalized objects of \eqref{G}, \eqref{germ} and \eqref{prefix} indexed by the lift. Put $q_i=b_i^2$, $z_i=1-q_i$ and write $\Delta$ for first minus second. The height-one congruence gives
\[
 G(0)+(c_i-q_i)H(0)\equiv\chi p\pmod{p^3}.
\]
Indeed the omitted terms contain either $c_i q_i$ or $q_i^2$. Thus $\Delta c\equiv\Delta q\bmod p^3$ since $H(0)$ is a unit. In the shifted germ this cancellation reads
\[
 \Delta A(X)\equiv\Delta c\,H(X)-\Delta q\,(H(X)-XG(X))
 \equiv\Delta q\,XG(X)\equiv0\pmod{p^3}.
\]
The last step uses $G\in p\Zp[[X]]$. For clarity, one has
\[
 (1-q_i)^n(1+c_i(X+n))
 \equiv1+c_i(X+n)-nq_i\pmod{p^3}
\]
for each $0\le n<p$, because $v_p(c_i)\ge1$ and $v_p(q_i)\ge2$. Summing this identity against $L_n(X)$ gives the two expansions, with $X=0$ in the first one. Each $A_i$ is also divisible by $p$.

The only contribution to $\cQ(\Delta Z)$ modulo $p^5$ comes from the quadratic term of the shorter sum. The following coefficient estimates establish this assertion. For the longer sum write
$a_i=\log(w_i^p/v)$, so $a_i\in p\Zp$ and $\Delta a\in p^3\Zp$. In degrees $j=2,3,4$ the difference of $\exp(a_i x)A_i(px)$ is divisible by $p^{j+3}$. Indeed a degree-$k$ exponential coefficient has valuation at least $k$ and its difference at least $k+2$ for $1\le k\le4$. In fact $a_1^k-a_2^k=(a_1-a_2)\sum_{h=0}^{k-1}a_1^h a_2^{k-1-h}$ and $k!$ is a unit in the indicated range. For degree $j-k$ of $A_i(px)$ and its difference the bounds are $j-k+1,j-k+3$. Thus each convolution term has difference in $p^{j+3}$, by splitting a product difference as the change of one factor at a time. For $k=0$ only the change in the germ contributes. The differences in degrees zero and one are divisible by $p^3$, so multiplication by the common $\Phi_0\in1+p^3\Zp\langle x\rangle$ preserves divisibility by $p^5$ in degrees two through four.

Write $l_i=\log z_i=-q_i+O(p^4)$. In the shorter sum $-\chi p\exp(l_ix)(1+c_i x)$, the quadratic coefficient is
\[
 -\chi p(l_i^2/2+c_i l_i)\equiv\chi p\,c_i q_i\bmod p^5 .
\]
In degrees $j=3,4$ the pure exponential term has valuation at least $1+2j$ and the term containing $c_i$ at least $2+2(j-1)$, so both vanish modulo $p^5$. The higher tails of both $Z_i$ contribute in $p^5$ after division. Indeed \eqref{digitbd} with $s=6$ gives this at $j=5$ since $M_5=0$ and for $6\le j\le14$ since $M_j\le1$. For $j\ge15$ use $j/2-M_j\ge j/3$. The exponential factors satisfy the same bounds by $v_p(j!)\le j/(p-1)$.

As $\cQ(x^2)=-2/3$, the quotient of $\Delta Z$ gives
\[
 J_1-J_2\equiv-\tfrac23\chi p\,\mu^3(\alpha_1^2-\alpha_2^2)\pmod{p^2}
\]
as restricted series, using $c_i\equiv p\mu\bmod p^2$ and $q_i=c_i^2\alpha_i^2$. Applying \eqref{prefix} at $n=p^{r-1}$ multiplies this difference by $-g_n v^n\equiv-24/256\bmod p$, proving \eqref{quadratic}.
\end{proof}

At height one, direct evaluation modulo $p^5$ by three Newton iterations as in Section~\ref{certs} gives the normalized residues in Table~\ref{digitvalues}, listed in order of increasing $D$.
\begin{table}[htbp]
\caption{Height-one defects modulo $p^2$ on the two repeated residue discs.}\label{digitvalues}
\centering
\small
\begin{tabular}{@{}rlll@{}}
\toprule
$p$ & $D$ & $D_1(u)\bmod p^2$ & Formula modulo $p^2$\\
\midrule
13 & $11,19,67,163$ & $12,129,103,129$ & $12+13(10+9\alpha^2)$\\
37 & $19,43,163$ & $354,798,872$ & $21+37(12+3\alpha^2)$\\
\bottomrule
\end{tabular}
\end{table}
The two slopes come from \eqref{quadratic}. A single evaluation in each row fixes its intercept. The constant first digit therefore need not extend to a constant second digit.

\subsection{Stabilization across heights}
\begin{prop}[Stabilization of the normalized defect]\label{stability}
Under the hypotheses of Proposition~\ref{residue}, $D_{r+1}(u)\equiv D_r(u)\bmod p^r$ for every $r\ge1$. In particular $(D_r(u))_{r\ge1}$ converges in $\Zp$.
\end{prop}
\begin{proof}
Write $D_r=-g_n v^n J(n)/\alpha_u$ with $n=p^{r-1}$ and $J$ in the original normalization. The ratio $g_{pn}/g_n=\Phi_0(n)$ belongs to $1+p^{r+2}\Zp$ since $\Phi_0(0)=1$ and $\Phi_0-1\in p^3\Zp\langle x\rangle$. Also $v^{(p-1)n}\equiv1\bmod p^r$ and $J(pn)\equiv J(n)\bmod p^r$ since $\bar J$ is constant. More explicitly, $J(x)=J(0)+pxJ_*(x)$ with $J_*\in\Zp\langle x\rangle$. These three congruences prove the assertion, and completeness gives convergence. More precisely, if $\omega(v)$ is the Teichm\"uller lift of $\bar v$, then
\begin{equation}\label{lim:formula}
 \lim_{r\to\infty}D_r(u)=-\frac{24\,\omega(v)J(0)}{\alpha_u}
                 \prod_{a=0}^{\infty}\Phi_0(p^a).
\end{equation}
Indeed $g_{p^{r-1}}=24\prod_{a=0}^{r-2}\Phi_0(p^a)$, with the empty product equal to one. Each new factor belongs to $1+p^{a+3}\Zp$. The remaining two limits are $v^{p^{r-1}}\to\omega(v)$ and $J(p^{r-1})\to J(0)$.
\end{proof}

Together with the nonzero entries of Table~\ref{kappatable}, the proposition proves \eqref{intro:stationary}. Substituting $\chi=-1$ into \eqref{quadratic} gives \eqref{intro:two}, completing the proof of Corollary~\ref{D}. A single height-two calculation suffices to fix the second-digit intercept at every later height. For $p=13,37$ the respective formulae for $r\ge2$ are
\[
 D_r(u)\equiv12+13(12+9\alpha^2)\pmod{13^2},\qquad
 D_r(u)\equiv21+37(23+3\alpha^2)\pmod{37^2}.
\]
Here the sign is $-1$. To determine the two intercepts, evaluate the $-163$ row through $p^2-1$ modulo $p^8$ by the recurrence in Section~\ref{certs}. The seven lifts were also tested through height three.

\subsection{The prime classes and the scale of the weight}\label{automatic}
Two facts remove the unit hypothesis on the constant term. The first is a specialization of Sun's congruences. The second uses both coordinates of the remainder.

\begin{lem}[The quartic value at one]\label{sunvalue}
For $p\ge11$, $\cH(1)=0$ precisely when $p\equiv5,7\bmod8$. In these two classes,
\[
 G(0)\in p^2\Zp,\qquad \mu=\chi/\overline{H(0)}\ne0 .
\]
\end{lem}
\begin{proof}
Put $m=\lfloor p/4\rfloor$ and let $P_m$ denote the Legendre polynomial normalized by $P_m(1)=1$. Sun's Corollary 4.1 and Theorem 4.2 in \cite{Sun}, with denominator parameter $256$, give
\[
 G(0)\equiv\left(\sum_{n<p}\binom{2n}{n}\binom{4n}{2n}128^{-n}\right)^2\bmod p^2,
 \qquad G(0)\equiv P_m(0)^2\bmod p.
\]
Here $g_n=\binom{2n}{n}^2\binom{4n}{2n}$. Odd Legendre polynomials vanish at zero and $P_{2a}(0)=(-1)^a\binom{2a}{a}/4^a$ is a unit in this range. The integer $m$ is odd exactly in the two indicated classes. A square divisible by $p$ is divisible by $p^2$, and $H(0)$ is a unit by Proposition~\ref{hasse}. Formula~\eqref{mu} concludes the proof.
\end{proof}

\begin{prop}[Primitive normalization]\label{scale}
Let $p\ge11$, $0\ne b\in p\Zp$, $z=1-b^2$, $w=vz$, $f=\alpha+bx$ with $\alpha\in\Zp$ and $\chi\in\{1,-1\}$. Assume $\cR Z=0$ in \eqref{G} for $\gamma=\chi p$. Then
\[
 \cH(1)=0,\qquad \alpha\ne0,\qquad
 v_p(b)=1+v_p(\alpha),\qquad b/(p\alpha)\equiv\mu\bmod p.
\]
\end{prop}
\begin{proof}
Divide $f$ by the largest common power of $p$ in its coefficients, obtaining $f_0=A_0+B_0x$ primitive. Let $Z^*$ be \eqref{G} for $f_0$ with the same $w$. Its remainder still vanishes. The estimates \eqref{digitbd} and \eqref{tails} give $\cQ Z^*\in p^2\Zp\langle x\rangle$. Indeed degrees two and three have unit pivots and coefficients in $p^2$, and the short term has the same tail estimate since $\log z\in p^2\Zp$. Consequently $Z^*\in p^2\Zp\langle x\rangle$.

Use \eqref{germ} with $f_0$ and denote the resulting germ by $A_0^*(X)$. Its constant term is zero modulo $p$. The translation formula of Lemma~\ref{branch} now has numerator
\[
 \sum_{i\in\Fp}\big(\bar A_0+\bar B_0(X+i)\big)D(X+i).
\]
It is invariant under $X\mapsto X+1$ and has degree at most $\deg D+1-(p-1)=(p+1)/2<p$. Hence it is constant. Since $D(0)$ is a unit, it vanishes identically. Thus $A_0^*(X)$ is divisible by $p$. The coefficient of $x$ in the long term of $Z^*$ is therefore divisible by $p^2$, using $\Phi_0\equiv1\bmod p^3$ and $\log(w^p/v)\in p\Zp$. The same coefficient of the short term, with its sign, is $-\chi p B_0$ modulo $p^2$. This forces $p\mid B_0$, so $A_0$ is a unit. The constant equation modulo $p$ gives $\cH(1)=0$. Modulo $p^2$ it gives
\[
 A_0G(0)+B_0 H(0)\equiv \chi p A_0\pmod{p^2}.
\]
Apply Lemma~\ref{sunvalue} and use $B_0/A_0=b/\alpha$.
\end{proof}

\subsection{Polynomial dependence at every precision}\label{sec:allprecision}
In this subsection $T$ is a formal parameter. Fix $p,\chi$ as in Proposition~\ref{scale} and use the constants in \eqref{mu}--\eqref{kappa}. Put $\mathrm{Cat}_j=\binom{2j}{j}/(j+1)$, an integer defined before reduction. The only input concerning a lift is the vanishing of its two remainder coordinates in \eqref{G}. For the CM points this comes from Section~\ref{end}.

\begin{prop}[A single formal series for all lifts]\label{allprec:thm}
Under the hypotheses of Proposition~\ref{scale} $\alpha\ne0$ and $b/\alpha\in p\Zp$. At each height $r\ge1$ there is an explicitly constructed series $F_r(T)=\sum_{j\ge0}f_{r,j}T^j\in\Zp[[T]]$ depending only on $p,\chi,r$, such that
\begin{equation}\label{allprec:series}
 D_r(u)=\frac{S_r-\chi pS_{r-1}}{p^{3r}\alpha}=F_r(p\alpha^2).
\end{equation}
One has $F_{r+1}-F_r\in p^r\Zp[[T]]$ and, modulo $p$,
\begin{equation}\label{allprec:cat}
 F_r(T)\equiv d_{p,\chi}+
 \frac{\chi}{32}\sum_{j\ge1}\mathrm{Cat}_{j+1}\mu^{j+2}T^j.
\end{equation}
In particular $\sum_{j=0}^{k-1}p^jf_{r,j}X^j$ represents the normalized defect modulo $p^k$ at $X=\alpha^2$ for every lift. The degree bound $k-1$ is independent of $r$, and one polynomial suffices for all $r\ge k$.
\end{prop}

\begin{proof}
\emph{Division with a free parameter.}
Work in $\mathcal B=\Zp\langle Y,C\rangle$, with the Gauss valuation on coefficients, and put
\[
 z=1-pY,\quad w=vz,\quad f_C=1+pCx,\quad
 a=\log(v^{p-1}z^p),\quad l=\log z .
\]
Then $a,l\in p\mathcal B$, $\overline{a/p}=\ell$ and $\overline{l/p}=-Y$. Using the germs $L_i$ in Section~\ref{universal}, define
\begin{align*}
 A(V)&=\sum_{i=0}^{p-1}z^i(1+pC(V+i))L_i(V),\\
 Z(Y,C;x)&=e^{ax}\Phi_0(x)A(px)-\chi p e^{lx}(1+pCx).
\end{align*}
The division maps $\cQ,\cR$ apply termwise in $x$. Indeed their matrices on polynomials have scalar coefficients, and the bound $M_j$ on the loss for $x^j$ also bounds the Gauss valuation loss over $\mathcal B$. The proof of Lemma~\ref{branch} gives $G\in p\Zp[[V]]$ by translation at $\cH(1)=0$. Each denominator $(1+V)_i^3$ for $0\le i<p$ has unit constant term. Thus its inverse is an integral formal series and substitution of $px$ is convergent in the Gauss norm. Expansion modulo $p^2$ gives
\[
 A(V)\equiv G(V)+p C H(V)-pY\big(H(V)-VG(V)\big)\pmod{p^2}.
\] Thus $A(V)\in p\mathcal B[[V]]$ and
\begin{equation}\label{allprec:germ}
 A(V)/p\equiv G(V)/p+(C-Y)H(V)\pmod p,
\end{equation}
since $\sum iL_i(V)=H(V)-VG(V)$.

For $j=2,3$ the coefficient $[x^j]Z$ lies in $p^{j+1}\mathcal B$. In fact $[x^i]A(px)$ lies in $p^{i+1}\mathcal B$ and $[x^i]e^{ax}$ in $p^i\mathcal B$ for $0\le i\le3$. Correcting the latter product by $\Phi_0-1$ costs a factor of $p^3$ in addition to the $p$ dividing $A(px)$. The short term has coefficient
\[
 -\chi p\left(\frac{l^j}{j!}+pC\frac{l^{j-1}}{(j-1)!}\right)
 \in p^{j+1}\mathcal B
\]
for $j=2,3$.

To control the tail, we first recover both bounds in \eqref{digitbd} for $\Phi_0$ at a Hasse zero, for every $1\le s<p-1$. The consecutive ratios giving \eqref{germ} apply to the input $x$ at $w=v$ without a remainder condition. They give
\[
 (T_v x)(x)=\Phi_0(x)H(px).
\]
By Proposition~\ref{hasse}, $H(0)$ is a unit. Write $1/H(V)=\sum_{i\ge0}h_iV^i$ with $h_i\in\Zp$. Then $1/H(px)=\sum_{i\ge0}p^ih_ix^i$ is restricted. For $0\le i\le j$, the contribution of $p^ih_i x^i$ to the degree-$j$ coefficient of $(T_v x)/H(px)$ has valuation at least
\[
 i+\max\{(j-i)/2,\min(j-i,s)\}\ \ge\ \max\{j/2,\min(j,s)\}.
\]
This proves the two bounds for $\Phi_0$.

For $j\ge4$ we now obtain \eqref{tails} by taking $s=5$. The other factors in the long sum have coefficient bounds $i-v_p(i!)$ and $i+1$ in degree $i$. The short sum has bound $1+j-v_p(j!)$. For $i\le5$ the factorial is a unit. For $i\ge6$ one has $i-v_p(i!)\ge i(1-1/(p-1))\ge 9i/10$. Thus each factor satisfies the two bounds $i/2$ and $\min(i,5)$. They persist under products since $\min(i,5)+\min(j-i,5)\ge\min(j,5)$ for $0\le i\le j$. Subtracting $M_j$ gives at least four for $j\ge4$ and tends to infinity. In particular
\[
 \mathcal J(Y,C;x)=p^{-3}\cQ Z\in\mathcal B\langle x\rangle,\qquad
 \overline{\mathcal J}=-\tfrac23\,\overline{[x^2]Z/p^3}.
\]
The last identity uses $\cQ(x^2)=-2/3$. Indeed $\cQ$ kills degrees zero and one, the degree-three pivot is a unit, and the quotient of each higher term belongs to $p^4\mathcal B\langle x\rangle$. The convergence above is in Gauss norm, so specializing $Y,C$ in $\Zp$ commutes with the division and with evaluation of the resulting restricted series. This calculation requires no vanishing of the remainder over the parameter ring.

\emph{Determining the normalized slope.}
The constant term of $\cR Z=Z-K_1\cQ Z$ differs from $Z(Y,C;0)$ by a multiple of $p^3$. Hence
\[
 p^{-1}[x^0]\cR Z=U(Y)+V_1(Y)C\equiv
 G(0)/p+(C-Y)H(0)-\chi \pmod p.
\]
The equality is affine in $C$ by linearity and $U,V_1\in\Zp\langle Y\rangle$. More explicitly, writing $Z=Z^{(0)}+pC Z^{(1)}$ for the two inputs $1,x$, one has $U=p^{-1}[x^0]\cR Z^{(0)}$ and $V_1=[x^0]\cR Z^{(1)}$. The first expression is integral by the constant congruence. Since $V_1\equiv H(0)\bmod p$ and $H(0)$ is a scalar unit, the series
\[
 H(0)^{-1}\sum_{j\ge0}\big(1-V_1/H(0)\big)^j
\]
converges in the restricted algebra and inverts $V_1$. The unique solution of the constant equation is
\[
 C^\natural(Y)=-U(Y)/V_1(Y),\qquad \overline{C^\natural}=\mu+Y.
\]
For an actual lift put $y=b^2/p$. By linearity, the constant equation for the unnormalized weight reads $p\alpha U(y)+bV_1(y)=0$. Thus $\alpha\ne0$ and $b=p\alpha C^\natural(y)$. The second remainder equation is required at the actual lifts in order to telescope.

\emph{Substitution and heights.}
There is a unique $Y(T)\in T\Zp[[T]]$ satisfying
\[
 Y(T)=T C^\natural(Y(T))^2.
\]
Indeed if $Y_1,Y_2\in T\Zp[[T]]$ agree modulo $T^m$, the differences of all their powers are divisible by $T^m$. The two substitutions in $TC^\natural(Y)^2$ therefore agree modulo $T^{m+1}$. Starting from zero, iteration fixes the coefficient of $T^j$ after $j$ steps, and the same divisibility gives uniqueness. At $T=p\alpha^2$ the map $y\mapsto T C^\natural(y)^2$ is a strict contraction of $\Zp$, since integral restricted series are $1$-Lipschitz. The fixed point is $b^2/p$. Put
\[
 \widehat J(T,x)=\mathcal J(Y(T),C^\natural(Y(T));x),\qquad
 F_r(T)=-g_n v^n \widehat J(T,n),\quad n=p^{r-1}.
\]
First substitute $C=C^\natural(Y)$ in the restricted algebra. The norm of $C^\natural$ is at most one, so all terms converge in the algebra of restricted series in $Y,x$. Then substitute $Y=Y(T)$ formally. Since $Y(0)=0$, each coefficient of $T^j$ involves only the terms of degree at most $j$ in $Y$. Evaluating at $T=p\alpha^2$ is legitimate because those coefficients are integral with uniformly bounded Gauss norm in $x$, and the tail from $T^j$ onward has norm at most $p^{-j}$. Thus $\widehat J(T,x)\in\Zp\langle x\rangle[[T]]$, with reduction independent of $x$. At each actual lift, both remainder coefficients vanish, so telescoping gives \eqref{allprec:series}. In detail, for $n=p^{r-1}$, multiplication of the transfer equation for $1+pC^\natural(y)x$ by $g_jv^j$ and summation over $0\le j<n$ gives
\[
 (S_r-\chi pS_{r-1})/\alpha
 =-p^3n^3g_n v^n\widehat J(p\alpha^2,n).
\]
Since $p^3 n^3=p^{3r}$ the normalization is exact. For each $i$ the coefficient $[T^i]\widehat J(T,x)$ has the form $c_i+pxH_i(x)$ with $H_i\in\Zp\langle x\rangle$. Its evaluations at $n$ and $pn$ differ by a multiple of $pn=p^r$. Together with $\Phi_0(n)\equiv1\bmod p^{r+2}$ and $v^{(p-1)n}\equiv1\bmod p^r$ from Proposition~\ref{stability}, this proves $F_{r+1}\equiv F_r\bmod p^r$ coefficientwise.

\emph{The leading coefficients.}
After substituting $C=C^\natural(Y)$, \eqref{allprec:germ} becomes $G/p+\mu H$ modulo $p$. Indeed the factor $C^\natural(Y)-Y$ reduces to $\mu$. Writing $A_i=[V^i]A(V)$ after this substitution, the degree-two coefficient of the long term, divided by $p^3$, is congruent modulo $p$ to
\[
 \frac{A_2}{p}+\frac{a}{p}\frac{A_1}{p}
 +\frac12\left(\frac ap\right)^2\frac{A_0}{p}
 \equiv [V^2]\big(1+\ell V+\tfrac12\ell^2V^2\big)C(V).
\]
Here $C(V)$ denotes the germ from \eqref{mu}, and the error from $\Phi_0-1$ vanishes by the extra factor $p$ dividing $A$. This is the quantity in \eqref{kappa} before multiplication by $-2/3$. The short term contributes
\[
 -\chi\left(\frac{l^2}{2p^2}+C^\natural(Y)\frac{l}{p}\right)
 \equiv\chi\left(\mu Y+\tfrac12Y^2\right)\pmod p.
\]
Since $-g_nv^n\equiv-24/256\bmod p$, this yields
\[
 F_r(T)\equiv d_{p,\chi}+\frac{\chi}{32}
 \left((\mu+\overline{Y(T)})^2-\mu^2\right)\pmod p .
\]
The series $B=\mu+\overline{Y(T)}$ satisfies $B=\mu+TB^2$. The coefficient of $T^j$ for $j\ge1$ is the convolution of the preceding coefficients with indices summing to $j-1$. Thus
\[
 B=\sum_{j\ge0}\mathrm{Cat}_j\mu^{j+1}T^j .
\]
For clarity, the identity $\sum_{j\ge0}\mathrm{Cat}_j W^j=(1-\sqrt{1-4W})/(2W)$ follows from the binomial expansion over $\Q$. Squaring the equation for the square root gives the recurrence over $\Z$, since $\mathrm{Cat}_j=\binom{2j}{j}-\binom{2j}{j+1}$. This justifies reduction even when $p\mid j+1$. Taking $B^2=(B-\mu)/T$ proves \eqref{allprec:cat}. Finally, $T^j=(p\alpha^2)^j$ gives the degree bound.
\end{proof}
The same series before evaluation in $x$ treats all prefixes. In the notation $W(N)=W_f(N;w)$, for each integer $n\ge1$ the exact identity is
\[
 \frac{W(pn)-\chi pW(n)}{p^3n^3g_n v^n\alpha}=-\widehat J(p\alpha^2,n).
\]
Indeed the quotient above was constructed before the choice $n=p^{r-1}$. Telescoping \eqref{tel} gives the identity for arbitrary $n$. Each coefficient of $\widehat J$ modulo $p$ is independent of $n$. In particular its coefficient of $T$ is a unit, since $24v$ and $\mu$ are units. Thus the separation property below also holds with this normalization at every fixed prefix.

\begin{cor}[Separation of lifts]\label{iso}
For every $r\ge1$ the map $X\mapsto(F_r(pX)-F_r(0))/p$ is an isometric bijection of $\Zp$. In particular, two admissible lifts at the same prime and sign satisfy
\begin{equation}\label{isoeq}
 v_p(D_r(u_1)-D_r(u_2))=1+v_p(\alpha_1^2-\alpha_2^2).
\end{equation}
\end{cor}
\begin{proof}
The map has the form $f_{r,1}X+pL(X)$ with $L$ integral restricted and $f_{r,1}\equiv\chi\mu^3/16\bmod p$ a unit by Lemma~\ref{sunvalue}. The function $L$ is $1$-Lipschitz. Subtract the two values to obtain the isometry. For a prescribed value $y$, iteration of $X\mapsto(y-pL(X))/f_{r,1}$ is a strict contraction. Its fixed point gives the unique inverse.
\end{proof}
The assertion concerns the series constructed above. It does not require all values of $X$ to arise from CM points. Knowledge of the normalized defect modulo $p^k$ determines the squared weight modulo $p^{k-1}$ at fixed $p,\chi,r$.

\subsection{A criterion on a two-dimensional quotient}\label{sec:det}
The second remainder equation has a useful interpretation. It distinguishes the existence of weights from their dependence on the parameter. Fix $p\ge11$ with $\cH(1)=0$ and a sign $\chi$. On the separated quotient of Proposition~\ref{dag} consider the operator induced by
\[
 \mathcal D F=U_{v^{p-1}} T_v F,\qquad v=1/256 .
\]
Write $M$ for the induced endomorphism in the basis of the classes of $1,x$.

\begin{prop}[Existence on the entire disc]\label{det}
The following assertions are equivalent.
\begin{enumerate}
\item There is one pair $(\alpha,b)$ satisfying the hypotheses of Proposition~\ref{scale}.
\item $\det(M-\chi pI)=0$.
\item For each nonzero $\alpha\in\Zp$ there is a unique $b\in p\Zp\setminus\{0\}$ satisfying those hypotheses. It is given by
\[
 b=p\alpha C^\natural(Y(p\alpha^2)).
\]
\end{enumerate}
These assertions hold at each of the ten primes in Table~\ref{kappatable} for $\chi=-1$. The weights so obtained satisfy the transfer identity for all prefixes. No CM condition is asserted for the additional weights.
\end{prop}
\begin{proof}
The operator $\mathcal D$ is continuous on $\A_1$. Indeed $F(x)\mapsto F(px+i)$ has norm at most one since $\|px+i\|_1\le1$. The interpolants $\Phi_i$ and the multiplier $U_{v^{p-1}}$ have integral Gauss norm, so each summand is bounded by $\|F\|_1$. It descends to the quotient because
\[
 \mathcal D(K_1Q)=p^3K_1\big(U_{v^{p-1}}\Phi_0(x)Q(px)\big).
\]
To check this, evaluate at $x=j\ge0$ and multiply by $g_jv^j$. If $E(m)=m^3g_m v^m Q(m)$, the resulting left side is
\[
 \sum_{i=0}^{p-1}g_{pj+i}v^{pj+i}(K_1Q)(pj+i)
 =\sum_{i=0}^{p-1}\big(E(pj+i)-E(pj+i+1)\big)
 =E(pj)-E(p(j+1)).
\]
The identity $m^3g_m v^m=B(m-1)g_{m-1}v^{m-1}$ for $m\ge1$ gives the cancellation. Using $g_{pj}=g_j\Phi_0(j)$ gives the displayed formula on a dense set and hence everywhere. The closure of the image of $K_1$ is therefore preserved. Moreover
\[
 Z=(\mathcal D-\chi p)U_z f
\]
since $U_z(px+i)=z^i U_{z^p}(x)$, so $U_{v^{p-1}}T_v(U_z f)=U_{v^{p-1}z^p}T_{vz}f$ as in \eqref{G}. For $z\in1+p\Zp$, the classes of $U_z$ and $U_zx$ give a basis by Section~\ref{analytic}. Thus any nonzero weight with zero remainder gives a nonzero vector in the kernel, proving the first implication.

Conversely suppose the determinant vanishes. The functional $r\mapsto (r(M-\chi pI))_0$ on row vectors is nonzero, since its value at the class of $U_zx$ is the unit $V_1((1-z)/p)$ of Section~\ref{sec:allprecision}. In particular $M-\chi pI$ is nonzero and singular on a two-dimensional space, so its rank is one. Its kernel lies in the kernel of the indicated functional. Both kernels have dimension one, proving equality. Given $\alpha\ne0$ set $y=Y(p\alpha^2)$ and $b=p\alpha C^\natural(y)$. Then $y=b^2/p$, and $C^\natural(y)\equiv\mu\bmod p$ is a unit. The constant equation holds by construction, hence both equations hold. The contraction in Proposition~\ref{allprec:thm} proves uniqueness. The third assertion implies the first by taking $\alpha=1$. At the ten indicated primes, Corollary~\ref{fifteen} and the comparison in Section~\ref{end} supply one weight per prime.
\end{proof}

\subsection{Frobenius at the centre and existence for both signs}\label{sec:exist4}

The test of Proposition~\ref{det} can be evaluated without first finding a CM lift on the punctured disc. The centre is a smooth elliptic fibre even though the cyclic basis in the $z$ coordinate is singular there. This distinction permits an evaluation on the dual of the two-dimensional quotient. The argument uses the digit--crystalline comparison specified in Section~\ref{inputs}. The passage through the centre is given below, since the final specialization of \cite[Proposition~8.7]{I} assumes a nonzero parameter.

Use the operator $\mathcal D$ of Section~\ref{sec:det} for every $p\ge11$, including when $\cH(1)\ne0$. The descent calculation in Proposition~\ref{det} is independent of this value. Use rows for classes and columns for functionals, so that row $i$ of $M$ consists of the coefficients of $\cR(\mathcal D x^i)$, with $i=0,1$. Let $\Phi_c$ be the crystalline Frobenius of $E_{1/2}$ on first cohomology over $\Qp$ and put
\[
 a_p=\operatorname{tr}\Phi_c,\qquad \epsilon=\leg{-2}{p}.
\]
\begin{prop}[The central transfer]\label{exist4}
For every prime $p\ge11$ one has
\begin{equation}\label{centralchar}
 \det(XI-M)=X^2-\big(a_p^2-(1+\epsilon)p\big)X+\epsilon p^2.
\end{equation}
For either $\chi\in\{1,-1\}$,
\[
 \det(M-\chi pI)=0
 \quad\Longleftrightarrow\quad
 p\equiv5,7\bmod8.
\]
At these primes $M^2=p^2I$. More precisely, writing $A=M_{01}$,
\begin{equation}\label{centralmatrix}
 M=\begin{pmatrix}
  3A/16 & A\\
  p^2/A-9A/256 & -3A/16
 \end{pmatrix},
 \qquad
 A\in p^2\Zp^\times,\qquad
 A/p^2\equiv H(0)^{-1}\pmod p.
\end{equation}
Consequently at every quartic Hasse zero, for each sign and each nonzero $\alpha\in\Zp$, exactly one $b\in p\Zp\setminus\{0\}$ gives zero transferred remainder in \eqref{G}. This is existence of analytic weights. It makes no assertion that each of these weights comes from a CM point.
\end{prop}

\subsubsection{Continuation of the dual action}
Write $s=1-2u$, $z=1-s^2$ and $w=vz$ with $v=1/256$. On the open disc $|s|_p<1$ the elliptic scheme is smooth. Denote its symmetric-square cohomology with connection by $\mathcal V$, and put $e_0=\eta^2$. For an analytic horizontal functional $h$ on $\mathcal V$ let $y_h(s)=h_s(e_0(s))$. The even functions among these are written $y(z)$. For them put
\[
 \Lambda_y(P)=(P(\theta)y)(1),\qquad \theta=z\,d/dz.
\]
Section~\ref{analytic} identifies these functionals with the full dual of the separated quotient. In particular their coordinates are $(y(1),(\theta y)(1))^{\mathsf t}$. By \cite[Lemma~8.4]{I}, horizontal functionals are determined by their values at the centre, the space of such functionals has dimension three, and the even subspace has dimension two.

Let $\Psi(s):\mathcal V_{s^p}\to\mathcal V_s$ denote the horizontal linearized Frobenius for the lift $s\mapsto s^p$. Its value at zero is $\st\Phi_c$. Define
\[
 h^\flat_s=h_{s^p}\circ\Psi(s)^{-1},\qquad y^\flat(s)=h^\flat_s(e_0(s)).
\]
Horizontality makes $h^\flat$ another horizontal functional.
\begin{lem}\label{centraldual}
If $y_h$ is even, so is $y^\flat$. In the even space, the correspondence $h\mapsto\Lambda_y$ identifies the dual action of $M$ with
\[
 h_0\longmapsto c_p\,h_0\circ(\st\Phi_c)^{-1},
 \qquad c_p=p^2.
\]
\end{lem}
\begin{proof}
Use the lift $s^p$ throughout. Put $z'=1-s^{2p}$ and $\lambda=v^{p-1}(1-s^2)^p/z'$. For $P=1,x$ write
\[
 L_P(s)=\sum_{j\ge0}[x^j]\big(U_\lambda T_wP\big)\,(\theta^j y)(z').
\]
First, $L_P$ is even and analytic on the entire open disc. Indeed $\lambda\in1+p\Zp[[s^2]]$ by the binomial theorem. The coefficient of $x^j$ in the product is in $p^{\lceil j/2\rceil}\Zp[[s^2]]$ by the digit bounds of Section~\ref{inputs} and the estimate $j-v_p(j!)\ge j/2$ for the exponential. On $|s|_p\le p^{-\delta}$, $\delta>0$, choose $\rho=\min(2p\delta,1/4)$. The image $z'$ lies in $|1-z'|_p\le p^{-\rho}$. On this latter disc $\theta$ has operator norm at most $p^\rho$, by differentiating in the local coordinate $1-z$. Hence the summands have norm at most $p^{-j/4}\|y\|_\rho$, where the norm is on this latter disc. This proves uniform convergence on each closed subdisc. Every summand depends only on $s^2$.

On an outer annulus the comparison gives
\begin{equation}\label{outercentral}
 L_P(s)=c_p \big(P(\theta)y^\flat\big)(s),\qquad
 \theta=-\frac{1-s^2}{2s}\frac{d}{ds}.
\end{equation}
The external input used here is \cite[Lemma~6.4, Lemma~8.5(2), equations (8.9)--(8.12) and the lift $t^\natural=t^p$ on pp.~51--52]{I}. On that annulus the change of lift replaces the geometric source by parallel transport from $s^p$. To spell out the pairing, let $s^\sharp$ be the source of the lift over $w^p$ on this annulus. Then $1-(s^\sharp)^2=256w^p$. If $\Psi^\sharp(s)$ denotes its Frobenius, change of lift gives
\[
 \Psi^\sharp(s)=\Psi(s)\mathcal P_{s^\sharp\to s^p},
 \qquad
 h_{s^\sharp}(\Psi^\sharp(s))^{-1}=h_{s^p}\Psi(s)^{-1},
\]
where the subscripts on $\mathcal P$ here denote transport in the smooth $s$ coordinate. The second equality follows by horizontality. Thus the functional applied to the inverse image of $P(\nabla_\theta)e_0(s)$ is exactly $h^\flat_s$ applied to this class. On the period side multiplication by $U_\lambda$ moves the argument from $z'$ to $\lambda z'=256w^p$. The even period therefore evaluates the digit row at the source of the annular comparison. Pairing its scaled inverse Frobenius with $h$ gives the right side of \eqref{outercentral}. These steps use no mixed-line specialization. The constant is the one of Section~\ref{inputs}, fixed by the trace calculation on regular fibres.

Take $P=1$ first. Both sides are analytic on the disc, so the identity theorem gives $L_1=c_p y^\flat$ everywhere. In particular $y^\flat$ is even. An even analytic series in $s$ is analytic in $1-z=s^2$, hence $\theta y^\flat$ too is analytic at $s=0$. The same identity theorem now applies to $P=x$. At $s=0$ one has $z'=1$, $w=v$, $\lambda=v^{p-1}$. Evaluating gives
\[
 \Lambda_y(\mathcal D P)=c_p\Lambda_{y^\flat}(P),\qquad P=1,x .
\]
These two tests determine the dual map, since their classes are a basis. Finally $h^\flat_0=h_0\circ(\st\Phi_c)^{-1}$. This proves the lemma without evaluating the singular cyclic basis at the centre.
\end{proof}

\subsubsection{The two lines at the central fibre}
Put $e=\eta(0)$ and $q=(\nabla_{\partial_s}\eta)(0)$, using $s$ as base coordinate. These form a basis by the nonzero pairing in Lemma~\ref{mixedlemma}. The Gauss equation in that proof becomes
\[
 (1-s^2)\nabla_{\partial_s}^2\eta-2s\nabla_{\partial_s}\eta-\tfrac3{16}\eta=0 .
\]
Thus for every horizontal $h$ the derivatives in $s$ satisfy
\[
 y_h(0)=h_0(e^2),\qquad y_h'(0)=2h_0(eq),\qquad
 y_h''(0)=2h_0(q^2)+\tfrac38 h_0(e^2).
\]
The even dual is precisely the annihilator of $eq$, since it has dimension two and is contained there. Let $y_+,y_-$ denote the functions obtained from the dual basis vectors of $e^2,q^2$, each zero on $eq$. Their initial columns in the $z$ coordinate are
\begin{equation}\label{centralcolumns}
 v_+=(1,-3/16)^{\mathsf t},\qquad v_-=(0,-1)^{\mathsf t}.
\end{equation}
In particular these are the periods $f^2,(1-z)h^2$ of Section~\ref{analytic}, respectively, by their initial values.

The quotient by $(0,0)$ and the quadratic twist by $-2$ relating it to $E_{1-u}$ are given in \cite[proof of Proposition~7.1, case $d=4$]{BRSTT}. For example, over $\F_{13}$, the fibres at $u=5$ and $1-u=9$ have $16$ and $12$ rational points, respectively, so their Frobenius traces are $-2$ and $2$.

Choose $d$ with $d^2=-2$. An isogeny from $E_u$ to $E_{1-u}$ is given by
\[
 X'=\frac{X+1+u/(4X)}{d^2},\qquad
 Y'=\frac{Y(1-u/(4X^2))}{d^3}.
\]
Indeed, with $B=u/4$, put $R=X+1+B/X$. Then $Y^2=X^2R$ and
$Y^2(1-B/X^2)^2=R((R-1)^2-4B)$. Scaling by $d$ gives the target equation. The map extends across the two poles to the point at infinity and sends the origin to the origin. Its degree is two, as is seen from the quadratic equation for $X$ given $R$ and the recovery of $Y$ at a generic point. It pulls the target invariant differential back to $d\eta$. At the centre it is an endomorphism $\varphi$. Since the base map is $s\mapsto-s$, compatibility of the pullback with the Gauss--Manin connection gives
\[
 \varphi^*e=d e,\qquad \varphi^*q=-d q .
\]
In fact differentiating the pullback identity gives $-\varphi^*q=dq$ at zero. The two eigenlines are thus determined in the smooth frame. Moreover $\varphi^2=[-2]$, since both endomorphisms act by $-2$ on the invariant differential and the tangent map on endomorphisms is injective in characteristic zero.

The extension generated by $d$ is unramified at odd $p$. Its Frobenius sends $d$ to $\epsilon d$. The isogeny extends at good reduction, and functoriality gives
\[
 \varphi^*\Phi_c=\Phi_c(\varphi^\sigma)^* .
\]
The matrices of $\varphi^*$ and $(\varphi^\sigma)^*$ are $\operatorname{diag}(d,-d)$ and $\epsilon\operatorname{diag}(d,-d)$ in the same rational frame. Consequently $\Phi_c$ is diagonal for $\epsilon=1$ and antidiagonal for $\epsilon=-1$. Its determinant is $p$ by the cup product.

\smallskip\noindent\textit{Reflection in the smooth frame.}
The isogeny also explains geometrically why the even subspace in Lemma~\ref{centraldual} is preserved. Put $e(s)=\eta(s)$ and $q(s)=(1-s^2)\nabla_{\partial_s}\eta(s)$. The pairing in Lemma~\ref{mixedlemma} is nonzero throughout the disc, and the Gauss equation gives
\[
 \nabla_{\partial_s}e(s)=q(s)/(1-s^2),\qquad
 \nabla_{\partial_s}q(s)=3e(s)/16.
\]
Consequently the map $I_s$ from the fibre at $s$ to that at $-s$ sending $e(s),q(s)$ to $e(-s),-q(-s)$ is horizontal over reflection. Write $\Phi(s)$ for Frobenius from the fibre at $s^p$ to that at $s$. At zero the isogeny calculation gives $I_0\Phi_c=\epsilon\Phi_c I_0$. Both sides of
\[
 I_s\Phi(s)=\epsilon\Phi(-s) I_{s^p}
\]
are horizontal maps between the same bundles because $(-s)^p=-s^p$. Uniqueness of solutions of the regular connection at zero extends the identity to the disc. Taking symmetric squares eliminates $\epsilon$. For $J_s=\st I_s$, evenness of $y_h$ gives $h_s=h_{-s}J_s$. Indeed, equality on $e(s)^2$ implies equality on $e(s)q(s)$ and $q(s)^2$ by two differentiations. The symmetric-square identity gives the same relation for $h^\flat$. In particular $(\theta y^\flat)(1)=-\tfrac12(d^2y^\flat/ds^2)(0)$, with the left side evaluated in the $z$ coordinate.

\begin{proof}[Proof of Proposition~\ref{exist4}]
In the diagonal case write the two entries of $\Phi_c$ as $a,b'$ with $ab'=p$. By Lemma~\ref{centraldual}, the eigenvalues on the even dual are $p^2/a^2=(b')^2$ and $p^2/(b')^2=a^2$. Their sum is $a_p^2-2p$ and their product is $p^2$.

In the antidiagonal case the two off-diagonal entries have product $-p$, so $\Phi_c^2=-pI$ and $a_p=0$. The symmetric square exchanges the pure-square lines and squares to $p^2I$. Lemma~\ref{centraldual} shows that $M$ exchanges the two column lines of \eqref{centralcolumns} and satisfies $M^2=p^2I$. Its trace is zero and its determinant is $-p^2$. This proves \eqref{centralchar} in both cases. For the antidiagonal case the conclusion is unchanged if only $c_p^2=p^4$ is used. That weaker scalar identity already follows from the mixed eigenvalue $\gamma\in\{p,-p\}$ at $u=8/9$ in \cite[proof of Theorem~9.7(1), p.~70]{I}, since the corresponding geometric eigenvalue also squares to $p^2$.

For the integral information, \eqref{digitbd} and the exponential estimate show that for $i=0,1$ the coefficient of $x$ in $\mathcal D x^i$ is divisible by $p$ and those of degrees at least two are divisible by $p^2$. The latter terms lose at most one digit under $\cR$ by Proposition~\ref{remth}. Constants and linear terms are unchanged by $\cR$. Evaluation at zero therefore gives
\[
 M\equiv
 \begin{pmatrix}G(0)&0\\ H(0)&0\end{pmatrix}\pmod p .
\]
When $\epsilon=1$, Lemma~\ref{sunvalue} gives nonzero trace modulo $p$. An eigenvalue $\chi p$ would force the other eigenvalue to be $\chi p$ also, by the determinant, a contradiction. When $\epsilon=-1$, both signs occur and $H(0)$ is a unit. The relations $Mv_-\in\Qp v_+$ and $Mv_+\in\Qp v_-$ give $M_{11}=-3A/16$ and $M_{00}=3A/16$. The determinant now gives $A(M_{10}+9A/256)=p^2$. Since $A\equiv0\bmod p$ the parenthesis is a unit reducing to $H(0)$, which proves \eqref{centralmatrix}. Finally $\epsilon=-1$ exactly for $p\equiv5,7\bmod8$. Proposition~\ref{det} proves existence and uniqueness for $b\ne0$. The definition in Section~\ref{intro:all} also allows $b=0$. In that case the class is the nonzero row $(\alpha,0)$, so admissibility forces $\det(M-\chi pI)=0$. In the resulting prime classes the second coordinate of $(\alpha,0)(M-\chi pI)$ is $\alpha A\ne0$ by \eqref{centralmatrix}, a contradiction. Together with Proposition~\ref{allprec:thm} and Corollary~\ref{iso}, this proves Theorem~\ref{E}.
\end{proof}

\begin{cor}[A period formula for the slope]\label{centralslope}
At any of the primes with $\epsilon=-1$, set $B_\chi(z)=y_-(z)+\chi(A/p)y_+(z)$. For $0\ne b\in p\Zp$, $z=1-b^2$ and $\alpha\ne0$, the transferred remainder vanishes for the sign $\chi$ precisely when
\[
 \frac{b}{\alpha}=-\frac{B_\chi(z)}{\theta B_\chi(z)}.
\]
\end{cor}
\begin{proof}
Equation~\eqref{centralmatrix} gives $Mv_-=-A v_+$ and $Mv_+=-(p^2/A)v_-$. Hence the column for $B_\chi$ has eigenvalue $-\chi p$. Its annihilator is the one-dimensional row eigenspace for $\chi p$. By the exponential Taylor formula the pairing with $U_z(\alpha+bx)$ is $\alpha B_\chi(z)+b\theta B_\chi(z)$. To check convergence and the denominator, each $\theta^j y_\pm(1)=\Lambda_{y_\pm}(x^j)$ has valuation at least $-1$ by Proposition~\ref{remth} and \eqref{centralcolumns}. For $j\ge1$ the product with $(\log z)^j/j!$ has valuation at least $2j-v_p(j!)-1\ge1$. The same bound holds for the shifted moments of $\theta y_\pm$. The Taylor expansions in $\log z$ therefore converge and agree with these analytic periods by their power series at one. In particular $\theta B_\chi(z)\equiv-1\bmod p$, proving the formula.
\end{proof}

\subsubsection{Two unshifted moments and the exceptional digit}
\begin{cor}\label{centralmoments}
At every $p\ge11$ with $\cH(1)=0$, $-H(0)$ is a nonzero square modulo $p$. Both signs in \eqref{kappa} give the same value $\kappa_p$, and
\begin{equation}\label{centralmomentformula}
 16G(0)H(0)\equiv 3p^2-\tfrac32p^3\kappa_p H(0)\pmod{p^4}.
\end{equation}
In particular $v_p(G(0))=2$. The equality $\kappa_p=0$ is equivalent to $16G(0)H(0)\equiv3p^2\bmod p^4$.
\end{cor}
\begin{proof}
Write $\Phi_c e=a q$ and $\Phi_c q=b'e$ with $a,b'\in\Qp$, $ab'=-p$. Lemma~\ref{centraldual} sends the functional of $y_-$ to $p^2/(b')^2=a^2$ times the functional of $y_+$. Thus $A=-a^2$ by \eqref{centralmatrix}. In particular $a/p$ is a unit and $-H(0)\equiv(p/a)^2\bmod p$.

Use the translation polynomial $D(X)$ of Lemma~\ref{branch}. The translation sum for the weight $x$ has degree at most $(p+1)/2<p$ and is invariant under $X\mapsto X+1$, as in Proposition~\ref{scale}. Hence $\overline{H(X)}=\overline{H(0)}D(0)/D(X)$ in $\Fp[[X]]$. Write $D(X)/D(0)$ as the product of the factors $1+X/i$ for $1\le i\le m$ over the three lengths $m=a_s-1$ of that lemma. The sum of the inverse squares of all these $i$, counted with multiplicity, is zero in $\Fp$. Indeed two lengths are complementary to $p-1$, so their sums add to the full inverse-square sum by $i\mapsto p-i$. The remaining length is $(p-1)/2$, giving half the full sum. The full sum vanishes because $p>3$. With $\lambda$ the sum of the inverses it follows that
\[
 D(X)/D(0)\equiv 1+\lambda X+\tfrac12\lambda^2 X^2\pmod{X^3}.
\]

Now $\mathcal D x=U_{v^{p-1}}\Phi_0(x)H(px)$. Its terms of degrees at least two contribute to the remainder in $p^2L_1$. In fact the degree-two coefficient is in $p^2\Zp$ and its pivot is a unit. Terms of degree at least three are in $p^3\Zp$ by \eqref{digitbd} with exponent bound three, and their remainder loses at most one digit. Consequently
\[
 M_{10}\equiv H(0)\pmod{p^2},\qquad
 M_{11}\equiv p\big([X]H(X)+\ell H(0)\big)\pmod{p^2}.
\]
By \eqref{centralmatrix} the second entry is zero modulo $p^2$, forcing $\lambda=\ell$ in $\Fp$. Therefore $(1+\ell X+\ell^2 X^2/2)\overline{H(X)}$ is constant through degree two. This eliminates the term containing $\mu$ in \eqref{kappa}.

Finally set $Y=C=0$ in the free-parameter division of Proposition~\ref{allprec:thm}, before imposing the constant equation. The subtracted scalar $\chi p$ has zero quotient, and the degree-two term is computed with $G/p$ alone. Thus $\cQ(\mathcal D1)\equiv p^3\kappa_p\bmod p^4$ as a restricted series. Evaluating $\mathcal D1=K_1\cQ(\mathcal D1)+\cR(\mathcal D1)$ at zero gives
\[
 G(0)\equiv M_{00}-\tfrac3{32}p^3\kappa_p\pmod{p^4},
\]
since $K_1Q(0)=-3Q(1)/32$. Also $A H(0)\equiv A M_{10}=p^2-9A^2/256\equiv p^2\bmod p^4$. Multiplying the preceding congruence by $16H(0)$ and using $M_{00}=3A/16$ proves \eqref{centralmomentformula}. The last two assertions use that $H(0)$ is a unit.
\end{proof}

\subsection{Separation of four cubic lifts at 13}

\begin{ex}[The four lifts at 13]\label{fi:pair}
Let $i=0,1,2,3$ index the four lifts in order of increasing absolute discriminant, so that $D=11,19,67,163$, respectively. One Newton step from $t=64$ in $P_D$, followed by \eqref{intro:alpha}, gives
\[
 (X_0,X_1,X_2,X_3):=(\alpha_0^2,\alpha_1^2,\alpha_2^2,\alpha_3^2)
 \equiv(165,140,17,127)\pmod{169}.
\]
Only the lifts of discriminants $-19$ and $-163$ have the same squared weight modulo $13$. Their squared weights differ by $13\bmod169$. By \eqref{isoeq} the corresponding normalized defects agree modulo $13^2$ and differ modulo $13^3$ at every height.

Put $T_i=13X_i$. Since $X_1-X_3\equiv140-127=13\pmod{169}$, we have $T_1-T_3\equiv13^2\bmod13^3$. For $j\ge2$,
\[
 T_1^j-T_3^j=(T_1-T_3)\sum_{a=0}^{j-1}T_1^{j-1-a}T_3^a
 \in 13^{j+1}\Z_{13}.
\]
Thus only the linear term survives in the difference modulo $13^3$. By \eqref{allprec:cat} and Table~\ref{kappatable}, $\chi=-1$, $\mu=-1$ in $\F_{13}$ and $f_{r,1}\equiv\chi\mu^3/16\equiv9\bmod13$. Consequently, for every $r\ge1$,
\begin{equation}\label{fi:pairdifference}
 D_r(u_1)-D_r(u_3)=F_r(T_1)-F_r(T_3)
 \equiv 9\cdot13^2=1521\pmod{2197}.
\end{equation}

\smallskip\noindent\textit{A finite calculation independent of the formal interpolation series.}
Write $p=13$ and $Y_{i,r}=D_r(u_i)$. The following entries are reduced modulo $p^5=371293$.
\begin{center}
\small
\begin{tabular}{@{}lrrrr@{}}
\toprule
Discriminant & $-11$ & $-19$ & $-67$ & $-163$\\
\midrule
$X_i$     & 370275 & 247556 & 238814 & 345732\\
$Y_{i,1}$ & 68457 & 357395 & 28833 & 316328\\
$Y_{i,2}$ & 172756 & 115413 & 331031 & 63361\\
$Y_{i,3}$ & 69835 & 109160 & 230307 & 285596\\
$Y_{i,4}$ & 217034 & 27871 & 34774 & 204307\\
$Y_{i,5}$ & 274156 & 84993 & 91896 & 261429\\
\bottomrule
\end{tabular}
\end{center}
To reproduce the table, lift the roots from $t=64\bmod13$ by Newton iteration modulo $13^{20}$ and use \eqref{intro:params}--\eqref{intro:alpha}. Sum by the recurrence in Section~\ref{certs}, retaining the prefixes of lengths $13^r$ for $0\le r\le5$. Keep the valuation of $g_j$ separately from its unit part, so only units are inverted. Division by $13^{3r}\alpha_i$ leaves at least five digits. By Proposition~\ref{stability} the last row holds at every height $r\ge5$ at this precision. The common residue for $-19,-163$ modulo $169$ is $129$ at height one and $155$ thereafter.

Fix $r$ and put $Y_i=Y_{i,r}$. Let $N_j(X)=\prod_{\ell<j}(X-X_\ell)$ and $Q_{-1}=0$. For $0\le j\le2$ compute
\[
 a_j=\frac{Y_j-Q_{j-1}(X_j)}{N_j(X_j)},\qquad Q_j=Q_{j-1}+a_jN_j .
\]
The first three nodes are distinct modulo $p$, so these divisions preserve precision. At height one the coefficients are $(68457,300768,36842)$ and $Q_2(X_3)\equiv344889\bmod p^5$. For the five rows in order the values of $Q_2(X_3)$ modulo $p^5$ are
\[
 344889,\quad91922,\quad314157,\quad232868,\quad289990.
\]
Substitution gives, at every height,
\[
 (a_0,a_1/p,a_2/p^2)\equiv(12,9,10)\pmod p,\qquad
 Y_3-Q_2(X_3)\equiv12p^4\pmod{p^5}.
\]
Now $N_3(X_3)/p\equiv7\bmod p$, so the exact fourth coefficient
$a_3=(Y_3-Q_2(X_3))/N_3(X_3)$ satisfies $a_3/p^3\equiv12/7=11$ in $\Fp$. Since $p\mid N_2(X_3)$, the quadratic and cubic terms in $Y_1-Y_3$ vanish modulo $p^3$. The linear term gives $9p^2$ as in \eqref{fi:pairdifference}. The successive errors of valuations $1,2,4$ also give the first row of Proposition~\ref{fi:minimal} by the unit-pivot argument at the end of its proof.

\end{ex}

\subsection{The least degree on the repeated branch places}\label{fi:finite}
At a fixed prime the bound $k-1$ in Proposition~\ref{allprec:thm} holds simultaneously for all admissible lifts of a given sign. On the finite list in Table~\ref{branchplaces}, two primes have more than one lift. Write $X_i=\alpha_i^2$, $Y_i=D_r(u_i)$ and let $m_p(r,k)$ be the least degree of a polynomial over $\Zp$ taking the values $Y_i\bmod p^k$ at these nodes. Order the four lifts at $13$ as in Example~\ref{fi:pair}, and the three at $37$ by $D=19,43,163$.

\begin{prop}[Least interpolation degree on the cubic lifts]\label{fi:minimal}
For every height $r\ge1$, the least degrees are
\[
\begin{array}{c|ccccc}
\text{precision }k&1&2&3&4&k\ge5\\ \hline
m_{13}(r,k)&0&1&2&2&3\\
m_{37}(r,k)&0&1&2&2&2
\end{array}
\]
At each other prime in Table~\ref{branchplaces} there is one node and a constant suffices.
\end{prop}
\begin{proof}
Set $N_0(X)=1$ and $N_j(X)=\prod_{i<j}(X-X_i)$. Let $a_j$ be the $j$th Newton coefficient of $F_r(pX)$ at the ordered nodes and put $e_j=v_p(N_j(X_j))$. At $13$, Example~\ref{fi:pair} gives $X_i\equiv165,140,17,127\pmod{169}$. Only $X_1,X_3$ coincide modulo $13$, and their difference has valuation one. At $37$, one Newton step from $t=64$ in \eqref{intro:alpha} using $P_D(t)=0$ gives $X_i\equiv1183,77,793\pmod{1369}$, distinct modulo $37$. Hence $e_j=0$ except for $e_3=1$ at $13$.

The $j$th divided difference of $(1-Xt)^{-1}$ is $t^j\prod_{i=0}^j(1-X_it)^{-1}$, by the recursion for divided differences. Comparing powers of $t$ shows that the $j$th divided differences of $X^n$ are integral for all $n$, vanish for $n<j$, and equal one for $n=j$. Thus $a_j\equiv p^j f_{r,j}\pmod{p^{j+1}}$ even for the colliding nodes. By \eqref{allprec:cat} and Table~\ref{kappatable}, the residues of $p^{-j}a_j$ are respectively $(12,9,10,11)$ at $13$ and $(21,3,12)$ at $37$. In particular $v_p(a_j)=j$ for every index on the list.

The $j$th Newton term vanishes at the earlier nodes and has valuation $j+e_j$ at $X_j$. At all later nodes it has at least this valuation because the exceptional denominator occurs only at the final node. Truncating the Newton polynomial before the first $j$ with $j+e_j\ge k$ gives a polynomial of the required precision. If all terms survive, use the entire interpolant. Conversely, a polynomial of degree less than $j$ matching the first $j$ values must have its first $j$ Newton coefficients congruent to the corresponding $a_i$ modulo $p^k$. This follows by evaluating successively at $X_0,\ldots,X_{j-1}$, where every $N_i(X_i)$ is a unit. At $X_j$ the discrepancy then has valuation $j+e_j$ when $j+e_j<k$. This excludes all smaller degrees and gives the two rows of the table.
\end{proof}
The two defects at the repeated residue first separate modulo $13^3$. For interpolation on all four nodes a cubic term first becomes necessary modulo $13^5$.

\section{What determines the common first digit, and can it vanish?}\label{q:digit}
The interpolation formula separates two kinds of information. Its linear coefficient distinguishes nearby squared weights. Its constant term modulo $p$ is the same at every height. We now compute this term directly in $\Fp$ from the column of integral division in Section~\ref{q:den}. We then determine what a zero of this digit would imply for the valuation at an arbitrary prefix.

\subsection{A prime-field test for the exceptional digit}\label{k4}
The definition of $\kappa_{p,\chi}$ uses a shifted sum modulo $p^2$. Its value can also be read from a polynomial antidifference over $\Fp$. In particular the sign drops out. In the following prime-field calculations $p\ge11$, $p\equiv5,7\bmod8$, $m=\lfloor p/4\rfloor$, $h=(p-1)/2$, and $Q=X^p-X$. Use the normalization
\[
 D(X)=\prod_{a\in\{m,h,p-1-m\}}\prod_{j=1}^{a}(1+X/j),
 \qquad \Delta V=V(X+1)-V(X).
\]
This $D$ is the string polynomial of Lemma~\ref{branch} divided by its value at zero. The germ notation $G,H,\ell$ is that of Section~\ref{universal}.

\begin{prop}[A cubic coefficient]\label{k4:primitive}
There exists $V\in\Fp[X]$ of degree at most $3h+1$ with $\Delta V=D$ and $V(0)=0$. For every such $V$ one has
\[
 \boxed{\ \kappa_{p,+1}=\kappa_{p,-1}=-[X^3]V.\ }
\]
\end{prop}
\begin{proof}
First, the translation formula gives
$\sum_{i\in\Fp}D(X+i)=D(X)\bar G(X)=0$.
Divide $D$ by $Q$, writing $D=D_0+QD_1$ with $\deg D_0<p$ and $\deg D_1\le h-1$. The same sum for $D_0$ is zero, because the sum for $D_1$ vanishes by the power sums and $Q$ is invariant. The coefficient of $X^{p-1}$ in $D_0$ is consequently zero. Triangular division by $\Delta X^i=iX^{i-1}+\cdots$ for $1\le i<p$ now gives polynomials $A,B$ of degrees at most $p-1,h$, zero at the origin, with
$\Delta A=D_0$ and $\Delta B=D_1$. Thus $V=A+QB$ has the desired properties. Two choices differ by an invariant polynomial of degree less than $2p$, hence by a multiple of $Q$ after normalization. Indeed subtract the leading multiple of $Q$ if the degree is $p$, the only possible positive degree of an invariant below $2p$ by its leading difference.

The corresponding translated numerator for $H$ is $\sum_i(X+i)D(X+i)$, which is invariant of degree at most $3h+1-(p-1)=h+1<p$. Hence $D\bar H=\bar H(0)$. Also $D(X)D(-X)=(1-X^{p-1})^3$, by pairing the factors indexed by $j$ and $p-j$. In this calculation put $H_j=\sum_{i=1}^j1/i$, with $H_0=0$. Reflection gives $H_{p-1-m}=H_m$. The indices $m<i\le h$ correspond to the odd numbers $1\le p-2i\le h$. Consequently
\[
 H_h-H_m=-2\sum_{\substack{1\le j\le h\\j\text{ odd}}}\frac1j
          =-2(H_h-H_m/2),
\]
and hence $2H_m=3H_h$. Moreover
\[
 2(2^{p-1}-1)/p\equiv\sum_{i=1}^{p-1}(-1)^{i-1}/i=-H_h\pmod p
\]
by expanding $2^p$. Thus $D'(0)=2H_m+H_h=4H_h=\ell$. The product identity determines the quadratic coefficient, so
$D\equiv1+\ell X+\ell^2 X^2/2\bmod X^3$.
It follows from \eqref{kappa} that $\kappa_{p,\chi}=-\frac23[X^2]F$, where
$F=D\,\overline{G/p}$.

To calculate $F$ work first with fractions of integral polynomials having monic denominators. Reduction makes sense in this localization. The numerator of $G$ over $(X+1)_{p-1}^3$ is divisible by $p$ since its reduction vanishes as a germ. From $L_1(X)G(X+1)=G(X)-1+L_p(X)$ and $D(X+1)=D(X)\bar L_1(X)$ one obtains
\[
 \Delta F=D\,\overline{(L_p-1)/p}.
\]
For each $s=1/4,1/2,3/4$, let $a+1$ represent $s$ modulo $p$ with $0\le a<p-1$, and write $s=a+1-pc_s$. The three $a$'s are $m,h,p-1-m$ and $\sum_s c_s=3/2$. In $(X+s)_p$ the factors, indexed by their representatives $1\le j\le p$, are $X+j+p(\mathbf 1_{j\le a}-c_s)$. Dividing by $(X+1)_p$ and multiplying all three first-order expansions gives
\[
 \overline{(L_p-1)/p}=D'/D-\tfrac32 Q'/Q .
\]
Consequently $F-V'+\tfrac32 VQ'/Q$ is invariant. Its only possible finite poles lie in $\Fp$, and it is regular at zero since $V(0)=0$. Translation eliminates all the possible poles. This polynomial has degree at most $3h$ since $G/p$ is bounded at infinity and the other two terms have degree at most $3h$. It is therefore a linear combination of $1,Q$. As $Q'/Q=X^{-1}+O(X^{p-2})$ at zero, comparing quadratic coefficients gives $[X^2]F=(3-3/2)[X^3]V$, as claimed.
\end{proof}

\subsubsection{The exceptional Smith column and the first digit}\label{col5:sec}
The coefficient in Proposition~\ref{k4:primitive} has a second interpretation that uses only the triangular bases of Section~\ref{smith}. The special column responsible for the denominator of the affine remainder also determines the first normalized digit. Retain $D=D_0+QD_1$ with $Q=X^p-X$ and $\deg D_0<p$. Write $\mathcal P$ for the reduction modulo $p$ of the monic polynomial $P_{j_*}$ of \eqref{division}, where $j_*=(p-3)/2=h-1$. All polynomial operators below act on the variable $X$.

\begin{prop}[Two evaluations of one column]\label{col5:exception}
The polynomial $\mathcal P$ is proportional to $D_1(-X)$ by a nonzero scalar, and
\[
 K_1\mathcal P=C_0=-\tfrac{3}{32}\mathcal P(1)\in\Fp^\times .
\]
For the two signs, with $V$ as in Proposition~\ref{k4:primitive},
\begin{equation}\label{col5:digit}
 \kappa_{p,\chi}=\frac{\mathcal P(0)}{C_0},\qquad
 d_{p,\chi}=\frac{\mathcal P(0)}{\mathcal P(1)}
           =\frac{D_1(0)}{D_1(-1)}.
\end{equation}
More generally, $[X^i]V=-[X^{i-3}](D\mathcal P)/C_0$ for $3\le i<p$.
\end{prop}
\begin{proof}
For $K_1$ the three string lengths in $H_p$ of Section~\ref{smith} are the least residues of $-1/4,-1/2,-3/4$. As a multiset they are $m,h,p-1-m$. Therefore
\[
 \overline{H_p(X)}
 =cD(-X)=cD_0(-X)-cQ(X)D_1(-X),\qquad
 c=(-1)^{3h}m!\,h!\,(p-1-m)!\in\Fp^\times .
\]
The exponent $k$ in \eqref{division} is one. Uniqueness of division by $Q$ gives $\mathcal P=-cD_1(-X)$. In the proof of Proposition~\ref{hasse}, the only possible nonintegral column has $\overline{K_1P_{j_*}}$ a nonzero affine polynomial in the kernel of the Hasse row. Here that row is $(0,\overline{H(0)})$ with second entry nonzero, so $K_1\mathcal P$ is a nonzero constant. Evaluating at zero gives $C_0$.

The polynomial identity $(X+1)^3D(X+1)=B_4(X)D(X)$ implies
\[
 \Delta(X^3D(X)\mathcal P(X))=-D(X)K_1\mathcal P(X)=-C_0D(X).
\]
Consequently $X^3D\mathcal P+C_0V$ is invariant, vanishes at zero and has degree at most $3+3h+(h-1)=2p$. It is a linear combination of $Q$ and $Q^2$. Indeed a nonconstant invariant has degree divisible by $p$ by the leading coefficient of its first difference. Subtracting a multiple of $Q^2$ and then one of $Q$ suffices. Both $Q$ and $Q^2$ have zero coefficients in degrees $3$ through $p-1$. The coefficient in degree $p$ of $Q$ need not vanish, but the coefficient of $X$ in $V$ is not fixed under $V\mapsto V+aQ$. Thus the coefficient assertion holds for $3\le i<p$, and through $i=p$ if $V$ is chosen with $V'(0)=0$. With $D(0)=1$, taking $i=3$ and using $d_{p,\chi}=-(3/32)\kappa_{p,\chi}$ proves \eqref{col5:digit}.
\end{proof}

This also gives a criterion with no division by $p$. Put $c_j=g_j256^{-j}\bmod p$ for $0\le j\le m$. The values of $D$ on $0,\ldots,p-1$ are $c_0,\ldots,c_m,0,\ldots,0$ by the ratio recurrence and the last string in the product. Interpolation gives
\[
 D_0(X)=\sum_{j=0}^m c_j\big(1-(X-j)^{p-1}\big).
\]
At each $a\in\Fp$ one has $D_1(a)=D_0'(a)-D'(a)$ since $Q'(a)=-1$. In particular $D'(0)=\ell$ and $D'(-1)=0$ by the three factors at $-1$. Differentiation at the two nodes gives
\[
 D_1(0)=-\ell-\sum_{j=1}^m\frac{c_j}{j},\qquad
 D_1(-1)=-\sum_{j=0}^m\frac{c_j}{j+1}\ne0.
\]
Thus vanishing of the first digit is equivalent to $\ell+\sum_{j=1}^m c_j/j=0$ in $\Fp$.

\subsubsection{A harmonic formula with a linear number of field operations}\label{k4:harmonic}
Put $c_j=g_j256^{-j}\bmod p$ for $0\le j\le m$ and define
\[
 P(x)=\sum_{j=0}^m c_j(1-x)^j=\sum_{t=1}^m a_t x^t,\quad
 d_t=H_{h+t}-H_h,\qquad e_t=\sum_{i=1}^t d_i/i.
\]
The constant coefficient is zero by Lemma~\ref{sunvalue}. The symbols $d_t,e_t$ here are local to this calculation.
\begin{cor}\label{k4:sum}
For both signs,
\[
 \kappa_{p,\chi}=\sum_{t=1}^{m}\frac{a_t}{t}(e_t+H_h d_t).
\]
\end{cor}
\begin{proof}
Keep the polynomials $A,B$ used above. At the integers $0,\ldots,p-1$ the values of $D$ are $c_0,\ldots,c_m,0,\ldots,0$, by the ratio recurrence up to $m$ and the last string of factors thereafter. Hence $A(i)=\sum_{j<i}c_j$ for $1\le i\le m$, and $A(i)=0$ for $i>m$. The Lagrange polynomial at $i$ is $1-(X-i)^{p-1}$. For $i\ne0$ its cubic coefficient is $-1/i^3$. Writing $H_j^{(s)}=\sum_{i=1}^j i^{-s}$ gives
\[
 [X^3]A=-\sum_{i=1}^m i^{-3}\sum_{j<i}c_j
 =\sum_{j=0}^m c_j H_j^{(3)}
\]
because $\sum c_j=0$.

At $-i$ for $1\le i\le h$, two strings of $D$ vanish. Differentiation of $D=D_0+QD_1$ and Lagrange interpolation of $D_0$ give
$D_1(-i)=D_0'(-i)=-\sum_{j=0}^m c_j/(i+j)$.
Thus $B(-n)=\sum_j c_j(H_{n+j}-H_j)$ for $0\le n\le h$. The $k$th forward difference in $n$ of $H_{n+j}-H_j$ at zero is
$(-1)^{k-1}/(k\binom{j+k}{k})$ for $1\le k\le h$, by taking successive differences of $1/(n+1+j)$. The quadratic coefficient of $\binom{-X}{k}$ is $(-1)^kH_{k-1}/k$. Newton interpolation of $B$ therefore yields
\[
 [X^3]V=[X^3]A-[X^2]B
 =\sum_j c_j H_j^{(3)}+
 \sum_{k=1}^h\frac{H_{k-1}}{k^2}
 \sum_j\frac{c_j}{\binom{j+k}{k}}.
\]

To change basis, the first sum equals
$-\sum_t (a_t/t)\sum_{i=1}^t H_i/i$.
Indeed $c_j=(-1)^j\sum_{t\ge j}\binom tj a_t$, and for $t\ge1$ partial alternating binomial summation gives
$\sum_{j=i}^t(-1)^j\binom tj=(-1)^i\binom{t-1}{i-1}$.
The two elementary sums needed here are
\[
 \sum_{i=1}^t\frac{(-1)^{i-1}}{i}\binom ti=H_t,\qquad
 \sum_{i=1}^t\frac{(-1)^{i-1}}{i^2}\binom ti=\sum_{i=1}^t\frac{H_i}{i}.
\]
For the first integrate $(1-(1-z)^t)/z$ from zero to one, first in powers of $z$ and then as a geometric sum in $1-z$. For the second subtract its value at $t-1$. The difference of the binomial coefficients is $\binom{t-1}{i-1}=(i/t)\binom ti$, giving $H_t/t$ by the first identity. Both sides start at zero for $t=0$. For the inner sum in the second term use
\[
 \sum_j\frac{c_j}{\binom{j+k}{k}}=k\int_0^1 x^{k-1}P(x)\,dx
 =\sum_t\frac{k a_t}{k+t}.
\]
Integration here denotes the polynomial functional $x^b\mapsto1/(b+1)$, with $b+1\le h+m<p$. The first equality follows by repeated integration by parts. Finally
\begin{align*}
 t\sum_{k=1}^h\frac{H_{k-1}}{k(k+t)}
 &=\sum_{i=1}^t\sum_{k=1}^h H_{k-1}\left(\frac1{k+i-1}-\frac1{k+i}\right)\\
 &=\sum_{i=1}^t\left(\frac{H_i+H_h-H_{h+i}}{i}-\frac{H_h}{h+i}\right).
\end{align*}
For the second equality shift the second sum by one, leaving $\sum_{k=1}^h1/(k(k+i))-H_h/(h+i)$. The terms $\sum H_i/i$ cancel, giving the result by Proposition~\ref{k4:primitive}.
\end{proof}
For an implementation without a binomial transform set $M_0=m(m+1)$, $a_0=0$, $a_1=-\sum_j j c_j$. Then for $0\le r\le m-2$,
\begin{align*}
 (r+2)(r+1)(r+\tfrac32)a_{r+2}
 =&\ (r+1)\big(2(r+1)^2-M_0\big)a_{r+1}\\
 &-(r+\tfrac12)\big(r(r+1)-M_0\big)a_r .
\end{align*}
Indeed the ratio of successive $c_j$ gives the equation
$(\theta^3-z(\theta-m)(\theta+m+1)(\theta+1/2))P(1-z)=0$,
where $\theta=z\,d/dz$. Divide by $z$, put $z=1-x$ and compare the coefficient of $x^r$. All pivots are units in the indicated range. The test only uses arithmetic in $\Fp$. The possibility of cancellation in the final sum is a separate nonvanishing question.

\subsubsection{A shorter binomial criterion}\label{k4:shortsec}
The harmonic formula admits a reduction to a single sum of length $\lfloor p/8\rfloor$. Write $\mu_-=-1/\overline{H(0)}$ for the parameter in \eqref{mu} at sign $-1$. The Fermat quotient is $q_p(2)=(2^{p-1}-1)/p\bmod p$.
\begin{prop}[A binomial criterion]\label{k4:short}
At either sign one has
\begin{equation}\label{k4:eighth}
 \boxed{\displaystyle
 \kappa_{p,\chi}=2\mu_-\left(1-2q_p(2)+
 \sum_{j=1}^{\lfloor p/8\rfloor}
 \frac{\binom{2j}{j}^2}{16^j}
 \left(\frac1{2j}+\frac1{2j+1}\right)\right).}
\end{equation}
In particular the exceptional primes are exactly those at which the parenthesis is zero in $\Fp$.
\end{prop}

\begin{proof}
The main step is a rational identity for squares of Legendre polynomials. Define
\[
 \delta_t=\sum_{i=1}^t\frac{2}{2i-1},\qquad
 \epsilon_t=\sum_{i=1}^t\frac{\delta_i}{i}\qquad(t\ge0).
\]
On even polynomials in $x$ over $\Q$ let $\mathcal B,\mathcal A$ annihilate the constant term and send $x^{2t}$ for $t\ge1$ to $\delta_t/t,\epsilon_t/t$, respectively. For $t\le m$ these numbers reduce modulo $p$ to $d_t/t,e_t/t$ because $h\equiv-1/2\bmod p$.

Let $P_n$ denote the Legendre polynomial and put $R_n(x)=P_n(x)^2$, $a=1-x^2$, $N=n(n+1)$, $\partial=d/dx$. The identities used below are
\[
 \partial(aP_n')=-N P_n,\qquad
 (n+1)P_{n+1}=(n+1)xP_n-aP_n',\qquad
 nP_{n-1}=nxP_n+aP_n'.
\]
For example, all three follow by coefficient comparison in
$\sum_{n\ge0} P_n(x)w^n=(1-2xw+w^2)^{-1/2}$ after differentiation in $x,w$. In particular $P_n(1)=1$. Define operators
\[
 L=\partial a\partial a\partial,\qquad
 \mathcal T R=x^2R-xaR'.
\]
Here juxtaposition with $a$ means multiplication by $a$. Since
$a\partial(aR_n')=2(aP_n')^2-2NaR_n$, differentiation gives
\begin{equation}\label{k4:square}
 LR_n=-4N(aR_n'-xR_n),\qquad xLR_n=4N\mathcal T R_n .
\end{equation}
The same adjacent-degree identities, squared and subtracted, yield
\begin{equation}\label{k4:adj}
 (n+1)^2R_{n+1}-n^2R_{n-1}=(2n+1)\mathcal T R_n\qquad(n\ge1).
\end{equation}

For every even polynomial $R$ the two functionals satisfy
\begin{equation}\label{k4:dual}
 \mathcal B(xLR)=0,\qquad
 \mathcal A(xLR)=8R(1)-4\mathcal B(\mathcal T R).
\end{equation}
For the constant $1$ the second identity uses $\mathcal B(x^2)=2$. For $R=x^{2t}$, $t\ge1$, applying the functional with values $u_i/i$ to $xLR$ gives
\[
 4t\big((2t-1)u_{t-1}-4tu_t+(2t+1)u_{t+1}\big).
\]
The first term at $t=1$ is zero since $u_0=0$. For $u=\delta$ the two successive weighted differences cancel. For $u=\epsilon$, use $\epsilon_t-\epsilon_{t-1}=\delta_t/t$ to obtain $4(\delta_t+2t)/(t+1)$. This equals $8-4\mathcal B(\mathcal T x^{2t})$ since
$\mathcal B(\mathcal T x^{2t})=(2-\delta_t)/(t+1)$. This proves \eqref{k4:dual}.

For $n>0$ equations \eqref{k4:square} and \eqref{k4:dual} now give
\[
 \mathcal B(\mathcal T R_n)=0,\qquad
 \mathcal A(\mathcal T R_n)=2/(n(n+1)).
\]
Write $B_n^*=\mathcal B(R_n)$ and $A_n^*=\mathcal A(R_n)$. At $n=1$ both values equal $2$. Apply \eqref{k4:adj} at $n=2j$, $j\ge1$. With $c_j^*=\binom{2j}{j}^2/16^j$, the first recurrence gives
\[
 B_{2j+1}^*=2\prod_{i=1}^j\left(\frac{2i}{2i+1}\right)^2
 =\frac{2}{(2j+1)^2 c_j^*}.
\]
The second recurrence divided by $(2j+1)^2 B_{2j+1}^*$ gives
\[
 \frac{A_{2j+1}^*}{B_{2j+1}^*}-\frac{A_{2j-1}^*}{B_{2j-1}^*}
 =c_j^*\left(\frac1{2j}+\frac1{2j+1}\right).
\]
This is the desired telescoping relation.

It remains to identify the polynomial and normalization in the finite field. For $n=m$, write $R_m(x)=U(1-x^2)$, so $U(0)=1$. Substituting $z=1-x^2$ in \eqref{k4:square} gives
\[
 z^2(1-z)U'''+(3z-\tfrac92 z^2)U''+
 (1+(m(m+1)-3)z)U'+\tfrac12m(m+1)U=0 .
\]
After multiplication by $z$ this is the equation for $P(1-z)$ immediately following Corollary~\ref{k4:sum}. Its initial coefficient determines all coefficients through degree $m$ by the nonzero pivots $1^3,\ldots,m^3$. Thus $R_m(x)\equiv P(x^2)\bmod p$. Since $m=2j+1$ with $j=\lfloor p/8\rfloor$, one has
\[
 a_1=[x^2]R_m=P_m'(0)^2=m^2P_{m-1}(0)^2=m^2 c_j^*\pmod p .
\]
On the other hand $a_1=-\overline{H(0)}$ by the definition of $P$, hence $B_m^*\equiv2\mu_-\bmod p$. All denominators in the two recurrences are units for these indices. Corollary~\ref{k4:sum} says precisely that $\kappa_{p,\chi}=A_m^*+H_hB_m^*$ after reduction. Summing the recurrence for the ratios and using $H_h=-2q_p(2)$ proves \eqref{k4:eighth}.
\end{proof}
The factor $2\mu_-$ is a unit by Lemma~\ref{sunvalue}. Formula~\eqref{k4:eighth} isolates the remaining issue as a congruence between a length-$\lfloor p/8\rfloor$ binomial sum and a Fermat quotient.

\subsection{The normalized endpoint over a coefficient extension}\label{ram4}
Let $p\ge11$ with $\cH(1)=0$, $v=1/256$ and $\chi\in\{1,-1\}$. Let $L/\Qp$ be any finite extension with integers $\OO$, equipped with a specified $\Qp$-automorphism $\sigma$. In the unramified CM application we take arithmetic Frobenius. The algebraic assertions here apply to any specified automorphism in either case, including the identity. No lift of residue Frobenius is presumed to exist. The normalization is $v_p(p)=1$, and reduction modulo $p$ means modulo $p\OO$, even when this quotient has nilpotents.

For $\alpha,b\in\OO$ with $v_p(b)>1/(2(p-1))$ put
\[
 z=1-b^2,\quad w=vz,\quad f=\alpha+bx,\quad
 Z_\sigma=\mathcal D(U_z f)-\chi p\,U_{\sigma z}\sigma(f).
\]
Here $U_z f$ means multiplication by $\exp(x\log z)$. The radius assumption gives convergence in the Tate algebra and on some larger disc. Call the pair \emph{admissible} if $\cR Z_\sigma=0$. This is a condition on two coefficients. We first solve these two equations and express the normalized endpoint as a function of the squared weight and the prefix index. This will determine the valuation at every prefix even if the first digit vanishes. The same two coordinates enter the converse in Section~\ref{q:heights}.

\subsubsection{An integral change of coordinates}
Let $N$ be the column matrix of the action in Section~\ref{sec:det}, so $\cR(\mathcal D F)=N\cR F$ in coordinates ordered by constant term followed by linear coefficient. Thus $N$ is the transpose of the row matrix. Put
\[
 P=\operatorname{diag}(1,p),\qquad
 S=p^{-1}P^{-1}NP=\begin{pmatrix}A&B\\ C&D\end{pmatrix}.
\]
\begin{lem}\label{ram4:matrix}
Here $A,B,C,D$ denote the entries of $S$ in this matrix calculation. The entries of $S$ lie in $\Zp$, $A\in p\Zp$ and $B\equiv H(0)\not\equiv0\bmod p$. The map
\[
 \Theta(\alpha,\beta)=P^{-1}\cR\big(U_{1-p^2\beta^2}(\alpha+p\beta x)\big)
\]
is the identity plus $p$ times a pair of integral restricted series. It has an inverse of the same form over $\Zp$ and commutes with $\sigma$ on $\OO^2$.
\end{lem}
\begin{proof}
The two columns before applying $P^{-1}$ and dividing by $p$ come from
\[
 U_{v^{p-1}}\Phi_0(x)G(px),\qquad
 p\,U_{v^{p-1}}\Phi_0(x)H(px).
\]
By the translation argument for $G$ in Section~\ref{universal}, both inner germs, including the factor $p$ in the second, have valuation at least $j+1$ in degree $j$. The estimates of Proposition~\ref{allprec:thm} give linear coefficients in $p^2\Zp$ and contributions to the remainder from degrees $\ge2$ in $p^3\Zp[x]$. The two constant terms before division are $G(0)$ and $pH(0)$. Lemma~\ref{sunvalue} gives the assertions about $A,B$.

For the coordinate change the coefficient of $x^j$ in $U_{1-p^2\beta^2}$ has Gauss valuation at least $2j-v_p(j!)$. The term $j=1$ in the product with $\alpha+p\beta x$ involves only degrees one and two, with integral remainders. Terms with $j\ge2$ have valuation at least four before the possible one-digit loss of Proposition~\ref{remth}. Thus the unscaled remainder differs from $\alpha+p\beta x$ by a series divisible by $p^2$. The scaling $P^{-1}$ loses at most one digit. Write $\Theta=I+pE$. Solving $X=Y-pE(X)$ by iteration in the two-variable integral Tate algebra gains one digit per step since integral restricted series are $1$-Lipschitz on its unit ball. This yields an inverse with coefficients in $\Zp$, also valid after extension to $\OO$.
\end{proof}

\begin{prop}[Descent and orbit criterion]\label{ram4:orbit}
Every admissible pair has $b\in p\OO$. For such a pair write $b=p\beta$. The complete set of admissible pairs is given, without any spectral assumption on $N$, by
\begin{align}
 &a\in\OO,\qquad
 \sigma^2 a-\chi\,\operatorname{tr}(S)\,\sigma a+\det(S)a=0,\label{ram4:scalar}\\
 &c=B^{-1}(\chi\sigma a-Aa),\qquad
 (\alpha,\beta)^{\mathsf t}=\Theta^{-1}(a,c).\label{ram4:recover}
\end{align}
For any nonzero admissible pair, $\alpha b\ne0$, $v_p(b)=1+v_p(\alpha)$ and
\begin{equation}\label{ram4:slope}
 \frac{b}{p\alpha}\equiv\mu\frac{\sigma\alpha}{\alpha}\pmod{p\OO}.
\end{equation}
With the identity $N^2=p^2 I$ of Proposition~\ref{exist4}, all admissible pairs are fixed by $\sigma^2$. For each $\alpha\in\OO^{\sigma^2}$ there is exactly one admissible $b$. For arithmetic Frobenius on an unramified extension of degree $m$, the pairs therefore descend to the unramified subextension of degree $\gcd(m,2)$.
\end{prop}
\begin{proof}
First consider $0<t=v_p(b)<1$ in the stated radius. Put $\cR(U_z f)=a+dx$. Proposition~\ref{hasse} with $\cH(1)=0$ shows that the linear coefficient of the remainder of every integral monomial is integral, while the constant coefficient loses at most one digit. The coefficient of $x^j$ in $U_z$ for $j\ge1$ has valuation at least
\[
 2jt-v_p(j!)\ \ge\ 2t+(j-1)\big(2t-1/(p-1)\big)\ \ge\ 2t.
\]
It follows that $v_p(d-b)\ge2t$ and $v_p(a)\ge\min(0,2t-1)$. The first coordinate of the twisted equation is
\[
 pAa+Bd=\chi p\sigma a .
\]
Both terms involving $a$ have valuation at least $\min(1,2t)>t$, whereas $v_p(Bd)=t$. This is impossible. In particular the entire range between the exponential convergence boundary and $p\OO$ contributes no further solutions.

Now set $(a,c)^{\mathsf t}=\Theta(\alpha,\beta)$ with $\beta=b/p$. The equation is precisely $S(a,c)^{\mathsf t}=\chi(\sigma a,\sigma c)^{\mathsf t}$, since $\sigma$ fixes the quotient basis and $\mathcal D$ descends by Proposition~\ref{det}. Solve its first row for $c$ using the unit $B$. Substitution in the second row, multiplied by $B$, gives \eqref{ram4:scalar}. Each operation is reversible. For $a=0$ equation \eqref{ram4:recover} gives $c=0$, hence the zero pair. Otherwise $v_p(c)=v_p(a)$ since $\sigma$ preserves valuations and $A\in p\Zp$. The inverse of Lemma~\ref{ram4:matrix} fixes zero, so $\alpha-a,\beta-c$ have valuation at least $1+v_p(a)$. Dividing by $\alpha$ yields \eqref{ram4:slope} since $\mu=\chi/\overline{H(0)}$.

If $S^2=I$, then $B\ne0$ implies $\operatorname{tr}S=0$ by the upper right entry of its square. The diagonal gives $\det S=-1$. Thus \eqref{ram4:scalar} becomes $\sigma^2 a=a$. Both components of \eqref{ram4:recover} are then fixed by $\sigma^2$. The map from $a$ to $\alpha$ is $a\mapsto a+pE_0(a)$ with $E_0$ a $1$-Lipschitz map of $\OO^{\sigma^2}$ to itself, since $a\mapsto c$ is $1$-Lipschitz. The inverse again follows by contraction. The statement for an unramified extension follows from cyclic Galois theory.
\end{proof}

\subsubsection{The endpoint for a conjugate pair}
For a nonzero admissible pair put $W(N)=W_f(N;w)$ and $S_r=W(p^r)$. The next result uses only admissibility and the two identities $\sigma^2\alpha=\alpha$, $\sigma^2 b=b$ from Proposition~\ref{ram4:orbit}. In this subsection $T$ denotes a formal variable.
\begin{prop}[A series with a conjugation parameter]\label{ram4:series}
Put $\lambda=\sigma\alpha/\alpha$, a unit with $\sigma\lambda=\lambda^{-1}$. For fixed $p,\chi$ there is a single series, independent of the pair,
\[
 \mathcal J_*(T,\Lambda;x)\in\Zp\langle x\rangle[\Lambda,\Lambda^{-1}][[T]]
\]
whose reduction modulo $p$ is independent of $x$, such that for $n\ge1$
\begin{equation}\label{ram4:prefix}
 W(pn)-\chi p\,\sigma W(n)
 =-p^3 n^3 g_n v^n\alpha\,\mathcal J_*(p\alpha^2,\lambda;n).
\end{equation}
The coefficient of its first variation is a unit. More precisely, put
$F(T,\Lambda)=-g_1v\,\mathcal J_*(T,\Lambda;1)$. Then
\begin{equation}\label{ram4:cat}
 F(T,\Lambda)\equiv d_{p,\chi}+\frac{\chi\mu^3}{16}T\pmod{(p,T^2)}.
\end{equation}
\end{prop}
\begin{proof}
\emph{The two slopes.}
In $\Zp[\Lambda,\Lambda^{-1}][[T]]$ define the involution $*$ by $\Lambda^*=\Lambda^{-1}$, $T^*=\Lambda^2T$. Evaluation at $(p\alpha^2,\lambda)$ then intertwines $*$ and $\sigma$. For an unknown series $q$, set
\[
 Y=Tq^2,\quad z_T=1-pY,\quad
 a_q+p c_q x=\cR\big(U_{z_T}(1+pqx)\big).
\]
These operations are integral. In the expansion of $U_{1-pY}$ the coefficient of $Y^m$ is $(-p)^m\binom{x}{m}$. For $m=1$ the resulting polynomial times $1+pqx$ has degree at most two and unit division pivot. For $m\ge2$, $m-v_p(m!)\ge2$ and Proposition~\ref{hasse} permits loss of at most one digit in the constant coordinate and none in the linear coordinate. Hence $a_q\equiv1$, $c_q\equiv q-Y$ modulo $p$. More precisely $a_q-1$ and $c_q-q$ have zero constant term in $T$, and their coefficients of $T^m$ depend only on coefficients of $q$ of indices below $m$.

The first row of the twisted equation, divided by the constant weight, is
\begin{equation}\label{ram4:formal}
 A a_q+B c_q=\chi\Lambda a_q^* .
\end{equation}
This determines $q$ recursively. At each degree the only new unknown is $B[T^m]q$ on the left, with $B$ a unit. In particular $q(0)=(\chi\Lambda-A)/B$. After evaluation the equation for $q$ is a strict contraction when written as
\[
 q=B^{-1}\big(\chi\lambda\,\sigma a_q-Aa_q-B(c_q-q)\big).
\]
Indeed the changes of $a_q$ and $c_q-q$ are bounded in norm by $|p\alpha^2|_p$ times the change of $q$, as their expansions have a factor $T$ and integral coefficients. The automorphism $\sigma$ is an isometry. The given slope $b/(p\alpha)$ solves the same equation, so it is the evaluation of the constructed $q$. This argument uses the first row to interpolate the slope. Both rows hold at the actual weights.

\emph{Transfer and division.}
With $z_T^*=1-pY^*$ form
\[
 Z_*=\mathcal D\big(U_{z_T}(1+pqx)\big)
      -\chi p\Lambda U_{z_T^*}(1+pq^*x),\qquad
 \mathcal J_*=p^{-3}\cQ Z_* .
\]
Before substitution, treat $Y,q,Y^*,q^*$ as four independent integral variables. The two terms have the same degree estimates as the long and short terms of Proposition~\ref{allprec:thm} separately. In particular the shifted long germ is in $p\Zp\langle Y,q\rangle[[X]]$ by \eqref{allprec:germ}. The short term has coefficient valuation at least $1+j-v_p(j!)$ in degree $j$. Thus the coefficients in degrees two and three lie in $p^3$ and $p^4$ respectively, and \eqref{tails} applies in higher degrees. It follows that $\mathcal J_*$ is integral and reduces to $-\tfrac23[x^2]Z_*/p^3$ modulo $p$. The formal substitution is well defined because only finitely many powers of $Y,Y^*$ contribute at any fixed $T$-degree, and the two terms before substitution are affine in $q,q^*$ respectively. This gives exactly the claimed coefficient ring. On evaluation $Z_*$ becomes $Z_\sigma/\alpha$ with zero remainder. Summing the identity $Z_\sigma=p^3\alpha K_1\mathcal J_*$ at $0,\ldots,n-1$ against $g_jv^j$ gives \eqref{ram4:prefix}.

\emph{First variation.}
Work modulo $p$. Equation \eqref{ram4:formal} gives $q=\Lambda\mu+Tq^2$.
Writing $B_0(s)=\mu+s B_0(s)^2$ gives
$q=\Lambda B_0(\Lambda T)$ and $q^*=\Lambda^{-1}B_0(\Lambda T)$
since $\Lambda T$ is invariant under $*$.
In \eqref{allprec:germ} the quantity $q-Y$ is $\Lambda\mu$. Thus the long term,
after multiplication by $2g_1v/3=1/16$, contributes the constant
\[
 \tfrac1{16}[X^2](1+\ell X+\tfrac12\ell^2X^2)
 \big(\overline{G(X)/p}+\Lambda\mu\,\overline{H(X)}\big)=d_{p,\chi}.
\]
The term containing $\Lambda$ vanishes by Corollary~\ref{centralmoments}.
For the short term the degree-two coefficient after division by $p^3$ is
\[
 -\chi\Lambda\left(\frac{(\log z_T^*)^2}{2p^2}
            +q^*\frac{\log z_T^*}{p}\right)
 \equiv \frac{\chi}{2\Lambda}\big(B_0(\Lambda T)^2-\mu^2\big)\pmod p .
\]
Since $B_0(\Lambda T)=\mu+\Lambda\mu^2 T+O(T^2)$, multiplying by $1/16$
gives the linear coefficient in \eqref{ram4:cat}.
\end{proof}

\subsubsection{Extra divisibility at arbitrary prefixes}\label{k5}
The coefficient of degree three in the antidifference $V$ decides whether the first digit vanishes. Higher coefficients control how much additional precision is possible. We work at $p\ge11$, $p\equiv5,7\bmod8$, with $m=\lfloor p/4\rfloor$, $h=(p-1)/2$ and $D,V$ as in Section~\ref{k4}. Write
\[
 \xi_i=-[X^{i+3}]V,\qquad 0\le i\le h-2 .
\]
These numbers are independent of the choice of $V$, since two choices differ by a multiple of $X^p-X$ of degree at most $p$. In particular $\xi_0=\kappa_p$.

\begin{lem}[A multiplicity bound for the exceptional column]\label{k5:bound}
With $\mathcal P$ as in Proposition~\ref{col5:exception}, put $\nu_p=\operatorname{ord}_{X=0}\mathcal P$. Then
\[
 0\le\nu_p\le m,\qquad \nu_p=\min\{0\le i\le h-2:\xi_i\ne0\}.
\]
\end{lem}
\begin{proof}
Write $a=\nu_p$ and $\mathcal P(X)=X^a R(X)$, where $\deg R=h-1-a$ and $R(0)\ne0$. The equation $K_1\mathcal P=C_0$ reads
\[
 B_4(X)R(1+X)=(1+X)^{-a}\big(X^{a+3}R(X)-C_0\big).
\]
For $a>0$ the coefficient of degree $a+2$ on the right is
$-C_0(-1)^{a+2}\binom{2a+1}{a+2}$. It is nonzero since $2a+1\le2h-1<p$. Therefore $h+2-a=\deg(B_4(X)R(1+X))\ge a+2$, which gives $a\le\lfloor h/2\rfloor=m$. This also holds for $a=0$. Proposition~\ref{col5:exception} gives $\xi_i=[X^i](D\mathcal P)/C_0$ in the stated range. Since $D(0)=1$ and $m\le h-2$, the first nonzero coefficient has exactly index $a$.
\end{proof}

For a unit $\lambda\in\OO^\times$ in a finite extension of $\Qp$, let
\[
 J_\lambda(Y,x)=\mathcal J_*(pY,\lambda;x)\in\OO\langle Y,x\rangle.
\]
The variable $Y$ now stands for the squared constant weight. The substitution converges in the restricted algebra by the factor $p^j$ in its $Y^j$ coefficient. All congruences in this algebra refer to powers of $p$, including over a ramified field.

\begin{prop}[The coefficients at the upper endpoint]\label{k5:jets}
For $0\le i\le h-2$ and $j\ge h-1$, respectively,
\begin{equation}\label{k5:coeff}
 [x^i]J_\lambda\equiv p^i\xi_i\pmod{p^{i+1}},\qquad
 [x^j]J_\lambda\in p^{h-1}\OO\langle Y\rangle .
\end{equation}
The residues in the first congruence are independent of the squared weight, the sign and the conjugation parameter. In particular the first variation in the endpoint is
\begin{equation}\label{k5:four}
 \xi_1=-\frac25[X^3]\left(1+\ell X+\frac{\ell^2}{2}X^2\right)\overline{G(X)/p}.
\end{equation}
\end{prop}
\begin{proof}
\emph{The factor from the zero digit.}
Let $U(x)=v^{(p-1)x}\Phi_0(x)=\sum u_j x^j$ with $v=1/256$, where the power is defined by the exponential. We claim that
\[
 v_p(u_j)\ge\max(j/2,\min(j,p-2)),\qquad
 u_j/p^j\equiv [X^j]D(X)\pmod p\quad(0\le j\le h+1).
\]
Here $\cH(1)=0$ by Lemma~\ref{sunvalue}. Dividing $T_v x$ by $H(px)$ as in the proof of Proposition~\ref{allprec:thm} gives the stated bound for $\Phi_0$ with $s=p-2$. The exponential satisfies the same bounds by $j-v_p(j!)\ge j(1-1/(p-1))$ for $j\ge p$, and by integrality of $1/j!$ below $p$. Both bounds persist under products.

For $s=1/4,1/2,3/4$ let $s=a_s+1-pc_s$ with $0\le a_s<p-1$. The numbers $1-c_s$ permute $1/4,1/2,3/4$, by reducing the numerators modulo four. Removing the factors indexed by $p$ in $L_p(px)$ therefore removes precisely $L_1(x)$. At all nonnegative integers $x$ the ratio of factorials gives
\[
 U(x+1)=U(x)\mathcal B(px),\qquad
 \mathcal B(X)=
 \prod_s\prod_{j=1}^{p-1}
 \left(1+p\frac{\mathbf1_{j\le a_s}-c_s}{X+j}\right).
\]
The identity holds as restricted series by analyticity. In $\Fp[[X]]$,
\[
 \overline{(\mathcal B-1)/p}
   =\frac{D'}D-\frac32\sum_{j=1}^{p-1}\frac1{X+j}
   \equiv\frac{D'}D\pmod {X^{p-2}} ,
\]
since the last sum is the logarithmic derivative of $X^{p-1}-1$. Write $U^\flat(X)=\sum_{j=0}^{h+1}\overline{u_j/p^j}X^j$. For $0\le i\le h$, compare $[x^i]$ in $U(x+1)-U(x)=U(x)(\mathcal B(px)-1)$ after division by $p^{i+1}$. Terms of index $j\ge i+2$ on the left vanish modulo $p$ by the bound above and $h+2\le p-2$. This gives
$(U^\flat)'\equiv U^\flat D'/D\bmod X^{h+1}$.
The initial value is one, and the pivots $1,\ldots,h+1$ are units. This proves the claim.

\emph{The long and short terms.}
Specialize the construction of \eqref{ram4:prefix} at $T=pY,\Lambda=\lambda$ and write $q,q^*$ for the resulting slopes. Thus $z_T=1-p^2Yq^2$, $z_T^*=1-p^2\lambda^2Y(q^*)^2$ and $q\equiv\lambda\mu\bmod p$. The long term of $Z_*$ is
\[
 U(x)\exp(px\log z_T)\,A(px),\qquad
 A(X)=\sum_{r=0}^{p-1}z_T^r(1+pq(X+r))L_r(X).
\]
Here $A\in p\OO\langle Y\rangle[[X]]$ and $\overline{A/p}=\overline{G/p}+\bar\lambda\mu\bar H$ by expansion modulo $p^2$. The exponential has degree-$j$ coefficient of valuation at least $3j-v_p(j!)$. The short term is $\chi p\lambda \exp(x\log z_T^*)(1+pq^*x)$, with degree-$j$ coefficient of valuation at least $2j-v_p(j!)$ for $j\ge1$. Put $Z_j=[x^j]Z_*$. For $2\le j\le h+1$ these bounds and $D\bar H=\overline{H(0)}$ give
\[
 \overline{Z_j/p^{j+1}}=[X^j]D\big(\overline{G/p}+\bar\lambda\mu\bar H\big)
 =[X^j]F=(j-\tfrac12)[X^{j+1}]V ,
 \qquad F=D\,\overline{G/p}.
\]
The last equality follows from the polynomial identity in the proof of the cubic coefficient formula in Section~\ref{k4}. The invariant part is linear in $X^p-X$ and $(X^p-X)'/(X^p-X)=X^{-1}+O(X^{p-2})$. Taking $j=3$ gives \eqref{k5:four} because $G(0)\in p^2\Zp$. At $j=h+1$ the factor $j-1/2$ vanishes, which supplies the extra digit at the first nonunit pivot.

\emph{Control after division.}
For $j\ge h+2$ the same product estimates give $v_p(Z_j)\ge1+\max(j/2,\min(j,p-2))$. Thus $v_p(Z_j)-M_j\ge h+2$, with $M_j$ as in \eqref{intro:quartic}. Indeed $M_j=1$ up to $j<(p^2+1)/2$, and beyond that point $M_j\le j/6$ by the estimate in \eqref{tails}, so $1+j/3\ge h+2$. At $j=h+1$ we just proved $v_p(Z_j)\ge h+3$, which compensates for $M_j=1$. All terms from degree $h+1$ onward consequently contribute in $p^{h-1}$ to $p^{-3}\cQ Z_*$. In degrees $2\le j\le h$ the quotient of $x^j$ is integral of degree $j-2$ with leading coefficient $-1/(j-1/2)$. At $x^i$ the first contribution comes from $j=i+2$, and every larger degree contributes a multiple of $p^{i+1}$. This proves \eqref{k5:coeff}.
\end{proof}

Retain the index $\nu_p\le\lfloor p/4\rfloor$ from Lemma~\ref{k5:bound}. For an admissible nonzero pair set $\lambda=\sigma\alpha/\alpha$ and put
\[
 E(n)=\frac{W(pn)-\chi p\,\sigma W(n)}{p^3n^3g_nv^n\alpha}
      =-J_\lambda(\alpha^2,n)\quad(n\ge1).
\]
Here $v_p(0)=+\infty$ as before.

\begin{prop}[Valuations at every prefix]\label{k5:zeros}
If $\nu_p=0$, every $E(n)$ is a unit. If $\nu_p>0$, there is a unique series $\beta_\lambda(x)\in\OO\langle x\rangle$ such that $J_\lambda(\beta_\lambda(x),x)=0$. At every positive integer $n$,
\begin{equation}\label{k5:distance}
 v_p(E(n))=1+v_p\big(\alpha^2-\beta_\lambda(n)\big).
\end{equation}
For a fixed pair at most $\nu_p$ residue classes modulo $p$ of integers can have $v_p(E(n))>\nu_p$, and at most $\nu_p$ positive integers can have $E(n)=0$.

Write $D_r^\sigma=(S_r-\chi p\,\sigma S_{r-1})/(p^{3r}\alpha)$. If $\nu_p>0$ and $\alpha^2\ne\beta_\lambda(0)$ then $v_p(D_r^\sigma)$ is eventually $1+v_p(\alpha^2-\beta_\lambda(0))$. If $\alpha^2=\beta_\lambda(0)$, there exist $1\le e\le\nu_p$ and a finite $t\ge e$ such that
\[
 v_p(D_r^\sigma)=t+e(r-1)
 \qquad\text{for all sufficiently large }r.
\]
If $\nu_p=1$, then $\beta_\lambda$ is an isometric bijection of $\OO$. In the case $\alpha^2=\beta_\lambda(0)$ one then has $v_p(D_r^\sigma)=r$ at every height.
\end{prop}
\begin{proof}
The case $\nu_p=0$ follows immediately from \eqref{k5:coeff}. Otherwise the series $J_\lambda$ is divisible by $p$. By \eqref{ram4:cat}, the coefficient of $Y$ in $J_\lambda/p$ reduces to the unit $c=-2\chi\mu^3/3$, since $-g_1v=-3/32$. Terms of higher $Y$-degree are divisible by $p$ after the division. By \eqref{k5:coeff} we therefore have
\[
 J_\lambda(Y,x)/p\equiv J_\lambda(0,0)/p+cY+\xi_1x\pmod p .
\]
Lifting $c$ to any unit, the equation for $Y$ becomes a strict contraction on $\OO\langle x\rangle$ after moving the terms other than $cY$ to the right and dividing by $c$. Indeed each difference from the nonlinear correction is bounded by $|p|_p$ times the difference of the inputs. Thus the unique fixed point $\beta_\lambda(x)$ exists and
$\beta_\lambda(x)\equiv-(J_\lambda(0,0)/p+\xi_1x)/c\bmod p$.
Subtracting the value at this point and factoring $Y-\beta_\lambda(x)$ leaves a restricted series congruent to $c$ modulo $p$. It is a unit, proving \eqref{k5:distance}. For $\nu_p=1$ the reduction of $\beta_\lambda$ has unit slope, so the same contraction argument in $x$ gives the asserted isometric bijection.

Now fix $Y=\alpha^2$ and write $J_\lambda(Y,x)=\sum b_i x^i$. We have $v_p(b_{\nu_p})=\nu_p$, and every higher coefficient has strictly larger valuation. Divide by a coefficient of least valuation. Reduction modulo the maximal ideal gives a nonzero polynomial of degree at most $\nu_p$. All integers with $v_p(E(n))>\nu_p$ reduce to its roots. For the bound on actual zeros, if $a\in\OO$ is a root, division by $x-a$ stays integral and restricted after that normalization. Indeed the quotient coefficients are $\sum_{j>i}b_j a^{j-1-i}$ before normalizing. Reduction of the quotient has degree one less since $x-a$ is monic. Repeating gives the bound, even with multiplicities.

Finally $g_{p^{r-1}}v^{p^{r-1}}$ is a unit, so the height valuation is the valuation at $x=p^{r-1}$. The case $\alpha^2\ne\beta_\lambda(0)$ follows by continuity and the ultrametric inequality. Otherwise $b_0=0$ and the least index $e$ with $b_e\ne0$ lies between one and $\nu_p$. Put $t=v_p(b_e)\ge e$. When $r-1>t$, every later term at $p^{r-1}$ has valuation strictly larger than $t+e(r-1)$, proving the formula. For $\nu_p=1$, \eqref{k5:distance} and the isometry give $1+v_p(p^{r-1})=r$ directly.
\end{proof}
These assertions describe the consequences of a possible zero of $\kappa_p$ without assuming that such a prime exists. A squared parameter solving the analytic equation need not be the square of an admissible weight with the prescribed conjugation ratio.

\subsection{The first digit below one hundred million}\label{checks5}
We evaluated \eqref{k4:eighth} at all primes $11\le p<10^8$ with $p\equiv5,7\bmod8$. For $c_j=\binom{2j}{j}^2/16^j$, successive terms satisfy $c_0=1$ and $c_j/c_{j-1}=(2j-1)^2/(2j)^2$. All denominators through $j=\lfloor p/8\rfloor$ are units. The integer CUDA kernels evaluate the weighted sum by composing consecutive intervals. For $t=2j$ the one-step triple is
\[
 (D,N,V)=\bigl(t^3(t+1),(t-1)^2t(t+1),(t-1)^2(2t+1)\bigr).
\]
Here $N/D$ tracks the product of ratios and $V/D$ the weighted sum. Consecutive triples compose as $(D_1D_2,N_1N_2,V_1D_2+N_1V_2)$ with arithmetic modulo $p$.

\begin{table}[htbp]
\caption{Cumulative counts for the search $11\le p<B$, $p\equiv5,7\bmod8$.}\label{scantab}
\centering\small
\begin{tabular}{@{}rrrl@{}}
\toprule
$B$ & Primes & Zeros & Comparison or recorded computation\\
\midrule
$2^{18}$ & $11\,511$ & 0 & Backward integer recurrence for the shifted germs\\
$2^{20}$ & $41\,047$ & 0 & Shifted product versus binomial formula\\
$2^{22}$ & $148\,045$ & 0 & CPU and GPU binomial residues\\
$2^{26}$ & $1\,979\,326$ & 0 & GPU binomial recurrence\\
$10^8$ & $2\,880\,938$ & 0 & Extended GPU run and sixteen CPU samples\\
\bottomrule
\end{tabular}
\end{table}

The shifted-product computation uses $G,H$ modulo $(p^2,X^3)$ and evaluates the expressions for the two signs separately. Its residues agree with the binomial formula for every eligible prime below $2^{20}$. The independent CPU and GPU evaluations of the binomial formula give identical ordered tables through $2^{22}$. Above $2^{22}$ the archive contains counts and SHA-256 digests. The last $901\,612$ primes, from $2^{26}$ to $10^8$, were computed over eight disjoint intervals. An independent sieve checks the interval counts. A reverse CPU recurrence agrees with the GPU at the first and last prime of each interval. Checking every residue above $2^{22}$ requires rerunning the kernels. The search found no zero among the $2\,880\,938$ eligible primes.

\paragraph{Universal nonvanishing.}
For $p\ge11$ with $p\equiv5,7\bmod8$, is $\kappa_p$ always nonzero? By Proposition~\ref{col5:exception}, this asks whether $\mathcal P(0)$ can vanish in the exceptional Smith column. Equivalently, for $m=\lfloor p/4\rfloor$, can
\[
 \sum_{j=1}^m\frac{(4j)!}{(j!)^4\,256^j\,j}=8q_p(2)
 \qquad\text{in }\Fp?
\]
The finite search answers this question for the primes in Table~\ref{scantab}. Universal nonvanishing remains open. At a zero, both signs would vanish together. Lemma~\ref{k5:bound} would give $1\le\nu_p=\operatorname{ord}_{X=0}\mathcal P\le m$. For each fixed nonzero admissible pair, Proposition~\ref{k5:zeros} then bounds by $\nu_p$ the number of residue classes in which the normalized endpoint can gain more than $\nu_p$ additional digits.

\section{When do the heights determine all prefixes?}\label{q:heights}
The forward implication follows by setting $n=p^{r-1}$ in the boundary identity. In the reverse direction, the weight has two remainder coordinates to recover. At the centre the moment vectors at consecutive heights have a determinant of known valuation, so the tower detects both coordinates. To obtain a statement on the entire punctured open branch disc we must also exclude weights outside the radius where the exponential change of variables is available.

\subsection{A finite obstruction on the full residue disc}\label{ram5:sec}

We now test the prefix formula directly. This makes sense at points where $z^x$ need not be an element of the Tate algebra. Keep $p\ge11$ and the specified automorphism $\sigma$ of a finite extension $L/\Qp$. Write $\mathfrak m$ for its maximal ideal in $\OO$. In the next calculation $\alpha$ may be nonintegral and $\cH(1)$ may take either a zero or a nonzero value. Set
\[
 0\ne b\in\mathfrak m,\qquad \tau=v_p(b),\qquad
 z=1-b^2,\quad v=1/256,\quad w=vz,\quad f=\alpha+bx .
\]
Let $W(n)=W_f(n;w)$ with $W(0)=0$, fix $\chi=\pm1$, and put
\[
 \Delta(n)=W(pn)-\chi p\,\sigma W(n),\qquad
 d_f=\min\{v_p(\alpha),\tau\}.
\]
The primitive precision $3+d_f$ allows for the common valuation of both coefficients. In particular it is meaningful for projectors with denominators.

\begin{prop}[An obstruction from three prefixes]\label{ram5:blocks}
For $\cH(1)\ne0$ one has
\[
 \min_{1\le n\le2}v_p(\Delta(n))\le d_f+1 .
\]
For $\cH(1)=0$ and $0<\tau<1/2$ one has
\begin{equation}\label{ram5:ineq}
 \min_{1\le n\le3}v_p(\Delta(n))\le d_f+1+4\tau<d_f+3 .
\end{equation}
For $\cH(1)=0$, integral $\alpha$ and $0<\tau<1$, the sharper equality $v_p(\Delta(1))=\tau$ holds.
\end{prop}

\begin{proof}
Choose $c\in L$ of valuation $d_f$, set $a=\alpha/c$, $d=b/c$ and $\lambda_c=\sigma(c)/c$. The pair $a,d$ is integral with at least one unit. For $j=0,1,2$, define
\[
 \rho=\frac{\sigma z}{v^{p-1}z^p},\qquad
 F(X)=\sum_{i=0}^{p-1}z^i(a+d(X+i))
 \frac{\prod_{s\in\{1/4,1/2,3/4\}}(X+s)_i}{(X+1)_i^3}
 \ \in\OO[[X]] .
\]
The $j$th block of $p$ consecutive terms gives the exact identity
\begin{equation}\label{ram5:blockidentity}
 \frac{\Delta(j+1)-\Delta(j)}{c g_j w^{pj}}
  =\Phi_0(j)F(pj)-\chi p\lambda_c\,\rho^j(\sigma a+j\sigma d).
\end{equation}
Indeed the initial ratio of factorials is $g_{pj}/g_j=\Phi_0(j)$, and the consecutive ratios in that block give the shifted factorials in $F$. All $g_j$ for $0\le j\le2$ are units. The factor $\Phi_0(j)$ is $1$ modulo $p^3$ by Section~\ref{inputs}.

Suppose first that both discrepancies at $1,2$ have valuation greater than $d_f+1$. The block $j=0$ implies $F(0)\in p\OO$. Reduction modulo $\mathfrak m$ gives the translation sum of Proposition~\ref{scale} with affine weight $\bar a+\bar d x$. Its numerator is constant and its denominator is a unit at zero. Thus $F(X)$ has all coefficients in $\mathfrak m$. Subtract the block at $0$ from the block at $1$, divide by $p$ and reduce modulo $\mathfrak m$. The long term gives zero since $(F(p)-F(0))/p\in\mathfrak m$. The short term gives $-\chi\overline{\lambda_c}\,\overline{\sigma d}$ since $\rho\equiv1\bmod\mathfrak m$. Therefore $d\in\mathfrak m$, $a$ is a unit and $F(0)\equiv a\cH(1)\bmod\mathfrak m$. This proves the first assertion.

Now assume $\cH(1)=0$, $0<\tau<1/2$ and that all three valuations exceed $d_f+1+4\tau$. The preceding step permits $c=\alpha$, so $a=1$ and $d=b/\alpha$. Set $\xi=b^2$ and $h=2\tau<1$. Expanding the block at zero in $\xi$ gives
\[
 F(0)=G(0)-\xi H(0)+O(\xi^2)+d(H(0)+O(\xi)).
\]
Here $O(\xi^j)$ denotes an element of $\xi^j\OO$. As $F(0)\in p\OO$, $G(0)\in p^2\Zp$ and $H(0)$ is a unit, one obtains
\begin{equation}\label{ram5:quadratic}
 v_p(d-\xi)>h,\qquad v_p(\rho-1+\sigma\xi)>h .
\end{equation}
The second inequality uses $v^{p-1}\equiv1\bmod p$ and $v_p(z^p-1)\ge\min(1+h,ph)>h$.

The germ $F$ at $\xi=d=0$ belongs to $p\Zp[[X]]$ by the translation calculation in Lemma~\ref{branch}. Every coefficient of its change has valuation at least $h$, since $\xi$ and $d$ have that valuation. Take the second forward difference in $j$ of the three right sides of \eqref{ram5:blockidentity}. On the long side its valuation is at least $\min(3,2+h)$, since the difference kills constants and linear terms and the argument of $F$ is $pj$. On the short side, up to $-\chi p\lambda_c$, the difference equals
\[
 \rho^2(1+2\sigma d)-2\rho(1+\sigma d)+1
 =(\rho-1)\big(\rho-1+2\rho\sigma d\big).
\]
The factors have respective leading terms $-\sigma\xi$ and $\sigma\xi$ by \eqref{ram5:quadratic}. The valuation on the short side is exactly $1+2h$, strictly below both $3$ and $2+h$. Each left side of \eqref{ram5:blockidentity} has valuation greater than $1+2h$ by hypothesis, which is impossible.

Finally for integral $\alpha$ the first discrepancy is
\[
 \alpha G(0)+bH(0)-\chi p\,\sigma\alpha+O(b^2).
\]
For $0<\tau<1$ the second term alone has valuation $\tau$.
\end{proof}

\begin{cor}[The entire open disc for integral weights]\label{ram5:full}
For $\alpha\in\OO$ and $0\ne b\in\mathfrak m$, the following are equivalent.
\begin{enumerate}
\item There is a $J\in\OO\langle x\rangle$ whose reduction modulo $p$ is constant, with
\[
 \Delta(n)=-p^3\alpha\, n^3 g_n v^n J(n)
 \qquad(n\ge1).
\]
\item One has $p\equiv5,7\bmod8$, $b\in p\OO$, and the pair is admissible in Section~\ref{ram4}.
\end{enumerate}
In particular, the list obtained from \eqref{ram4:scalar}--\eqref{ram4:recover} already accounts for the full open disc in the normalized prefix problem.
\end{cor}
\begin{proof}
The identity implies $v_p(\Delta(n))\ge d_f+3$ at every positive integer. Proposition~\ref{ram5:blocks} excludes the ordinary case and forces $\tau\ge1$ in the other case. Now both multipliers in $Z_\sigma$ exist. Subtract the identities for $n+1$ and $n$, starting at $n=0$ with $\Delta(0)=0$. The block computation of Section~\ref{end} and the factorial ratio give
\[
 g_n v^n Z_\sigma(n)=g_n v^n p^3\alpha(K_1J)(n).
\]
After cancellation these analytic functions agree on all nonnegative integers. The sequence $p^i$ tends to zero, so the functions agree in the Tate algebra. The continuous remainder kills $K_1J$, proving admissibility. Conversely the prefix formula follows from \eqref{ram4:prefix}. Its series specializes to an integral restricted series with constant reduction by the factor $p\alpha^2$ in its first argument.
\end{proof}

\subsection{CM conductors divisible by the residue characteristic}\label{ram5:cmsec}

\begin{cor}[The conductor obstruction]\label{ram5:conductor}
Suppose $E_u$ has CM by an order of conductor $f_{\rm CM}$ in the imaginary quadratic field $K_{\rm CM}$, and $b=2u-1\ne0$ has positive valuation. If $m=v_p(f_{\rm CM})\ge1$, then
\begin{equation}\label{ram5:radii}
 v_p(b)=
 \begin{cases}
 1/((p-1)p^{m-1})&\text{if $p$ splits in $K_{\rm CM}$},\\
 1/((p+1)p^{m-1})&\text{if $p$ is inert in $K_{\rm CM}$},\\
 1/(2p^m)&\text{if $p$ ramifies in $K_{\rm CM}$}.
 \end{cases}
\end{equation}
For any $\alpha\in L$, either sign and any specified $\sigma$, at least one prefix $n=1,2,3$ satisfies
\[
 v_p(\Delta(n))<\min(3,3+d_f).
\]
In particular neither the original prefix congruences modulo $p^3$ nor their primitive versions hold simultaneously. This includes the CM projector weight even if it has a denominator.
\end{cor}

\begin{proof}
At the centre $j=8000$, with $8000(8000-1728)$ a unit for $p\ge11$. In $t=64(1+b)/(1-b)$ the rational function $j=(t+256)^3/t^2$ has derivative $(t+256)^2(t-512)/t^3$ at $t=64$, a unit. Thus
\[
 v_p(j(E_u)-8000)=v_p(b).
\]
The centre has CM by $\Z[\sqrt{-2}]$ by the isogeny in Section~\ref{sec:exist4}, since this order is maximal. By the CM reduction criterion \cite[p.~3]{HMRL}, the common reduction is ordinary exactly when $p$ splits in $K_{\rm CM}$, equivalently when $p\equiv1,3\bmod8$.

In the ordinary case the central lift is canonical. In fact its full maximal order acts, and the reduction has the same endomorphism algebra, so the endomorphism rings agree. By \cite[Proposition~3.1]{HMRL}, the prime-to-$p$ part of $f_{\rm CM}$ is the conductor of the common ordinary reduction, hence is one. Both curves lift the same geometric elliptic curve, so $E_u$ is a quasi-canonical lift of conductor $p^m$. By \cite[Proposition~4.2.1]{GK}, the Serre--Tate coordinate is zero there, and at $E_u$ it is $\zeta-1$ for a primitive $p^m$th root of unity $\zeta$. The coordinate $j-8000$ is also an integral parameter at this lift. To see this, use a short Weierstrass equation with both coefficients units since $j$ and $j-1728$ are units. After fixing the first coefficient by a fourth-root change of scale reducing to the identity, differentiation of $1728\cdot 4A^3/(4A^3+27B^2)$ in the second coefficient $B$ gives a unit. Hence the change from the Serre--Tate coordinate has integral coefficients, zero constant term and unit linear term. This preserves positive valuations, giving the first line of \eqref{ram5:radii} by the cyclotomic valuation.

In the supersingular case let $j_e$ be the unique zero of the Eisenstein series $E_{p-1}$ in the residue disc of $8000$. It is unramified by \cite[Proposition~4.3 and its proof]{HMRL}, so $v_p(j_e-8000)\ge1$. The same proposition identifies the Katz valuation with $v_p(j(E_u)-j_e)$ in this disc, as its automorphism factor is one. By \cite[Lemma~4.9]{HMRL} the minimum of that valuation and $p/(p+1)$ is $p^{1-m}/(p+1)$ in the inert case and $p^{-m}/2$ in the ramified case. Both are strictly below the truncation for $m\ge1$. Replacing $j_e$ by $8000$ preserves these valuations, proving \eqref{ram5:radii}.

Finally $\tau\le1/(p-1)$ and $d_f\le\tau$. Proposition~\ref{ram5:blocks} gives a prefix of valuation at most $1+4\tau+d_f$, which is at most $1+5/(p-1)<3$ and strictly less than $3+d_f$.
\end{proof}

The inert and ramified formulas concern the conductor of the full endomorphism ring. Divisibility of the norm of one chosen endomorphism by $p$ does not by itself imply positive conductor exponent. When $p$ ramifies in $K_{\rm CM}$ and $m=0$, the same Katz calculation gives $\tau=1/2$. In that case the last assertion of Proposition~\ref{ram5:blocks} excludes all integral constant weights from the original prefix law.

\subsection{How much information is contained in the heights alone?}\label{ht5:sec}
We continue with $v=1/256$ and $p\ge11$. The intermediate prefixes in Proposition~\ref{ram5:blocks} need not be among the powers of $p$. We first prove that evaluations at consecutive powers separate the two classes at the centre. We then treat the part of the disc where the exponential change of weight is unavailable.

\begin{lem}[Two consecutive heights]\label{ht5:det}
Define the integral column
\[
 h_r=\big(W_1(p^r;v), W_x(p^r;v)\big)^{\mathsf t},\qquad r\ge0 .
\]
At every such prime, including the ordinary primes, one has
\begin{equation}\label{ht5:detformula}
 \det(h_r,h_{r+1})\equiv(\epsilon p^2)^r H(0)\pmod {p^{2r+1}},
 \qquad v_p(\det(h_r,h_{r+1}))=2r.
\end{equation}
For an overconvergent series $F$ over a finite extension of $\Qp$ one has
\[
 \cR F=0\quad\Longleftrightarrow\quad
 v_p(W_F(p^r;v))\ge 3r-C_F
 \quad\text{for all sufficiently large }r
\]
for some fixed real $C_F$.
\end{lem}
\begin{proof}
First $H(0)$ is a unit. At a Hasse zero this follows from Proposition~\ref{hasse}. Otherwise the column $v_+$ of \eqref{centralcolumns} is an eigenvector of $M$ by the diagonal case in Section~\ref{sec:exist4}. Since $M$ has first column $(G(0),H(0))^{\mathsf t}$ and second column zero modulo $p$, the eigenvector equation gives $H(0)\equiv-3G(0)/16\ne0\bmod p$.

We need an extra digit in both quotient columns. Use the normalized polynomial $D$ of Section~\ref{k4} for $m=\lfloor p/4\rfloor$ and $h=(p-1)/2$, without a parity restriction on $m$. The two translation sums for $1,x$ are invariant, of degrees at most $h,h+1$ after summation, and hence constant. Thus $D\bar G=\overline{G(0)}$, $D\bar H=\overline{H(0)}$. The reflection argument and the harmonic sums in the proof of Proposition~\ref{k4:primitive} use only $m=\lfloor h/2\rfloor$ and give
\[
 D(X)=1+\ell X+\tfrac12\ell^2 X^2+O(X^3)
\]
also when $m$ is even. Here $\ell=\overline{(v^{p-1}-1)/p}$ for either parity. For $0\le j\le2$ the exponential series gives
\[
 p^{-j}[x^j]U_{v^{p-1}}\equiv\ell^j/j!\pmod p,
 \qquad \Phi_0\equiv1\pmod{p^3}.
\]
For $P=1,x$ the long term $\mathcal D P$ is $U_{v^{p-1}}\Phi_0(x)$ times $G(px),H(px)$ respectively. Its degree-two coefficient divided by $p^2$ reduces to the quadratic coefficient of $D\bar G,D\bar H$ respectively, hence to zero. Its cubic coefficient lies in $p^3\Zp$ by \eqref{digitbd}. The unit pivots in degrees two and three and the tail estimate \eqref{tails} give $\cQ(\mathcal D P)\in p^3\Zp\langle x\rangle$.

Partitioning into digit blocks gives $W_P(p^{r+1};v)=W_{\mathcal D P}(p^r;v)$. Telescoping the two quotient columns now gives
\[
 h_{r+1}=M h_r+e_r,\qquad e_r\in p^{3r+3}\Zp^2.
\]
In the determinant of consecutive columns the two errors therefore contribute a multiple of $p^{3r+3}$, giving
\[
 \det(h_{r+1},h_{r+2})\equiv\epsilon p^2\det(h_r,h_{r+1})
 \pmod {p^{3r+3}}.
\]
Since $h_0=(1,0)^{\mathsf t}$ and $h_1=(G(0),H(0))^{\mathsf t}$, induction gives \eqref{ht5:detformula}.

Finally write $F=a+dx+K_1Q$ by Proposition~\ref{dag}, whose basis calculation works after scalar extension. The boundary term is $-p^{3r}g_{p^r}v^{p^r}Q(p^r)$, of valuation at least $3r-C$ for a fixed $C$ because $Q$ is bounded. This gives one direction. Conversely the assumed bound implies that both entries of $(a,d)(h_r,h_{r+1})$ have valuation at least $3r-C'$ for a fixed $C'$. The adjugate matrix is integral and the determinant costs exactly $2r$ digits. Therefore $a,d$ have valuation at least $r-C'$ for arbitrarily large $r$, forcing both to vanish.
\end{proof}

\begin{prop}[The first two heights below the inert conductor radius]\label{ht5:edge}
Use the parameters of Section~\ref{ram5:sec} and allow $\alpha\in L$. Assume
$0<\tau<1/(p+1)$ and $v_p(\Delta(1))>d_f+1$. In the ordinary case the upper bound on $\tau$ may be omitted. Then
\[
 v_p\big(W(p^2)\big)=v_p\big(\Delta(p)\big)=
 \begin{cases}
 d_f+1&\text{if }\cH(1)\ne0,\\
 d_f+1+(p+1)\tau&\text{if }\cH(1)=0 .
 \end{cases}
\]
\end{prop}
\begin{proof}
Take $c,a,d,F$ as in the proof of Proposition~\ref{ram5:blocks}, so $F(0)=W(p)/c\in p\OO$. The digit expansion at $j=0,\ldots,p-1$ gives
\begin{equation}\label{ht5:two}
 \frac{W(p^2)}c\equiv
 F(0)\sum_{j<p}g_jw^{pj}
 +p F'(0)\sum_{j<p}j g_jw^{pj}\pmod{p^2\OO}.
\end{equation}
Indeed $\Phi_0(j)\equiv1\bmod p^3$ and $F(pj)\equiv F(0)+pjF'(0)\bmod p^2$. Reduction of $F(0)=0\bmod\mathfrak m$ gives $a G(0)+d H(0)\equiv0\bmod\mathfrak m$. Since $H(0)$ is a unit, $a$ is a unit. In the ordinary case the translation sum for $F$ modulo $\mathfrak m$ vanishes identically, giving $F'(0)\in\mathfrak m$. The first sum in \eqref{ht5:two} reduces to $G(0)$, a unit, and $F(0)$ has valuation one by the hypothesis on $\Delta(1)$. This proves the ordinary assertion.

At a Hasse zero set $c=\alpha$, $a=1$, $\xi=b^2$, $\omega=v_p(\xi)=2\tau$ and $k=(p+1)/2$. The constant equation gives $v_p(d-\xi)>\omega$ as in \eqref{ram5:quadratic}. We claim that $v_p(F'(0))=k\omega$. Work modulo $p\OO$, retaining nilpotents. With $D$ as above put
\[
 E(T)=\sum_{n=0}^k(-\xi)^n\binom{T}{n}.
\]
Its denominators are units. Modulo terms of valuation strictly greater than $k\omega<1$, the binomial identity $E(X+i)=E(X)(1-\xi)^i$ and translation give
\[
 E(X)D(X)F(X)\equiv
 \sum_{i\in\Fp}(1+d(X+i)) E(X+i)D(X+i).
\]
Here and below choose a lift of $D$ to $\OO[X]$ with constant coefficient one. A translated sum of a polynomial of degree at most $2p-2$ is constant in characteristic $p$, since it is invariant of degree at most $p-1$. The term of degree $2p$ before summation is negligible since it contains $d\xi^k$. Since $\deg D=3(k-1)$, the coefficient in degree $2p-1$ before summation is, to the indicated precision,
\[
 [T^{3(k-1)}]D(T)\cdot\frac{(-\xi)^k}{k!}(1-k).
\]
Indeed it receives contributions from $n=k$ and from $n=k-1$ times $dT$, with $d$ replaceable by $\xi$ in the latter. This coefficient has valuation exactly $k\omega$. Finally $\sum_{i\in\Fp}(X+i)^{2p-1}=-(X^p-X)$ by writing $(X+i)^p=(X+i)+(X^p-X)$. Its derivative is one. As $E(0)D(0)=1$ and $F(0)\in p\OO$, differentiation proves the claim.

The first sum in \eqref{ht5:two} has valuation at least $\min(1,p\omega)>k\omega$. Indeed $w^p/v=v^{p-1}(1-\xi)^p$ differs from one by an element of at least this valuation, and $G(0)$ vanishes modulo $p$. The second sum reduces to the unit $H(0)$. Thus the second term alone has the smallest valuation $1+k\omega$. In both cases $v_p(p\,\sigma W(p))=d_f+2$, proving the assertion about $\Delta(p)$.
\end{proof}

\begin{cor}[Recovering all prefixes from the height congruences]\label{ht5:heights}
For $\alpha\in\OO$ and $0\ne b\in\mathfrak m$, the two conditions in Corollary~\ref{ram5:full} are equivalent to the single tower of congruences
\[
 S_r-\chi p\,\sigma S_{r-1}\in p^{3r}\OO\qquad(r\ge1).
\]
\end{cor}
\begin{proof}
The prefix identity gives the tower. Conversely, if $0<\tau<1/(p+1)$ then $d_f\le\tau$ and the first two heights contradict Proposition~\ref{ht5:edge}. For $\tau\ge1/(p+1)>1/(2(p-1))$ the exponential change of weight is overconvergent. Set
\[
 F=\mathcal D(U_z f)-\chi p U_{\sigma z}\sigma(f).
\]
Here the digit transfer preserves overconvergence by \eqref{digitbd} and the multiplier estimate. The block identity gives $W_F(p^r;v)=\Delta(p^r)$. Lemma~\ref{ht5:det} therefore implies $\cR F=0$.

If $\tau<1$, the ordinary case is excluded by the ordinary assertion of Proposition~\ref{ht5:edge} since $d_f\le\tau$. In the other prime classes Proposition~\ref{ram5:blocks} gives $v_p(\Delta(1))=\tau$, also impossible. Thus $b\in p\OO$. The classes of $U_z,U_zx$ then form a basis by the argument of Section~\ref{analytic}, so the class of $U_z f$ is nonzero. The automorphism $\sigma$ has finite order $m_0$. Writing $r_f$ for the nonzero coordinate row of this class, descent gives $r_fM=\chi p\,\sigma(r_f)$. Since $M$ has entries in $\Qp$, iteration gives
\[
 r_fM^j=(\chi p)^j\sigma^j(r_f),\qquad
 r_fM^{m_0}=(\chi p)^{m_0}r_f .
\] In the ordinary case the valuations of the eigenvalues of $M$ are zero and two by Proposition~\ref{exist4}, excluding this possibility. Thus $\cH(1)=0$ and $\cR F=0$ is precisely admissibility. Corollary~\ref{ram5:full} concludes the proof.
\end{proof}
\begin{cor}[An obstruction among the first three heights]\label{ht5:conductor}
Under the hypotheses of Corollary~\ref{ram5:conductor}, for every $\alpha\in L$, including nonintegral weights, there is an $r\in\{1,2,3\}$ such that
\[
 v_p\big(\Delta(p^{r-1})\big)<3r+\min(0,d_f).
\]
Thus the original and the primitive tower bounds fail at a common height. Unless $p$ is inert in $K_{\rm CM}$ and $v_p(f_{\rm CM})=1$, one can take $r\le2$.
\end{cor}
\begin{proof}
Suppose the bound $3r+\min(0,d_f)$ holds at the first three heights. Since $d_f\le\tau\le1/(p-1)$, the first bound gives $v_p(\Delta(1))>d_f+1$. In the ordinary case or when $\tau<1/(p+1)$, Proposition~\ref{ht5:edge} gives $v_p(\Delta(p))<d_f+2<6+\min(0,d_f)$, a contradiction using only the first two heights. By \eqref{ram5:radii} only the inert case of conductor exponent one remains.

Put $k=(p+1)/2$ and $\xi=b^2$, so $v_p(\xi)=1/k<1$. After division by $c$ of valuation $d_f$, the first bound gives $W(p)/c\in p\OO$. Reducing at $\mathfrak m$ gives $(b/c)H(0)\equiv0$ since $G(0)$ vanishes modulo $p$. Thus $\alpha/c$ is a unit and we may take $c=\alpha$. The expansion leading to \eqref{ram5:quadratic} now gives
\[
 d=b/\alpha,\qquad d/\xi\equiv1\bmod\mathfrak m,\qquad
 d_f=v_p(\alpha)=-\tau .
\]
In particular $v_p(d)=1/k$. Since $1/k>1/(p-1)$, the multiplier $U_z$ is overconvergent. Write
\[
 U(x)=U_z(x)(1+dx),\qquad \lambda=\sigma\alpha/\alpha,\qquad
 E=\mathcal D U-\chi p\lambda\,\sigma U,\qquad a_0=[x^0]\cR U .
\]
The three assumed inequalities and the block identity give
\begin{equation}\label{ht5:three}
 W_E(p^j;v)=\Delta(p^j)/\alpha\in p^{3j+3}\OO
 \qquad(j=0,1,2).
\end{equation}

\emph{Precision in the two consecutive columns.}
We first show that $\cQ E$ has strictly positive Gauss valuation, i.e., its coefficients lie in $\mathfrak m$ and tend to zero. Put $l=\log z$, so $v_p(l)=1/k$ and $l/\xi\equiv-1\bmod\mathfrak m$. The coefficients $u_i=[x^i]U$ for $i\ge1$ satisfy
\begin{equation}\label{ht5:exp}
 u_i=\frac{l^i}{i!}\big(1+i d/l\big),\qquad
 v_p(u_i)\ge i/k-v_p(i!)\ge \gamma i,\qquad
 \gamma=\frac{p-3}{p^2-1}.
\end{equation}
The same estimates apply after $\sigma$. By \eqref{intro:quartic}, the quotient of $x^i$ for $i\ge2$ loses at most $M_i=\lfloor\log_p(2i-1)\rfloor$ digits. For $2\le i<p^2/2$ we have $M_i\le1$ and $1+\gamma i-M_i>0$. For $i\ge p^2/2$ we have $\gamma i>\log_p(2i)$, since the difference is positive at $p^2/2$ and has positive derivative thereafter for $p\ge11$. Hence $p\cQ(\sigma U)$ has strictly positive Gauss valuation.

Also $\mathcal D U=U_{v^{p-1}z^p}T_w(1+dx)$, where $v^{p-1}z^p\in1+p\OO$ since $p/k>1$. By \eqref{digitbd} with $s=3$ and the multiplier estimate, the coefficients in degrees $i\ge2$ have valuation at least $\max(i/2,\min(i,3))$. These bounds apply over $\OO$ since $T_w$ is a finite sum of the fixed digit interpolants with integral coefficients. After subtracting $M_i$ the resulting bounds are positive and tend to infinity. This proves the claim about $\cQ E$.

Write $\cR E=A_0+A_1x$. By \eqref{tel}, for $j=1,2$ we have
\[
 (A_0,A_1)h_j=W_E(p^j;v)+p^{3j}g_{p^j}v^{p^j}(\cQ E)(p^j)
 \in p^{3j}\mathfrak m .
\]
The determinant of $(h_1,h_2)$ has valuation two by \eqref{ht5:detformula}. Multiplication by the integral adjugate and division by this determinant put both $A_0,A_1$ in $p\mathfrak m$. On the other hand the quadratic term of $\mathcal D U$ has unit division pivot and terms of degree at least three lose at most one digit under $\cR$. The preceding bounds therefore give
\[
 \chi p\lambda\,\sigma a_0\equiv[x^0]\cR(\mathcal D U)
 \equiv(\mathcal D U)(0)=W(p)/\alpha\equiv\chi p\lambda
 \pmod {p\mathfrak m},
\]
using \eqref{ht5:three} at $j=0$ in the last step. This forces $a_0\equiv1\bmod\mathfrak m$.

\emph{A unique unit term.}
Put $r_i=[x^0]\cR(x^i)$. By Proposition~\ref{hasse}, $v_p(r_i)\ge-1$ for every $i$. The proof of that proposition gives $r_i\in\Zp$ for $i<k$ and $v_p(r_k)=-1$. Indeed the exceptional projected column has degree $(p-3)/2+2=k$, unit leading coefficient and integral lower coefficients. Its nonintegral direction is constant because the Hasse row is $(0,\overline{H(0)})$. Subtracting lower monomials therefore preserves this loss at $x^k$.

Lemma~\ref{jets} gives $r_p\in\Zp$ at this Hasse zero.

Now $a_0-1=\sum_{i\ge1}u_i r_i$. At $i=k$ the parenthesis in \eqref{ht5:exp} reduces to $1-k\ne0$, so $v_p(u_k)=1$ and $u_k r_k$ is a unit. All terms for $i<k$ have positive valuation, and for $k<i<p$ we have $i/k>1$ and $i!$ a unit. At $i=p$ use $r_p\in\Zp$ and $v_p(u_p)>0$. At $i=p+1=2k$ one has $i/k-v_p(i!)=1$ and $1+i d/l\equiv0\bmod\mathfrak m$. For $p+2\le i<2p$ the lower bound $i/k-1$ exceeds one, and for $i\ge2p$ the bound $\gamma i$ exceeds one since $p\ge11$. Thus $u_k r_k$ is the unique term of valuation zero in the convergent sum. This contradicts $a_0\equiv1\bmod\mathfrak m$.
\end{proof}

\subsection{The poles of the cubic parameter}\label{poleplace}
The condition that $t+64$ be a unit in Theorem~\ref{C} is essential for the stated normalization. The excluded places of the five cubics can be treated directly.

\begin{prop}[A negative valuation at every height]\label{polelaw}
Under the cubic hypotheses $p>7$ and $p\nmid D$, a root with $v_p(t+64)>0$ occurs exactly at
\[
 (D,p)=(67,31),(163,11),(163,19),(163,127).
\]
In each case it is the unique root in the residue class of $-64$, is rational over $\Qp$, and satisfies $v_p(t+64)=2$. With the same algebraic weight as in \eqref{intro:alpha},
\[
 v_p(S_r)=3r+2-4p^r\quad(r\ge0),\qquad
 v_p(S_r-\chi pS_{r-1})=3r+2-4p^r\quad(r\ge1).
\]
\end{prop}
\begin{proof}
At $t=-64$ the invariant $j=(t+256)^3/t^2$ is $1728$, so the residue condition is $p\mid m_D^3+1728$. The derivative of $(t+256)^3-1728t^2$ there is $576^2$, a unit. Hensel lifting and the identity $(t+256)^3-1728t^2=(t-512)^2(t+64)$ therefore give $v_p(t+64)=v_p(m_D^3+1728)$. Removing powers of $2,3,5,7$ and the prime $D$ from these positive integers in the order of Table~\ref{cmdata} leaves
\[
 1,\quad 1,\quad 1,\quad 31^2,\quad (11\cdot19\cdot127)^2.
\]
At all four places $v_p(s_D)=-1$. Formula~\eqref{intro:alpha} consequently gives
\[
 v_p(w)=-4,\qquad v_p(b)=-2,\qquad
 \alpha/b=\frac{t-128}{6(t-64)}
 -\frac{s_D(t-512)(t+64)}{6(t+256)(t-64)}
 \equiv\tfrac14\pmod p.
\]
In particular $v_p(f(n))\ge-2$, with equality at $n=p^r-1$ for all $r\ge0$.

Let $N=p^r-1$. For $r>0$, each of the first $r$ summands in Legendre's formula
\[
 v_p(g_n)=\sum_{i\ge1}\big(\lfloor4n/p^i\rfloor-4\lfloor n/p^i\rfloor\big)
\]
equals three at $N$, and the rest vanish. At $N-k$, $1\le k\le N$, the same value three persists for $i\le r$ with $p^i\ge4(k+1)$, since the residue is then $p^i-(k+1)$. Each other layer loses at most three. Thus the valuation of the term at $N-k$ exceeds that of the term at $N$ by at least
\[
 4k-3\lfloor\log_p(4k+3)\rfloor>0.
\]
Indeed $4k+3<p^{k+1}$ by induction. The unique smallest valuation is therefore $3r-4N-2$. For $r=0$ this follows from $S_0=\alpha$. Finally $1+v_p(S_{r-1})-v_p(S_r)=4p^{r-1}(p-1)-2>0$, giving the second equality.
\end{proof}

\section*{Conclusions and open questions}
At a fixed branch prime, the first normalized digit is shared by all the cubic lifts above it. At $13$ the four lifts already separate at different higher precisions. The exceptional Smith column for the difference operator at $z=1$ gives that common digit, and Theorem~\ref{E} gives the exact distance at which two squared weights separate. At the fifteen branch places the common digit for each prime is nonzero, giving exactness at every prefix there. Its nonvanishing at all eligible primes is the open arithmetic question in Section~\ref{q:digit}.

For integral weights on the punctured open branch disc with specified automorphism, Corollary~\ref{ht5:heights} recovers the prefix identity from the height congruences. Corollary~\ref{ht5:conductor} and Proposition~\ref{polelaw} identify where the CM conductor or a pole forces that identity to fail under their respective hypotheses. Arbitrary nonintegral analytic weights beyond these CM cases remain outside the classification.

\section*{Code and reproducibility}
The computational supplement \cite{software} has the Zenodo DOI
\[
 \href{https://doi.org/10.5281/zenodo.25368627}{\texttt{10.5281/zenodo.25368627}}.
\]
The archive contains the source code, input parameters, residue tables and execution logs. The README gives the run commands and records the software versions. From the root of a fresh extraction, run \texttt{sha256sum --check SHA256SUMS} before regenerating any tables. The scripts below are in the \texttt{verification} directory.

\smallskip\noindent\textit{Exact calculations on the CPU.}
The Python checks use integer, rational and modular arithmetic. The following computations can be repeated with the standard library.
\begin{center}
\small
\renewcommand{\arraystretch}{1.25}
\begin{tabularx}{\linewidth}{@{}l>{\raggedright\arraybackslash}X@{}}
\toprule
Program & Calculation and comparison\\
\midrule
\texttt{filtered.py} & The four losses in Section~\ref{three:matrices}, by triangular inversion and by modular Smith reduction.\\
\texttt{five\_fibres.py} & Height-one defects at the fifteen branch places in Table~\ref{branchplaces}, computed directly from the sums.\\
\texttt{branch\_invariant.py} & First digits at the same places from the shifted germs, for comparison with Table~\ref{kappatable}.\\
\texttt{prefix\_certificates.py} & The regular fibre at $17$ and the cubic algebra at $41$ via \texttt{fricke\_audit.py} and \texttt{fricke\_etale.py}.\\
\texttt{isogeny\_fibres.py} & Point counts for the two fibres over $\mathbb F_{13}$ used in the central transfer calculation.\\
\texttt{four\_lifts.py} & The signed difference $9\cdot13^2\bmod13^3$ for discriminants $-19$ and $-163$ in Example~\ref{fi:pair}.\\
\texttt{finite\_interpolation.py} & Newton coefficients at $13$ and $37$ from finite sums, with an independent Lagrange calculation of the error $12\cdot13^4\bmod13^5$ at the fourth node at $13$.\\
\bottomrule
\end{tabularx}
\end{center}

\smallskip\noindent\textit{Range of the prime search.}
The archive includes the residues for every eligible prime below $2^{22}$ and records counts and SHA-256 digests for the larger ranges in Section~\ref{checks5}. The C++17 programs provide independent recurrences and check the sixteen endpoints of the final eight intervals. The scripts \texttt{check4.py}, \texttt{check5.py} and \texttt{check\_gpu\_logs.py} check the stored data. Reproducing every residue from $2^{22}$ to $10^8$ requires rerunning the search. The README gives instructions for the CUDA kernels.

\section*{Provenance statement}
The authors developed the denominator and interpolation arguments and compared their calculations on the cubic fibres. V.~Men\dj u\v{s}i\'c checked the CM normalization and the continuation at the centre and supplied an independent finite interpolation argument. The authors used OpenAI ChatGPT and Codex to develop and review proofs, verify numerical examples, prepare the software and edit the manuscript. The numerical evidence for nonvanishing in Section~\ref{checks5} is limited to the stated range.

\end{document}